\documentclass{article}

\usepackage{arxiv}

\usepackage[utf8]{inputenc}
\usepackage[T1]{fontenc}
\usepackage{hyperref}
\hypersetup{hypertexnames=false}   
\usepackage{url,placeins}
\usepackage{booktabs}
\usepackage{amsfonts,amsmath,bm,amsthm,amssymb}
\usepackage{nicefrac}
\usepackage{microtype}

\usepackage{graphicx}
\usepackage[compress]{natbib}
\usepackage{doi}
\usepackage{algorithm}
\usepackage{algpseudocode}
\usepackage{multirow}
\usepackage{xcolor}
\usepackage{tikz}

\usetikzlibrary{
    positioning,
    arrows.meta,
    calc,
    fit,
    backgrounds,
    shapes.geometric,
    shapes.misc,
    patterns.meta
}

\newcommand{\zm}{\mathbf{z}}
\newcommand{\Km}{\mathbf{K}}
\newcommand{\uu}{\mathbf{u}}
\newcommand{\ff}{\mathbf{f}}

\newcommand{\D}{\mathcal{D}}
\newcommand{\pdf}{\mathrm{p}}

\newcommand{\muu}{\boldsymbol{\mu}}
\newcommand{\sigm}{\boldsymbol{\sigma}}
\newcommand{\rhoo}{\boldsymbol{\rho}}
\newcommand{\xii}{\boldsymbol{\xi}}
\newcommand{\omeg}{\boldsymbol{\omega}}

\newcommand{\zetaa}{\boldsymbol{\zeta}}
\newcommand{\kappaa}{\boldsymbol{\kappa}}
\usepackage[normalem]{ulem}
\newif\ifmarkup \markupfalse   
\ifmarkup
  
  \newcommand{\del}[1]{{\color{red}\sout{#1}}}
  \newcommand{\delnote}[1]{\par\noindent{\color{red}[#1]}\par}
  
  \newcommand{\delrow}[1]{#1}
\else
  \newcommand{\delrow}[1]{}

  \newcommand{\del}[1]{}
  \newcommand{\delnote}[1]{}
\fi

\title{Physics-Factorized Design Representations for Robust Topology Optimization}

\author{Maryam Maghazeh \\
	Mechanical Engineering\\
	Northern Arizona University\\
	Flagstaff, AZ 86011 \\
	\texttt{mm5335@nau.edu} \\
    \And
	Subhayan De \thanks{Corresponding author} \\
	Mechanical Engineering\\
	Northern Arizona University\\
	Flagstaff, AZ 86011 \\
	\texttt{Subhayan.De@nau.edu} \\
}

\renewcommand{\shorttitle}{Physics-factorized design representations for robust TO}

\usepackage{tikz}
\usetikzlibrary{
  arrows.meta,
  positioning,
  calc,
  fit,
  backgrounds,
  shadows.blur
}

\hypersetup{
pdftitle={Physics-Factorized Design Representations for Robust Topology Optimization},
pdfsubject={Robust topology optimization},
pdfauthor={Maryam Maghazeh, Damilola Adebayo, Subhayan De},
pdfkeywords={Robust topology optimization, Variational autoencoder, Latent-space optimization},
}

\begin{document}
\maketitle

\begin{abstract}
Learning from previously optimized structures offers a means of constructing 
reusable design representations, but layouts generated under deterministic 
conditions need not perform well under uncertainty. This study develops a 
physics-factorized design representation that separates structural coordinates 
from explicit loading and material descriptors while retaining their interactions 
through a differentiable decoder. A conditional variational autoencoder is 
trained on deterministic optimal topologies, and robust designs are synthesized 
by optimizing the reduced coordinates using finite element sensitivities 
propagated through the decoder and a volume matched projection. In particular, a virtual load modifies the layout without altering the underlying physical uncertainty model, and starting the optimization from virtual loads spread over the uncertainty range reaches layouts that differ from the nominal design. Numerical studies involving 520 robust design problems across two- and three-dimensional examples demonstrate the effectiveness of the proposed framework
 with 10 to 
18 times fewer online finite element solves. 
The results highlight the importance of explicit physical conditioning, training coverage, and multi-start initialization in the reduced space, while demonstrating the utility of element-space refinement when the training designs cover the condition space sparsely. The proposed framework thus enables the computationally 
efficient reuse of deterministic design knowledge for robust design synthesis, 
with the offline computational cost amortized over repeated design queries. 
\end{abstract}


\section{Introduction}
\label{sec:introduction}

Topology optimization determines the distribution of material within a prescribed domain to satisfy structural performance and resource constraints. Since the homogenization formulation of Bends{\o}e and Kikuchi \citep{bendsoe1988generating}, density-based methods, including Solid Isotropic Material with Penalization (SIMP), have become established tools for structural design \citep{bendsoe2003topology,Bendsoe1999,rozvany2009critical,sigmund2013topology}. Their applications include 
additive manufacturing, where geometric complexity must be reconciled with process constraints \citep{liu2016survey,thompson2016design,langelaar2017additive,gaynor2016topology}.
However, designs optimized for nominal conditions may be sensitive to uncertain loads, material properties, and manufacturing variations \citep{guest2008structural,dunning2011introducing,chen2010level,sigmund2009manufacturing,schevenels2011robust,lazarov2012topology}.

Robust topology optimization addresses this sensitivity by optimizing response statistics, commonly by minimizing a weighted combination of the mean and standard deviation of compliance \citep{beyer2007robust,dunning2013robust,torii2019robust}. The associated computational cost arises from repeated finite element (FE) analyses over the uncertainty model at each design iteration. Advanced sampling, stochastic collocation \citep{xiu2005high}, and polynomial chaos methods \cite{tootkaboni2012topology,keshavarzzadeh2017topology} provide alternative estimators of these statistics. Analytical treatment of certain loading uncertainties \cite{dunning2011introducing}, Monte Carlo-based methods \cite{zhao2014robust}, and stochastic gradient methods \citep{de2020topology,de2021reliability} can reduce this cost; nevertheless, repeated robust design queries remain expensive, particularly for three-dimensional discretizations.
These studies show that the nature of the uncertainty is important to both the design and the computational formulation. 
Changes in load position, load direction, or spatial material variation can alter the relative effectiveness of different load transfer paths. A nominal design may therefore perform well for one uncertainty model and poorly for another. 

Learning-based methods offer an opportunity to reuse information across related optimization problems. Convolutional networks have been used to predict optimized topologies from loading conditions or intermediate iterates \citep{ulu2016data,sosnovik2019neural,banga2018topology,yu2019deep,cang2019one,abueidda2020topology}. Such predictions can provide a candidate design without repeating the complete density-based {optimization}. A complementary approach uses a neural network to reparameterize the density field within the optimization loop, so that the response evaluation and design updates remain part of an explicit optimization procedure \citep{hoyer2019neural,chandrasekhar2021tounn}. These approaches address different aspects of the computational problem, \textit{e.g.}, learning a condition-to-design map and constructing coordinates in which a design can be improved.

Generative models extend this perspective by learning a family of candidate structures. Variational autoencoders (VAEs) \cite{kingma2014auto,guo2018indirect}, generative adversarial networks \cite{goodfellow2014generative,oh2019deep,nie2021topologygan}, and diffusion models have been used for reduced design representations and topology generation \citep{maze2023diffusion}. In a VAE-based representation, the decoder maps a low-dimensional coordinate vector to a density field, making interpolation, sampling, and reduced-space optimization possible. For robust topology optimization, multi-fidelity VAEs have also been used to construct learned {design spaces} \citep{gladstone2024robust}. The advantage of these representations is their ability to reuse the organization of previously optimized designs. Their usefulness for a new query nevertheless depends on whether the learned family contains layouts with suitable performance under that query's uncertainty model.

Recent studies in computer-aided design illustrate several complementary uses of learned design representations. Implicit neural representations combined with conditional VAEs can generate optimized structures without iterative density updates \citep{hu2024iftonir}; latent diffusion models can generate and edit alternative structural layouts conditioned on loading information \citep{herron2024latent}; and unified latent representations have been used to optimize structural configurations while retaining geometric style \citep{ijaz2025physically}. These developments establish the relevance of learned coordinates for both design synthesis and structural optimization. The question considered here, however, is different and broader: how a representation learned from deterministic optimal layouts can be made directly accessible through physical descriptors and subsequently {optimized} under a new uncertainty distribution, without requiring robust optimal designs during training.

This leads to two related questions, 
namely, 
how physical conditions should enter the representation, and how a generated design should be improved after training. A reconstruction loss measures agreement with training topologies, but does not directly evaluate robust compliance for a new loading distribution. Similarly, a low-dimensional decoder restricts the {optimization} to the layouts it can represent. FE-based evaluation is therefore needed to distinguish reconstruction accuracy from structural performance, and element-wise refinement may remain necessary when the learned family is insufficiently accurate. Reviews of learning-based topology optimization discuss these broader issues and the difficulty of comparing computational savings when data generation, training, and FE evaluations are accounted for differently \citep{regenwetter2022deep,woldseth2022use,shin2023topology}.

A central challenge is relating a learned structural representation to the physical conditions that determine the layout. Partitioning latent variables into structural, loading, and material {coordinates} does not establish independence or physical meaning without appropriate assumptions or supervision \citep{higgins2017beta,locatello2019challenging}. Because structural layout depends on the load path, {the structural coordinates} may duplicate physical information, particularly when each training condition is associated with one optimized design. Models with inferred physical coordinates may also require nearby training designs to initialize new queries. Although conditional generation provides direct access to specified conditions \citep{sohn2015learning}, nominal predictions still require assessment and possible refinement under the intended robust objective.

To address these issues, this paper develops a physically conditioned latent framework using a conditional VAE trained on deterministic optimal designs. Loading and material descriptors enter the decoder explicitly, while the encoder infers structural coordinates intended to accommodate variation in layout beyond the explicit descriptors. Gradient-based optimization over the structural coordinates and the decoder loading coordinates, termed a virtual load, is started from designs decoded at the nominal load and at loads spread over the uncertainty range. FE analysis evaluates each candidate under the prescribed uncertainty model, while adjoint sensitivities propagate through the decoder and a volume matched projection to enforce the material budget. Two- and three-dimensional studies compare the method with nominal prediction, {retrieval of training designs}, and direct robust optimization under common evaluation criteria, on test loads drawn at random from held-out data, accounting for online FE costs and distinguishing them from offline data generation and training costs.

The contributions are, therefore, threefold:
\begin{itemize}
    \item A physics-factorized design representation that permits direct access to specified loading and material conditions and retains structural coordinates to accommodate alternative layouts when supported by the data.
    \item A robust design synthesis procedure that treats explicit loading descriptors as virtual design coordinates, separates these coordinates from the uncertainty model used for analysis, starts the optimization from virtual loads spread over the uncertainty range, and propagates FE sensitivities through the volume constrained decoder mapping.
    \item A numerical study of two- and three-dimensional design problems, comprising {520} robust problems with randomly drawn held-out test loads, that examines the utility and limitations of the learned representation for nominal prediction, continuous design exploration, and initialization of element-space refinement, with explicit accounting of online FE solves, measured online and offline times, and the distribution of the objective over the test problems.
\end{itemize}

The rest of the paper is organized as follows.
Section~\ref{sec:background_to} introduces the density-based formulation for topology  optimization. Thereafter, Section~\ref{sec:methodology} presents the representation and optimization procedure, and Section~\ref{sec:results} reports the numerical studies and their limitations. Finally, Section~\ref{sec:conclusion} gives the conclusions.

\section{Background on Density-based Topology Optimization}
\label{sec:background_to}

In density-based topology optimization, the design domain is discretized into $n_{el}$ finite elements, each assigned a density $\rho_e\in[0,1]$, where zero and one denote void and solid material, respectively. The density field determines the element stiffnesses and, through equilibrium, the structural response.
In particular, the SIMP interpolation penalizes intermediate densities \citep{Bendsoe1999} as
\begin{equation}
\label{eq:simp}
E_e(\rho_e) = E_{\min} + \rho_e^p({E} - E_{\min}),
\end{equation}
where {$E$} is the solid-phase Young's modulus, $E_{\min}>0$ is a small constant residual modulus, independent of {$E$}, introduced to avoid a singular system, and $p$ is the penalization exponent. The numerical studies use $p=3$ herein.
For a prescribed volume fraction $v_f$, the deterministic compliance problem studied here is given by
\begin{equation}
\begin{split}
\min_{{\rhoo}} \quad &C({\rhoo}) = \ff^{\top}\uu \\
\text{subject to} \quad &\Km({\rhoo})\uu = \ff \\
&\frac{1}{n_{el}} \sum_{e=1}^{n_{el}}\rho_e \le v_f \\
&0 \le \rho_e \le 1, \quad e = 1, \dots, n_{el},\\
\end{split}
\end{equation}
where $\Km$, $\uu$, and $\ff$ represent the global stiffness matrix, displacement vector, and external force vector, respectively.

A density filter then regularizes the design field:
\begin{equation}
\tilde{\rho}_e = \frac{\sum_{j \in \mathcal{N}_e} w_{ej}\rho_j}{\sum_{j \in \mathcal{N}_e} w_{ej}},
\end{equation}
where $\mathcal{N}_e$ is the neighborhood of element $e$, and $w_{ej}=\max(0,r_{\min}-d_{ej})$ depends on the filter radius $r_{\min}$ and the centroid distance $d_{ej}$ \citep{bourdin2001filters}. Note that filtering suppresses checkerboard patterns and controls the length scale of density variations.
A smoothed Heaviside projection is then used to promote near-binary densities \citep{guest2004achieving,sigmund2007morphology,wang2011projection}:
\begin{equation}
\label{eq:heaviside}
\bar{\rho}_e = H_{\beta}(\tilde{\rho}_e,\eta)=\frac{\tanh(\beta\eta) + \tanh\big(\beta(\tilde{\rho}_e-\eta)\big)}{\tanh(\beta\eta) + \tanh\big(\beta(1-\eta)\big)},
\end{equation}
where $H_{\beta}(\tilde{\rho}_e,\eta)$ denotes the smoothed Heaviside function;
$\beta$ controls the sharpness and $\eta$ is the threshold; $\beta$ is typically increased gradually during the optimization.
The resulting problem can then be solved with gradient-based optimizers such as the optimality criteria method \citep{sigmund2001,andreassen2011efficient,ferrari2020new} or the method of moving asymptotes and its globally convergent version, GCMMA (Globally Convergent Method of Moving Asymptotes) \citep{svanberg1987method,svanberg2002class}, using adjoint sensitivities.
For robust formulations under uncertainty \citep{dunning2013robust,schevenels2011robust,keshavarzzadeh2017topology,de2020topology}, each iteration requires many FE solves to evaluate the statistical moments of the response, which is the computational cost addressed in this work.

\section{Methodology}
\label{sec:methodology}

\begin{figure}[!htb]
\centering
\includegraphics[width=0.9\linewidth]{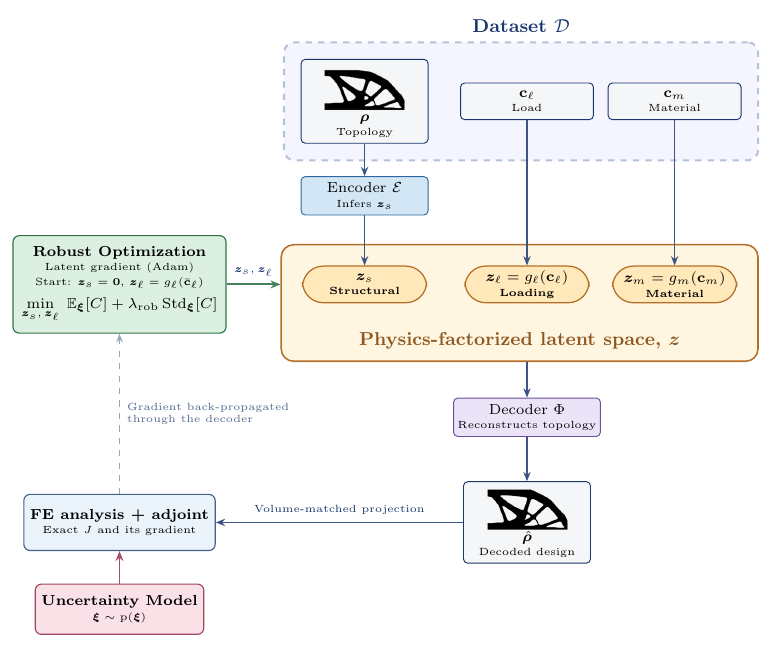}
\caption{Offline learning and online robust optimization steps of the proposed framework.
}
\label{fig:framework}
\end{figure}

The proposed framework, illustrated in Fig.~\ref{fig:framework}, comprises of two main components, namely, an offline representation learning and an online robust optimization. Deterministic optimal designs are used to train a conditional VAE with explicit loading and material inputs. For each subsequent query, designs decoded at the nominal load and at virtual loads spread over the uncertainty range start a reduced-space optimization, and FE-based objective gradients update the decoder inputs under the prescribed uncertainty model. These steps are described in detail next.

\subsection{Robust Problem Formulation under Uncertainty}
\label{sec:problem}

For uncertain loading and material parameters, a typical robust objective combines the mean and standard deviation of compliance using
\begin{equation} \label{eq:robust}
\begin{split}
\min_{{\rhoo}} \quad & J({\rhoo}) = \mathbb{E}_{\xii} [C({\rhoo}; \xii)] + \lambda_\mathrm{rob}\, \text{Std}_{\xii} [C({\rhoo}; \xii)] \\
\text{subject to} \quad &\Km({\rhoo};\xii)\uu(\xii) = \ff(\xii), \\
&\frac{1}{n_{el}} \sum_{e=1}^{n_{el}}\rho_e = v_f, \qquad 0 \le \rho_e \le 1, \quad e = 1, \dots, n_{el},
\end{split}
\end{equation}
where $C(\rhoo;\xii)=\ff(\xii)^\top\uu(\xii)$, $\mathbb{E}_{\xii}$ and $\mathrm{Std}_{\xii}$ denote the mean and standard deviation with respect to the joint density $\pdf(\xii)$ of the random variables, and $\xii = ( \omeg, |\mathbf{F}|, \kappaa )$ collects these variables. The load is a point load $\mathbf{F}$, and $\ff(\xii)$ is the corresponding global load vector; $\omeg$ parameterizes its position and direction, $|\mathbf{F}|$ is its magnitude, and $\kappaa$ parameterizes the material, either as a homogeneous solid Young's modulus $E$ {in Eq.~\eqref{eq:simp}}, expressed relative to a unit reference value, and Poisson's ratio $\nu$, or as the coefficients of a random field {$E(\mathbf{x})$ for the solid modulus}.
The weight $\lambda_\mathrm{rob}=0.5$ is used throughout this study, and $\lambda_\mathrm{rob}=0$ recovers the risk-neutral problem.


\subsubsection{Offline Dataset Generation}
\label{sec:dataset}

The training data are generated by sampling $N$ loading and material conditions $(\omeg^{(i)},{\kappaa}^{(i)})$ over the design domain and solving the deterministic compliance problem at each condition. The physical parameters are not used directly as network inputs. Instead, each condition is encoded by fixed descriptors $\mathbf{c}_\ell=\mathbf{c}_\ell(\omeg)$ and $\mathbf{c}_m=\mathbf{c}_m(\boldsymbol{\kappa})$, where load positions are normalized by the corresponding domain dimensions, load directions are expressed as unit vector components, and material parameters are expressed as scaled logarithmic modulus and standardized Poisson ratio, or as standard normal random field coefficients. 
Hence, the dataset is
$\D=\{(\rhoo^{(i)},\mathbf{c}_\ell^{(i)},\mathbf{c}_m^{(i)})\}_{i=1}^{N}$.
Each condition has one optimized design, obtained using the same optimizer and initialization procedure. {The training designs are also the candidates of the retrieval-based baselines (nearest design and screening, Section~\ref{sec:results}).} Thus, robust optimization is performed online, whereas
the offline data describe deterministic design responses to changes in physical conditions.


\subsubsection{Physics-Factorized Latent Space}
\label{sec:pflsm}

The latent coordinate is partitioned as
\begin{equation}
    \zm=(\zm_s,\zm_{\ell},\zm_m),
\end{equation}
where $\zm_s\in\mathbb{R}^{n_s}$ are structural coordinates, and $\zm_\ell\in\mathbb{R}^{n_\ell}$ and $\zm_m\in\mathbb{R}^{n_m}$ are load and material coordinates, respectively.
The load and material coordinates are deterministic functions of the descriptors $\mathbf{c}_\ell$ and $\mathbf{c}_m$, so that each physical condition is mapped as $\omeg\mapsto\mathbf{c}_\ell\mapsto\zm_\ell$ and $\boldsymbol{\kappa}\mapsto\mathbf{c}_m\mapsto\zm_m$:
$\zm_\ell = g_\ell(\mathbf{c}_\ell)$, 
$\zm_m = g_m(\mathbf{c}_m)$.
When a descriptor is low-dimensional, we simply use  an identity map. 
When it is high-dimensional, as for the coefficients of a random field, the map is a small network trained jointly with the decoder that compresses the descriptor into a few coordinates.
In particular, let $(\ell_x,\ell_y,\ell_z)$ denote the load position normalized by the domain dimensions, $\mathbf{d}=(d_x,d_y,d_z)$ the unit load direction, and $\theta$ the angle of an in-plane direction measured from the positive $x$-axis, so that $(d_x,d_y)=(\cos\theta,\sin\theta)$. For a planar point load, the load descriptor is then $\mathbf{c}_\ell=(\ell_x,\cos\theta,\sin\theta)$ for a load on a fixed edge, or $(\ell_x,\ell_y,\cos\theta,\sin\theta)$ for an interior load; in 3D it is $(\ell_x,\ell_y,\ell_z,d_x,d_y,d_z)$. In all examples herein, we use $g_\ell$ as the identity map, but the notation is kept for generality. Note that the load magnitude is not used as a descriptor, because linear elasticity implies that it scales compliance by a positive factor without changing the deterministic optimum.
For a homogeneous material, the material descriptor is the standardized pair $\mathbf{c}_m=\big(\ln E/s_E,\,(\nu-\bar{\nu})/s_\nu\big)$, where $s_E$ is the standard deviation of $\ln E$, and $\bar{\nu}$ and $s_\nu$ are the mean and standard deviation of $\nu$, over the training conditions,
and $g_m$ is the identity. For a random modulus field, the descriptor is the vector $\boldsymbol{\chi}$ of standard normal Karhunen--Lo\`{e}ve coefficients of the field, 
and $g_m$ compresses it. 

While $\zm_s$ is inferred,
the coordinates $\zm_\ell$ and $\zm_m$ are determined by the prescribed condition of the problem, so a design query can be decoded directly at its condition. Unlike these coordinates, $\zm_s$ provides a degree-of-freedom for representing structural variations that are not uniquely specified by the physical descriptors. For example, distinct local or near-optimal layouts can exist under the same loading and material conditions. Retaining {these coordinates} permits such variations to be represented without changing the physical coordinates, provided they are supported by the training data. It also provides an additional set of design coordinates for the subsequent robust {optimization}, whose objective need not select the layout obtained by deterministic optimization.

\label{sec:coupling}\label{sec:collapse}
The structural and load coordinates are interconnected by construction. Because an optimal layout follows the load path, the decoder maps a change of $\zm_\ell$ to a change of the layout, and $\zm_s$ needs to describe only the layout variation that $(\zm_\ell,\zm_m)$ do not determine. The load coordinates are therefore both physical descriptors and design coordinates. They place the decoded design at the prescribed condition, and moving them moves the layout along the family of optimized designs. The robust optimization of Section~\ref{sec:latent_optimization} exploits this coupling. Note that in the case where the training data contain one optimized design per condition, the physical coordinates already determine the layout; a decoder that depends on $(\zm_\ell,\zm_m)$ alone, together with a structural posterior equal to its prior, then minimizes the training objective of Eq.~\eqref{eq:pflsm_loss} below, so a weakly informative $\zm_s$ is expected for such data. 
%

We propose a physics-factorized latent representation to enable the generation and optimization of structural designs across varying physical and design conditions. The central idea is to separate the physical descriptors governing the design problem from the latent coordinates describing structural configurations, while retaining their interactions through a differentiable mapping. Specifically, the proposed representation approximates the family of optimized density fields using a compact parameterization that can be evaluated at a prescribed physical condition and at nearby virtual conditions, and subsequently refined using structural response sensitivities.

\subsubsection{Encoder--Decoder Representation Learning}
\label{sec:manifold_learning}
\begin{figure}[!htb]
\centering
\includegraphics[width=\linewidth]{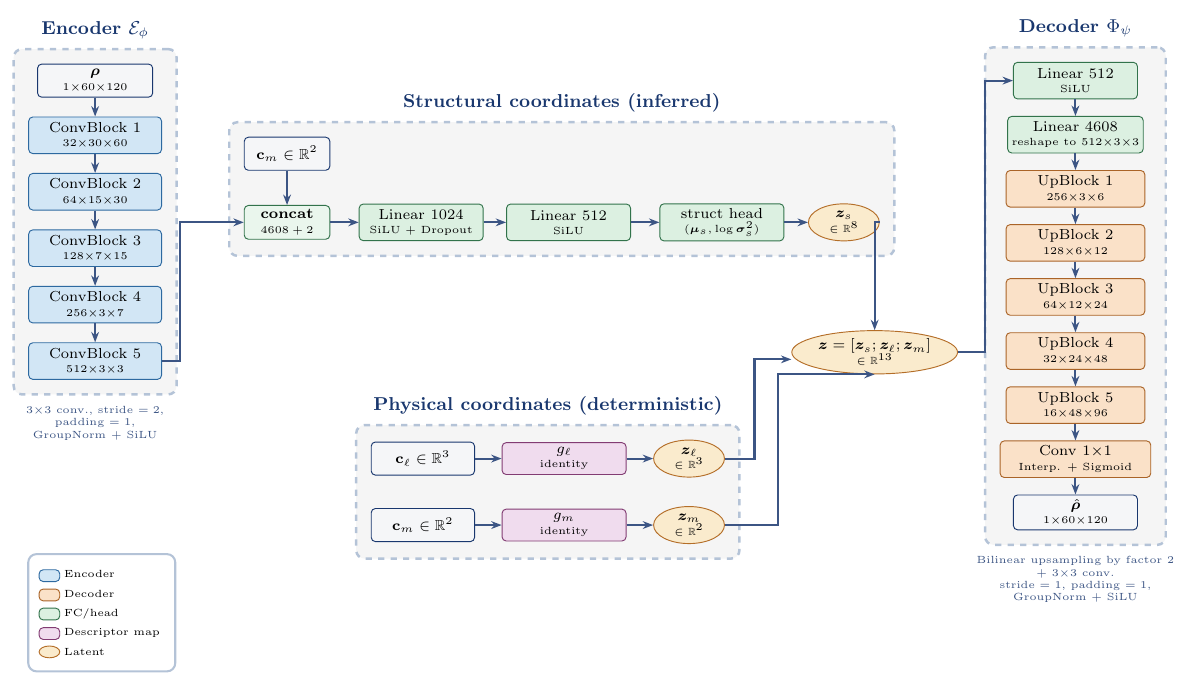}
\caption{Architecture of the conditional VAE in Example~I. The encoder infers the structural coordinates $\zm_s$ from the design and the material descriptor; the load and material coordinates are computed from the descriptors by the maps $g_\ell$ and $g_m$ 
both the identity here. In Example~II, the encoder receives the modulus field as a second image channel, $\dim(\zm_s)=16$, $\zm_\ell\in\mathbb{R}^4$, and $g_m$ is a fully connected network $528\to128\to8$ with a SiLU activation; Example~III uses the 3D counterpart with $\zm_\ell\in\mathbb{R}^6$ and $\zm_m\in\mathbb{R}^2$.}
\label{fig:arch}
\end{figure}

An encoder network $\mathcal{E}_\phi$ with trainable weights $\phi$ maps a design and its material descriptor to the mean $\muu_s$ and standard deviation $\sigm_s$ of a diagonal Gaussian posterior over the structural coordinates,
\begin{equation}
    (\muu_s,\sigm_s) = \mathcal{E}_\phi(\rhoo,\mathbf{c}_m), \qquad
    \zm_s=\muu_s+\sigm_s\odot\boldsymbol{\epsilon},\qquad\boldsymbol{\epsilon}\sim\mathcal{N}(\mathbf{0},\mathbf{I}),
\end{equation}
where $\odot$ denotes the elementwise product, $\mathbf{I}$ is the identity matrix, $\mathcal{N}(\mathbf{0},\mathbf{I})$ represents a Gaussian distribution with mean $\mathbf{0}$ and covariance matrix $\mathbf{I}$, and the second relation is the reparameterization trick \citep{kingma2014auto}. The resulting posterior is denoted $q_\phi(\zm_s\mid\rhoo,\mathbf{c}_m)=\mathcal{N}\big(\muu_s,\mathrm{diag}(\sigm_s^2)\big)$.
In the case of material property
expressed using random field,
the encoder receives the modulus field as a second image channel.
A decoder network $\Phi_\psi$ with trainable weights $\psi$ maps the latent coordinate to a density field,
\begin{equation}
\label{eq:decoder}
    \hat{\rhoo}=\Phi_\psi(\zm_s,\zm_{\ell},\zm_m) \in (0,1)^{n_{el}}, \qquad \zm_\ell=g_\ell(\mathbf{c}_\ell),\quad \zm_m=g_m(\mathbf{c}_m),
\end{equation}
with a sigmoid output layer; the weights of a learned map $g_m$ are included in $\psi$. The architecture used in Example~I is shown in Fig.~\ref{fig:arch}.
The model is therefore a conditional VAE \citep{sohn2015learning} whose condition consists of the prescribed loading and material descriptors for a fixed design domain, boundary conditions, and volume fraction.


The training objective is
\begin{equation}
\label{eq:pflsm_loss}
    \mathcal{L}
    = \lambda_{\mathrm{rec}}\,\lVert \hat{\rhoo} - \rhoo \rVert^2
    + \lambda_{\mathrm{bin}}(t)\,\mathcal{L}_{\mathrm{bin}}
    + \beta_{\mathrm{KL}}(t)\,D_{\mathrm{KL}}\!\bigl(q_\phi(\zm_s \mid \rhoo,\mathbf{c}_m)\,\|\,\mathcal{N}(\mathbf{0},\mathbf{I})\bigr),
\end{equation}
where
$\lVert\cdot\rVert$ is the Euclidean norm over the elements,
the binary loss term is $\mathcal{L}_{\mathrm{bin}}
    = \frac{1}{n_{el}}\sum_{e=1}^{n_{el}} \hat{\rho}_e\,(1 - \hat{\rho}_e)$,
$D_{\mathrm{KL}}$ is the Kullback--Leibler divergence, $t$ is the training epoch, and $\lambda_{\mathrm{rec}}$, $\lambda_{\mathrm{bin}}(t)$ and $\beta_{\mathrm{KL}}(t)$ are nonnegative weights. The binarization term penalizes intermediate densities and vanishes at zero and one.
Both $\beta_{\mathrm{KL}}(t)$ and $\lambda_{\mathrm{bin}}(t)$ are increased linearly from zero over the first 80\% of the training epochs, and the model is selected by the validation reconstruction error after the annealing ends.
Note that no auxiliary load or material predictor is needed here, since the physical {coordinates are computed from the prescribed descriptors and are therefore known for every training design}.

An adversarial variant is also implemented herein, which tests whether suppressing physical information in $\zm_s$ improves the representation. In this adversarial approach, an auxiliary network $a_\vartheta(\zm_s)$ predicts $(\mathbf{c}_\ell,\ln E)$ from the structural latent dimensions.
The adversary and the autoencoder are updated alternately \citep{lample2017fader}: the adversary minimizes its prediction error, and the encoder is penalized by $\lambda_{\mathrm{adv}}\lVert a_\vartheta(\zm_s)-\bar{\mathbf{t}}\rVert^2$, where $\bar{\mathbf{t}}$ is the batch mean of the targets.
This variant is evaluated in Section~\ref{sec:exI_ablation}. However, the main model proposed in this study uses no adversary.

\subsection{Latent Gradient-based Robust Design}
\label{sec:latent_optimization}

Let $\bar{\mathbf{c}}_\ell$ denote the load descriptor of the nominal load of a design query, and $\bar{\mathbf{c}}_m$ the material descriptor of the reference material: $\ln E=0$ and $\nu=\bar{\nu}$ for a homogeneous material, so that $\bar{\mathbf{c}}_m=\mathbf{0}$, or the mean field $\boldsymbol{\chi}=\mathbf{0}$ for a random field. The corresponding coordinates are $\bar{\zm}_\ell=g_\ell(\bar{\mathbf{c}}_\ell)$ and $\bar{\zm}_m=g_m(\bar{\mathbf{c}}_m)$, and the initial design is
\begin{equation}
\label{eq:zeroFE}
    \tilde{\rhoo}_0 = \Phi_\psi(\mathbf{0},\bar{\zm}_\ell,\bar{\zm}_m).
\end{equation}

For the rest of this paper, we use $\tilde{\rhoo}$ to denote a decoded density field; it takes the place of the filtered field of Eq.~\eqref{eq:heaviside}, and no further filter is applied. Note that this prediction requires no FE solves; the corresponding volume projected layout (Eq.~\eqref{eq:projection} below) is denoted the 0-FE design. It approximates a deterministic nominal design and is the nominal start of the subsequent robust {optimization} (Section~\ref{sec:multistart}).

\subsubsection{Volume Constraint Implementation}
\label{sec:projection}
Every design, whether decoded, retrieved from the {training set}, or computed by a baseline optimizer, is evaluated after the same volume matched projection
\begin{equation}
\label{eq:projection}
    \bar{\rho}_e = \mathcal{P}_{v_f}(\tilde{\rhoo})_e = H_{\beta}(\tilde{\rho}_e,\eta),
    \qquad \frac{1}{n_{el}}\sum_{e}\bar{\rho}_e(\eta) = v_f,
\end{equation}
where the smoothed Heaviside function $H_{\beta}$ in Eq.~\eqref{eq:heaviside} is used with $\beta=8$. Let us define $V(\tilde{\rhoo},\eta)=\frac{1}{n_{el}}\sum_e H_{\beta}(\tilde{\rho}_e,\eta)$. For thresholds restricted to $\eta\in[0,1]$, the projection is feasible if
\begin{equation}
\label{eq:projection_feasibility}
    V(\tilde{\rhoo},1)\le v_f\le V(\tilde{\rhoo},0).
\end{equation}
As shown in Section~\ref{sec:projection_regularity}, $V$ is strictly decreasing in $\eta$ whenever at least one element has an intermediate density. Thus, for a sigmoid decoder output satisfying the strict form of Eq.~\eqref{eq:projection_feasibility}, a unique interior threshold exists and is obtained by bisection \citep{wang2011projection}. Equality at either endpoint is also feasible, although an interior root is required for the unconstrained implicit sensitivity used below. The projection preserves $0\le\bar{\rho}_e\le1$ and enforces the volume constraint of Eq.~\eqref{eq:robust} to the numerical root-finding tolerance, without a volume penalty. A decoded field that does not satisfy Eq.~\eqref{eq:projection_feasibility} cannot be made volume feasible by threshold adjustment within $[0,1]$ alone; this occurs when the sigmoid output saturates over a large part of the domain.

The decoder output can be written as $\tilde{\rhoo}=\sigma(\boldsymbol{\alpha})$, with $\sigma$ as the logistic sigmoid applied elementwise and $\boldsymbol{\alpha}$ as the output logits. We replace such a field by $\sigma(\boldsymbol{\alpha}/\tau)$, where $\tau>1$ is the smallest temperature for which Eq.~\eqref{eq:projection_feasibility} holds with a margin of $10^{-4}$, found by bisection. For every field that already satisfies the strict bracket, $\tau=1$, so the rule changes only infeasible fields. Note that this step requires no FE analysis, it is applied to the 0-FE design and to every iterate of the latent {optimization}, and derivatives are taken at fixed $\tau$.

\subsubsection{Robust Optimization in Reduced Dimensions} 

The robust optimization is performed over the structural and load coordinates, with the material coordinates held at the reference material properties as
\begin{equation}
\label{eq:latent_opt}
    (\zm_s^*,\zm_\ell^*) = \arg\min_{\zm_s,\,\zm_\ell} \;
    J\Big(\mathcal{P}_{v_f}\big(\Phi_\psi(\zm_s,\zm_\ell,\bar{\zm}_m)\big)\Big),
\end{equation}
where the admissible reduced designs are those for which $\tilde{\rhoo}=\Phi_\psi(\zm_s,\zm_\ell,\bar{\zm}_m)$ satisfies Eq.~\eqref{eq:projection_feasibility}. For the differentiable latent {optimization}, we consider the strict inequalities in that condition. Starting from the multi-start initialization of Section~\ref{sec:multistart}, the objective $J$ evaluates the projected design under the query's prescribed uncertainty model, so material uncertainty enters through the FE evaluation of $J$. 
The optimized load coordinates constitute a \emph{virtual load}, as they alter the decoder output without changing the physical loading distribution used in the analysis. {An optimization} restricted to $\zm_s$ is also included as an ablation.
Here the explicit physical coordinates prescribe the conditions governing the design, but do not imply statistical independence between the structural and physical {coordinates}. The structural {coordinates} $\zm_s$ {are} retained to allow the representation of distinct local or near-optimal layouts at the same physical condition and, when such variations are learned, to provide additional directions for robust design.


Note that holding $\bar{\mathbf{z}}_m$ fixed restricts the decoded design family, not the objective. Every candidate is evaluated under the full material uncertainty, and the gradient of $J$ moves $\zm_s$ and $\zm_\ell$. Furthermore, {an optimization} over $\zm_m$ is unnecessary when, as for a homogeneous modulus under the stiffness scaling approximation, material uncertainty scales the compliance without changing the optimal layout.

\subsubsection{Sensitivity Analysis} 
Since compliance is self-adjoint, the sensitivity of each FE response with respect to the physical densities requires no additional solve, and is given by
\begin{equation}
\label{eq:adjoint}
    \frac{\partial C}{\partial \bar{\rho}_e} = -p\,\bar{\rho}_e^{\,p-1}\big(E(\mathbf{x}_e)-E_{\min}\big)\,\uu_e^\top\mathbf{k}_e\uu_e,
\end{equation}
where $E(\mathbf{x}_e)$ is the solid modulus at the centroid $\mathbf{x}_e$ of element $e$ for the realization under consideration, $E_{\min}$ is the constant residual modulus, $\uu_e$ is the vector of displacements of the nodes of element $e$, and $\mathbf{k}_e$ is the element stiffness matrix per unit modulus at the corresponding Poisson ratio.
The gradient of $J$, for $\mathrm{Std}[C]>0$, is
\begin{equation}
\label{eq:dJ}
    \frac{\partial J}{\partial \bar{\rhoo}} = \frac{\partial\mathbb{E}[C]}{\partial \bar{\rhoo}}
    + \frac{\lambda_\mathrm{rob}}{2\,\mathrm{Std}[C]}\left(\frac{\partial\mathbb{E}[C^2]}{\partial \bar{\rhoo}} - 2\,\mathbb{E}[C]\,\frac{\partial\mathbb{E}[C]}{\partial \bar{\rhoo}}\right),
\end{equation}

with the expectations evaluated using the same quadrature or field realizations as $J$.
The gradient is propagated through the projection, including the dependence of the bisected threshold $\eta$ on the design (see Section~\ref{sec:projection_regularity}), to obtain $\partial J/\partial\tilde{\rhoo}$, and then through the decoder by automatic differentiation to obtain $\partial J/\partial\zm_s$ and $\partial J/\partial\zm_\ell$.
Each latent iteration requires the FE solves for one objective evaluation; the gradient introduces no additional linear solves. The solve count is determined by the load right-hand sides and material quadrature nodes or field realizations.
The latent variables are updated with Adam \citep{kingma2015adam} with learning rate $0.05$, for at most {$K_{\max}=40$} steps.
The {optimization} stops after {$n_{\mathrm{p}}=6$} consecutive steps without a relative improvement of at least {$\varepsilon_J=5\times10^{-4}$ (0.05\%)}, and the iterate with the lowest evaluated $J$ is returned.
The procedure is summarized in Algorithm~\ref{alg:latent_rto}.

\begin{algorithm}[t]
\caption{{Robust latent optimization} in the physics-factorized latent space, from multiple starts}
\label{alg:latent_rto}
\begin{algorithmic}[1]
\Require Trained decoder $\Phi_\psi$ and maps $g_\ell,g_m$; query: nominal load $\mathbf{c}_\ell^0$, reference material $\bar{\mathbf{c}}_m$, uncertainty model $\pdf(\xii)$; volume fraction $v_f$
\State $\bar{\zm}_m\gets g_m(\bar{\mathbf{c}}_m)$; evaluate $J$ at the initial designs of Section~\ref{sec:multistart}; $(\zm_s^{(i)},\zm_\ell^{(i)})$, $i=1,2$: the two with the lowest $J$ \Comment{nominal start: Eq.~\eqref{eq:zeroFE}}
\For{$i=1,2$}
\State $\zm_s\gets\zm_s^{(i)}$, $\ \zm_\ell\gets\zm_\ell^{(i)}$
\State $J_{\mathrm{best}}\gets\infty$, $\ k_{\mathrm{stall}}\gets 0$
\For{$k=1,\dots,{K_{\max}}$}
    \State $\tilde{\rhoo}\gets\Phi_\psi(\zm_s,\zm_\ell,\bar{\zm}_m)$, logit temperature $\tau\ge1$ if Eq.~\eqref{eq:projection_feasibility} fails \Comment{Section~\ref{sec:projection}}
    \State $\bar{\rhoo}\gets\mathcal{P}_{v_f}(\tilde{\rhoo})$ \Comment{bisection on $\eta$, Eq.~\eqref{eq:projection}}
    \State Compute $J(\bar{\rhoo})$ and $\partial J/\partial\bar{\rhoo}$ with FE and adjoint \Comment{Eqs.~\eqref{eq:adjoint}, \eqref{eq:dJ}}
    \If{$J < (1-\varepsilon_J)\,J_{\mathrm{best}}$}
        \State $k_{\mathrm{stall}}\gets 0$
    \Else
        \State $k_{\mathrm{stall}}\gets k_{\mathrm{stall}}+1$
    \EndIf
    \If{$J<J_{\mathrm{best}}$}
        \State $J_{\mathrm{best}}\gets J$, $\ \bar{\rhoo}^*\gets\bar{\rhoo}$
    \EndIf
    \If{$k_{\mathrm{stall}}\ge {n_{\mathrm{p}}}$}
        \State \textbf{break}
    \EndIf
    \State $\partial J/\partial\tilde{\rhoo}\gets$ chain rule through $\mathcal{P}_{v_f}$ \Comment{Section~\ref{sec:projection_regularity}}
    \State $(\partial J/\partial\zm_s,\ \partial J/\partial\zm_\ell)\gets$ back-propagation through $\Phi_\psi$
    \State Adam step on $(\zm_s,\zm_\ell)$
\EndFor
\State $\bar{\rhoo}^{*}_{i}\gets\bar{\rhoo}^*$, $\ J^{*}_{i}\gets J_{\mathrm{best}}$
\EndFor
\State $\bar{\rhoo}^*\gets$ the $\bar{\rhoo}^{*}_{i}$ with the lower $J^{*}_{i}$
\State \textbf{(optional refinement)} $\bar{\rhoo}^*\gets$ robust GCMMA, 30 iterations, started from $\bar{\rhoo}^*$ \Comment{Section~\ref{sec:refinement}}
\State \Return $\bar{\rhoo}^*$
\end{algorithmic}
\end{algorithm}

\subsubsection{Multi-Start Initialization}
\label{sec:multistart}
A single start at the nominal condition, $(\mathbf{0},\bar{\zm}_\ell)$, leads the gradient-based optimization to a layout close to the nominal design, which can differ substantially from the robust optimum when the load is uncertain. The latent optimization is therefore initialized at several points of the reduced space. In addition to the nominal start, four starts set $\zm_s=\mathbf{0}$ and place the virtual load within the range of the load uncertainty of the query. For an uncertain load direction with standard deviation $\sigma_\theta$, the nominal direction is rotated by $\pm\sigma_\theta/2$ and $\pm\sigma_\theta$, and for a load position window of half-width $w$, the position is shifted by $\pm w/2$ and $\pm w$ along the loaded edge, or by $\pm w$ along each coordinate for an interior load. Each of these decoded designs approximates 
an optimum for a load that the uncertainty model admits. Three further starts draw $\zm_s\sim\mathcal{N}(\mathbf{0},\mathbf{I})$ at the nominal load; under a fixed load, only these and the nominal start are used. The objective $J$ is evaluated at every start, the optimization is run from the two starts with the lowest $J$, and the result with the lower $J$ is returned. Compared with a single start, eight starts add seven objective evaluations and one optimization. The optimization from the nominal start alone is reported as an ablation (Joint, one start). Optimizing only the start with the lowest initial objective lowers the cost further, at a small loss in accuracy (Section~\ref{sec:discussion}).

\subsubsection{Amortized Many-Query Robust Design}
\label{sec:manyquery}
Dataset generation and model training are incurred once, after which the decoder can be reused for any robust design query within its design domain, boundary conditions, volume fraction and range of physical conditions. As with pretrained networks in image analysis, such as VGG \citep{simonyan2014very} and U-Net \citep{ronneberger2015u}, a trained decoder can be released and reused by others. For a user of a released model, the offline cost is then negligible, and the relevant comparison is between per-query times. Let $T_{\mathrm{online}}$ and $T_{\mathrm{ref}}$ denote representative per-query times for the learned and reference procedures, respectively, including any refinement; the saving per query is $T_{\mathrm{ref}}-T_{\mathrm{online}}$. When the model is built before being reused, let $T_{\mathrm{data}}$ and $T_{\mathrm{train}}$ denote the offline times. For $Q$ repeated queries with these representative costs, the learned procedure then has lower cumulative time when
\begin{equation}
\label{eq:cad_breakeven}
Q>\frac{T_{\mathrm{data}}+T_{\mathrm{train}}}{T_{\mathrm{ref}}-T_{\mathrm{online}}},\qquad T_{\mathrm{ref}}>T_{\mathrm{online}}.
\end{equation}
The above threshold assumes comparable design quality and hardware accounting. However, if the data are already available for another purpose, only $T_{\mathrm{train}}$ enters the numerator. Measured times and the resulting thresholds for the three numerical examples used in this paper are given in Section~\ref{sec:discussion} (see Table~\ref{tab:cost}).

\subsection{Remarks}
\label{sec:remarks}

\paragraph{1. Design directions represented by the decoder:}
During the robust optimization, let $\zetaa=(\zm_s,\zm_\ell)$ denote the {optimization} variables and define the projected design map $\mathcal{G}(\zetaa)=\mathcal{P}_{v_f}(\Phi_\psi(\zm_s,\zm_\ell,\bar{\zm}_m))$. At a differentiable, strictly volume feasible query, its Jacobian $\mathbf{B}=\partial\mathcal{G}/\partial\zetaa=[\mathbf{B}_s\;\mathbf{B}_\ell]$, partitioned into the columns for $\zm_s$ and $\zm_\ell$, satisfies
\begin{equation}
\label{eq:cad_tangent}
\nabla_{\zetaa}J=\mathbf{B}^{\top}\nabla_{\bar{\rhoo}}J,\qquad \mathbf{1}^{\top}\mathbf{B}=\mathbf{0}^{\top},
\end{equation}
where $\mathbf{1}$ is the vector of ones; the second identity follows from the volume equality. Thus, the columns of $\mathbf{B}$ define the locally accessible volume preserving design directions. The directions supplied by the structural coordinates can be distinguished from those already accessible by the virtual load from $(\mathbf{I}-\mathbf{B}_\ell\mathbf{B}_\ell^+)\mathbf{B}_s$, where $(\cdot)^+$ denotes the Moore--Penrose pseudoinverse. A nonzero component identifies first-order structural variation not spanned by the loading coordinates at that design. However, it does not by itself establish useful improvement in the robust objective. Moreover, for $\mathbf{g}_T=(\mathbf{I}-\mathbf{1}\mathbf{1}^{\top}/n_{el})\nabla_{\bar{\rhoo}}J\ne\mathbf{0}$, the quantity
\begin{equation}
\label{eq:cad_gradient_coverage}
\gamma=\frac{\lVert\mathbf{B}\mathbf{B}^+\mathbf{g}_T\rVert_2}{\lVert\mathbf{g}_T\rVert_2}\in[0,1]
\end{equation}
measures the fraction of the local volume gradient norm accessible through the representation. {Stationarity with respect to the {optimization} variables, $\nabla_{\zetaa}J=\mathbf{0}$,} at an interior point implies $\mathbf{B}^{\top}\mathbf{g}_T=\mathbf{0}$, but not necessarily $\mathbf{g}_T=\mathbf{0}$. Because of this a restricted design family may require element-space refinement, in particular when the robust optimum lies outside the family of deterministic designs that the decoder represents. The latent solution is therefore refined using a handful of iterations of the GCMMA, initialized from the decoded design, if required.
\label{sec:refinement}
In Examples~II and~III, this refinement uses 30 iterations of the reference robust GCMMA procedure in Section~\ref{sec:results}, with $\beta=4$ for 10 iterations and $\beta=8$ thereafter, and the objective, constraints and update rule of the reference method. All refinement solves are counted, and the same refinement applied to the screened {training} design serves as a control.
However, these expressions characterize the representation locally and are not a global optimality guarantee.

\paragraph{2. Scaling of compliance under uncertainty:}
\label{sec:compliance_scaling}
For a homogeneous {material, let $E$ in Eq.~\eqref{eq:simp} denote a realization of the random solid modulus, expressed relative to the unit reference modulus, with $\ln E\sim\mathcal{N}(0,\sigma_E^2)$. For this realization and a constant $E_{\min}$, the global stiffness matrix is (Appendix~\ref{app:derivations})}
\begin{equation} \label{eq:K}
\Km(\rhoo;E,\nu)=E\Km_1+(1-E)E_{\min}\Km_v,
\end{equation}
where $\Km_1=\Km(\rhoo;1,\nu)$ and $\Km_{v}=\sum_e(1-\rho_e^p){\mathbf{L}_e^{\top}\mathbf{k}_e(\nu)\mathbf{L}_e}$, {in which $\mathbf{k}_e(\nu)$ is the unit-modulus element stiffness matrix of Eq.~\eqref{eq:adjoint} and $\mathbf{L}_e$ is the Boolean matrix that extracts the degrees of freedom of element $e$, $\uu_e=\mathbf{L}_e\uu$}. Note that load magnitude separates exactly by linearity. Neglecting the second stiffness term in Eq.~\eqref{eq:K} 
gives
\begin{equation}
\label{eq:C_factor}
C(\rhoo;\xii)\approx S D(\rhoo;\omeg,\nu),\qquad S=\frac{|\mathbf{F}|^2}{E},
\end{equation}
where $D$ is the unit load, unit solid modulus compliance. For independent $\ln E\sim\mathcal{N}(0,\sigma_E^2)$ and $\ln|\mathbf{F}|\sim\mathcal{N}(0,\sigma_F^2)$, $\ln S\sim\mathcal{N}(0,\sigma_S^2)$ with $\sigma_S^2=4\sigma_F^2+\sigma_E^2$. Assuming $S$ is independent of $(\omeg,\nu)$, the moments can be approximated by {(see Appendix~\ref{app:derivations})}
\begin{equation}
\label{eq:moments}
\mathbb{E}[C]\approx e^{\sigma_S^2/2}M_1,\qquad \mathrm{Var}[C]\approx e^{2\sigma_S^2}M_2-e^{\sigma_S^2}M_1^2,
\end{equation}
where $M_j=\mathbb{E}_{\omeg,\nu}[D^j]$, $j=1,2$, is evaluated by the quadrature or enumeration rules in Appendix~\ref{app:moments}. For fixed $(\omeg,\nu)$, the approximated robust objective is a positive multiple of $D$, so scalar modulus and load magnitude uncertainty alone do not change its minimizing layout. 
However, this scaling approximation may not be accurate for poorly connected designs relying on residual stiffness.

\paragraph{3. Regularity of the volume-matched projection:}
\label{sec:projection_regularity}
For a density value $\rho\in[0,1]$, the Heaviside function in Eq.~\eqref{eq:heaviside} can equivalently be written as {(see Appendix~\ref{app:derivations})}
\begin{equation}
H_{\beta}(\rho,\eta)=\frac{\sinh(\beta \rho)}{\sinh(\beta)}\frac{\cosh(\beta(1-\eta))}{\cosh(\beta(\rho-\eta))}.
\end{equation}
Its derivative with respect to the threshold parameter $\eta$ is
\begin{equation}
\frac{\partial H_{\beta}}{\partial\eta}=\beta H_{\beta}(\rho,\eta)\left[\tanh(\beta(\rho -\eta))-\tanh(\beta(1-\eta))\right],
\end{equation}
which is negative for $0<\rho<1$ and zero at $\rho\in\{0,1\}$. This establishes strict monotonicity of $V$ for a field containing at least one intermediate density and uniqueness of an interior threshold under the strict form of Eq.~\eqref{eq:projection_feasibility}. Writing $H_e=H_{\beta}(\tilde\rho_e,\eta)$, implicit differentiation of the volume equality gives
\begin{equation}
\frac{\partial\eta}{\partial\tilde\rho_e}=-\frac{\partial H_e/\partial\tilde\rho_e}{\sum_j\partial H_j/\partial\eta},
\end{equation}
and the corresponding objective sensitivity is
\begin{equation}
\frac{\partial J}{\partial\tilde\rho_e}=\frac{\partial J}{\partial\bar\rho_e}\frac{\partial H_e}{\partial\tilde\rho_e}+\left(\sum_j\frac{\partial J}{\partial\bar\rho_j}\frac{\partial H_j}{\partial\eta}\right)\frac{\partial\eta}{\partial\tilde\rho_e},
\end{equation}
where $\partial H_e/\partial\tilde\rho_e=\beta\,\mathrm{sech}^2(\beta(\tilde\rho_e-\eta))/[\tanh(\beta\eta)+\tanh(\beta(1-\eta))]$. The volume identity also implies $\sum_j\partial\bar\rho_j/\partial\tilde\rho_e=0$, \textit{i.e.}, the projected density variations preserve the volume to first order. 

\section{Numerical Examples}
\label{sec:results}

Three examples, namely a two-dimensional simply supported beam with uncertain load direction, load position and material, a two-dimensional cantilever with a spatially varying random Young's modulus, and a three-dimensional cantilever {plate} with uncertain load direction, load position and material, are considered to illustrate the proposed approach.
For all comparisons, the robust objective in Eq.~\eqref{eq:robust} is evaluated using $\lambda_\mathrm{rob}=0.5$ and SIMP with $p=3$ given a prescribed volume fraction. 

The reference design {(Rob.)} is robust GCMMA with filter radius $r_{\min}=1.5$ and {projection parameter $\beta$ increased from 1 to 8} over 80 iterations. The deterministic comparison {(Det.)} uses GCMMA at the nominal condition, while NN {returns the training design whose load is nearest to the nominal load}. {Screening (Screen-$k$) evaluates $J$ for the $k$ training designs with the nearest loads and returns the best of them; it selects a design without changing it. Refinement (suffix +Ref.) changes a given design: it runs 30 iterations of the reference robust GCMMA in element space, started from that design (Section~\ref{sec:refinement}), \textit{e.g.}, Joint+Ref.\ and Screen-$k$+Ref.} The learned design comparisons are nominal prediction (Nom.) and joint {optimization over the} structural {coordinates} and virtual load (Joint), with the multi-start initialization of Section~\ref{sec:multistart}; the same optimization from the nominal start only (Joint, one start) is an ablation. The tables of the main text compare the proposed method with Rob., Det.\ and screening; the results of every method are given in the Supplementary Material. The methods are summarized in Table~\ref{tab:methods}. 

Each linear solve for a given stiffness realization and load right-hand side is counted once; offline training and final independent scoring are excluded from the online counts.
The nominal loads of the test problems are drawn at random from the held-out validation data of each example: 50 loads in Examples~I and~II and 30 in Example~III, which, with the uncertainty types of each example, give {520} robust problems. 
For each problem, a method is scored by $r=J/J_{\mathrm{ref}}-1$, where $J_{\mathrm{ref}}$ is the objective of the reference design (Rob.) unless stated otherwise, and the distribution of $r$ over the problems is summarized by its median, the failure rate (the share of problems with $r>10\%$), the worst case, and the median FE count, with 95\% cluster-bootstrap intervals over the test loads. 
The compared methods are listed in Table~\ref{tab:methods}. 
The detailed evaluation and reference optimizer settings are provided in Appendix~\ref{sec:protocol}. 

\begin{table}[!htb]
\centering
\caption{Compared methods across three numerical examples.}
\label{tab:methods}
\begin{tabular}{lp{0.72\linewidth}}
\toprule
Label & Method \\
\midrule
{Rob.} & Robust GCMMA (three-field, $\beta$ continuation, robust objective; reference) \\
{Det.} & GCMMA at the mean values of the uncertain parameters (deterministic) \\
NN & Nearest {training} design in load-parameter space (0 FE) \\
Screen-$k$ & {Screening:} evaluate $J$ for the $k$ nearest {training} designs and {return} the best{; no design is changed} \\
{Nom.} & Proposed, 0 FE: decode $\zm_s=\mathbf{0}$ with the nominal load and mean material, Eq.~\eqref{eq:zeroFE} \\
{Joint} & {Latent optimization (Algorithm~\ref{alg:latent_rto})} over $\zm_s$ and the virtual load from multiple starts (Section~\ref{sec:multistart}) (proposed method) \\
Joint, one start & Nom.\ + the same latent optimization from the nominal start only (ablation) \\

{Joint+Ref.} & {Refinement:} {Joint} followed by 30 iterations of robust GCMMA {in element space} (Example~III; for one start in Example~II, Supplementary Material) \\
{Screen-$k$+Ref.} & Screen-$k$ followed by the same refinement (control, Supplementary Material) \\
{Best-of} & The design with the lower optimization objective among Joint, one start, and Screen-$k$ (Example~II, Supplementary Material) \\
\bottomrule
\end{tabular}
\end{table} 

\subsection{Example I: Two-Dimensional Simply Supported Beam}
\label{sec:exI}

\subsubsection{Problem Description}

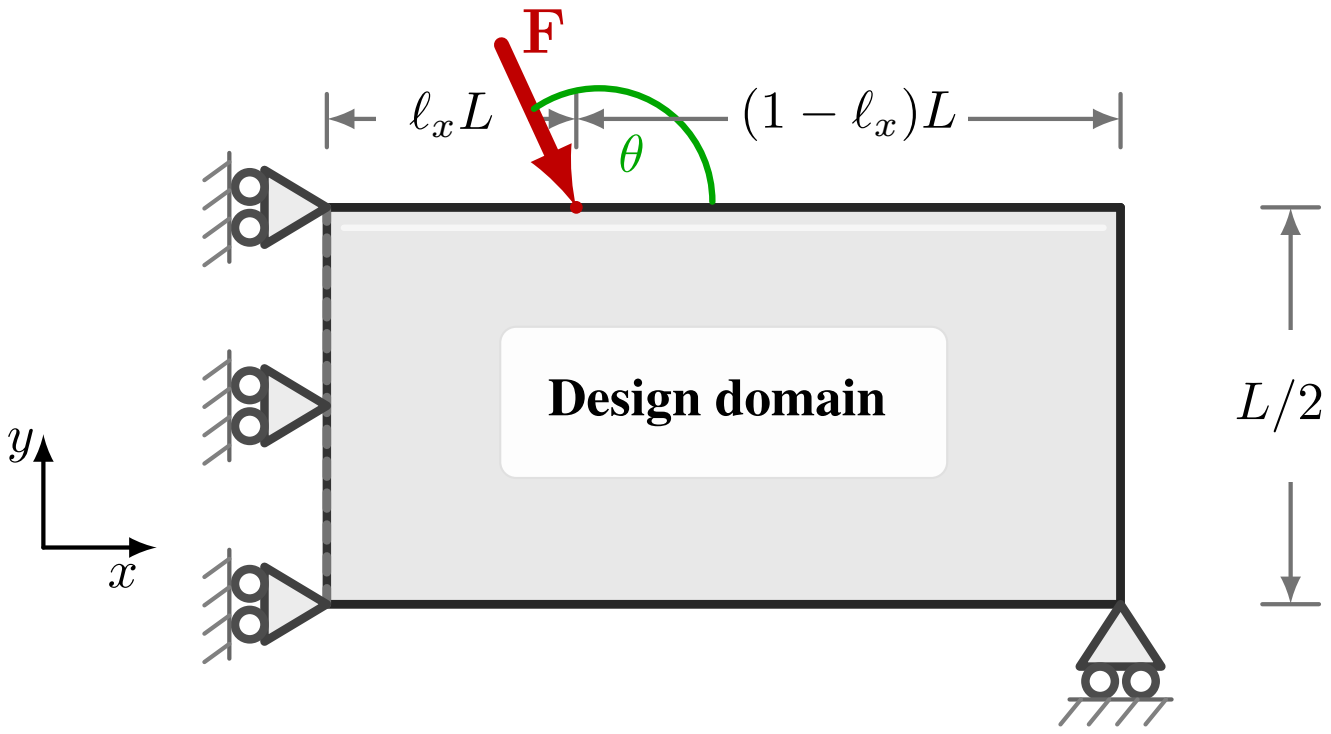
\begin{figure}[!htb]
\centering

\begin{tikzpicture}[
    scale=0.75,
    every node/.style={minimum size=1cm},
    on grid,
    line cap=round,
    line join=round,
    block/.style={
        ultra thick,
        draw=black!80,
        fill=gray!18
    },
    boundary/.style={
        ultra thick,
        draw=black!85
    },
    weakboundary/.style={
        ultra thick,
        dashed,
        draw=black!55
    },
    support/.style={
        ultra thick,
        draw=black!75,
        fill=gray!15
    },
    roller/.style={
        ultra thick,
        draw=black!70,
        fill=white
    },
    load/.style={
        -latex,
        line width=1mm,
        red!75!black
    },
    dim/.style={
        thick,
        latex-latex,
        draw=black!55
    },
    dimtick/.style={
        thick,
        draw=black!55
    }
]
\def\xa{2.2}
\def\ang{35}
\draw[block] (0,-3.5) rectangle (7,0);
\draw[white, line width=1.2pt, opacity=0.65]
    (0.15,-0.18) -- (6.85,-0.18);
\draw[boundary] (0,0) -- (7,0);
\draw[boundary] (7,0) -- (7,-3.5);
\draw[boundary] (7,-3.5) -- (0,-3.5);
\draw[weakboundary] (0,-3.5) -- (0,0);
\coordinate (P) at (\xa,0);
\coordinate (Q) at ({\xa-1.15*sin(\ang)},{1.75*cos(\ang)});
\draw[dim] (0,0.78) -- (\xa,0.78);
\node[
    draw=none,
    fill=white,
    inner sep=2pt,
] at ({0.5*\xa},0.82) {$\ell_xL$};
\draw[load] (Q) -- (P);
\node[
    draw=none,
    fill=none,
    inner sep=2pt,
    text=red!75!black,
    font=\large\bfseries
] at ({\xa-0.5*sin(\ang)},{1.9*cos(\ang)}) {$\mathbf{F}$};
\fill[red!75!black] (P) circle (1.6pt);
\draw[dimtick] (0,1.00) -- (0,0.53);
\draw[dimtick] (\xa,1.00) -- (\xa,0.53);
\draw[green!65!black,very thick]
    (\xa+1.2,0.05) arc[start angle=0, end angle={90+\ang}, radius=1];
\node[
    draw=none,
    text=green!65!black,
    font=\normalsize
] at ({\xa+1.62*sin(0.5*\ang)},{0.5*cos(0.5*\ang)}) {$\theta$};
\draw[support]
    (7,-3.5) -- ++(0.36,-0.55) -- ++(-0.72,0) -- cycle;
\draw[roller] (6.82,-4.18) circle (0.13);
\draw[roller] (7.18,-4.18) circle (0.13);
\draw[thick, draw=black!60] (6.55,-4.34) -- (7.45,-4.34);
\foreach \x in {6.65,6.90,7.15,7.40}
{
    \draw[thick, draw=black!50] (\x,-4.34) -- ++(-0.18,-0.22);
}
\draw[support]
    (0,0) -- ++(-0.55,0.33) -- ++(0,-0.66) -- cycle;
\draw[roller] (-0.68,-0.18) circle (0.13);
\draw[roller] (-0.68, 0.18) circle (0.13);
\draw[thick, draw=black!60] (-0.86,-0.48) -- (-0.86,0.48);
\draw[support]
    (0,-3.5) -- ++(-0.55,0.33) -- ++(0,-0.66) -- cycle;
\draw[roller] (-0.68,-3.32) circle (0.13);
\draw[roller] (-0.68,-3.68) circle (0.13);
\draw[thick, draw=black!60] (-0.86,-3.98) -- (-0.86,-3.02);
\draw[support]
    (0,-1.75) -- ++(-0.55,0.33) -- ++(0,-0.66) -- cycle;
\draw[roller] (-0.68,-1.57) circle (0.13);
\draw[roller] (-0.68,-1.93) circle (0.13);
\draw[thick, draw=black!60] (-0.86,-2.23) -- (-0.86,-1.27);
\foreach \y in {-0.35,-0.10,0.15,0.40}
{
    \draw[thick, draw=black!50] (-0.86,\y) -- ++(-0.22,-0.16);
}
\foreach \y in {-3.85,-3.60,-3.35,-3.10}
{
    \draw[thick, draw=black!50] (-0.86,\y) -- ++(-0.22,-0.16);
}
\foreach \y in {-2.10,-1.85,-1.60,-1.35}
{
    \draw[thick, draw=black!50] (-0.86,\y) -- ++(-0.22,-0.16);
}
\draw[dim] (\xa,0.78) -- (7,0.78);
\node[
    draw=none,
    fill=white,
    inner sep=2pt,
] at ({0.5*(\xa+7)},0.82) {$(1-\ell_x)L$};
\draw[dimtick] (7,1.00) -- (7,0.53);
\draw[dim] (8.5,0) -- (8.5,-3.5);
\node[
    draw=none,
    fill=white,
    inner sep=2pt,
] at (8.4,-1.75) {$L/2$};
\draw[dimtick] (8.25,0) -- (8.75,0);
\draw[dimtick] (8.25,-3.5) -- (8.75,-3.5);
\node[
    align=center,
    fill=white,
    fill opacity=0.92,
    text opacity=1,
    rounded corners=3pt,
    inner xsep=9pt,
    inner ysep=7pt,
    draw=black!12
] at (3.5,-1.72)
{
    \bfseries Design domain
};
\draw[-latex, thick] (-2.5,-3) -- (-1.5,-3);
\draw[-latex, thick] (-2.5,-3) -- (-2.5,-2);
\node[] at (-1.8,-3.25) {$x$};
\node[] at (-2.7,-2.1) {$y$};
\end{tikzpicture}

\caption{{Design domain of Example~I} ($L\times L/2$, right half of the simply supported beam) with a point load $\mathbf{F}$ on the top edge at $\ell_xL$ from the symmetry plane, inclined at the angle $\theta$.}
\label{fig:topopt-beam}
\end{figure}

A simply supported beam is considered in the first example.
Using the symmetry only half of the beam is modeled (Fig.~\ref{fig:topopt-beam}). The left edge is a symmetry plane, the bottom right corner is pinned, and a point load is applied on the top edge at the normalized position $\ell_x\in[0,1]$ ($\ell_x=0$ at the symmetry plane), with direction angle $\theta$ measured from the positive $x$-axis.
The half-domain is discretized by $120\times60$ bilinear quadrilateral elements, and the volume fraction is $v_f=0.5$.
The uncertain material and load magnitude parameters are listed in Table~\ref{tab:ExI_unc}, and four load uncertainty scenarios are defined in Table~\ref{tab:unc_types}. These distributions and scenarios are also used in Example~III.

\begin{table}[!htb]
\centering
\caption{Uncertain material and load magnitude parameters (Examples I and III).}
\label{tab:ExI_unc}
\begin{tabular}{l c c}
\toprule
Parameter & Distribution & Specification \\
\midrule
Young's modulus, $E$ & Lognormal & $\ln E\sim\mathcal{N}(0,0.3^2)$\\
Poisson's ratio, $\nu$ & Uniform & $\mathcal{U}[0.20,0.45]$ \\
Load magnitude, $|\mathbf{F}|$ & Lognormal & $\ln|\mathbf{F}|\sim\mathcal{N}(0,0.3^2)$ \\
\bottomrule
\end{tabular}
\end{table}

\begin{table}[!htb]
\centering
\caption{Types of load uncertainty used in Examples I and III. The uncertainty in $E$, $\nu$ and $|\mathbf{F}|$ (Table~\ref{tab:ExI_unc}) is present in every problem. In Example III, S-1 and S-3 rotate the load direction about the $z$ axis (Section~\ref{sec:exIII}).}
\label{tab:unc_types}
\begin{tabular}{ll}
\toprule
Label & Load uncertainty \\
\midrule
S-0 & Fixed load (only $E$, $\nu$ and $|\mathbf{F}|$ uncertain) \\
S-1 & In-plane angle $\theta\sim\mathcal{N}(\theta_0,(20^\circ)^2)$ \\
S-2 & Load position $\ell_x\sim\mathcal{U}[\ell_{x,0}-0.05,\ \ell_{x,0}+0.05]$ on the loaded edge 
\\
S-3 & In-plane angle $\theta\sim\mathcal{N}(\theta_0,(45^\circ)^2)$ \\
\bottomrule
\end{tabular}
\end{table}

\subsubsection{Dataset}
The dataset contains 6,000 deterministic optimal designs generated using 
SIMP with $p=3$, density filter $r_{\min}=1.5$, 
and uniform initial design. The uncertain parameters are sampled from $\ell_x\sim\mathcal{U}[0,1]$, downward directions with $\theta\in[-150^\circ,-30^\circ]$ uniformly distributed, $\ln E\sim\mathcal{N}(0,0.3^2)$ and $\nu\sim\mathcal{U}[0.20,0.45]$, where $\mathcal{U}(a,b)$ denotes a uniform distribution between $a$ and $b$.
Of these, 5,000 designs are used for training and 1,000 for validation. 
To study the effect of data density, two {smaller training sets} of $N=300$ and $N=100$ designs are drawn from the {5,000 training designs; the full training set is denoted $N=5{,}000$}. 
The 50 test loads are drawn from the 1,000 validation designs, excluding the eight validation designs used to choose the number of screened neighbors; their positions cover $\ell_x\in[0.03,1]$ and their directions $\theta\in[-148^\circ,-31^\circ]$.
Each is combined with the four uncertainty types of Table~\ref{tab:unc_types}, which gives 200 robust problems.
Note that S-3 ($\sigma_\theta=45^\circ$) spreads the load directions beyond the range of the training data.

\subsubsection{Physics-Factorized Latent Generative Model}
\label{sec:exI_model}

The encoder is a five-block convolutional network with $32$, $64$, $128$, $256$ and $512$ channels; each block applies a $3\times 3$ convolution with stride 2 and padding 1, Group Normalization and a SiLU activation.
The flattened features are concatenated with the material descriptor and passed through fully connected layers with $1024$ and $512$ units to the structural head, which outputs $(\muu_s,\log\sigm_s^2)$ with $\dim(\zm_s)=8$.
The decoder receives $[\zm_s;\zm_\ell;\zm_m]^\top\in\mathbb{R}^{8+3+2}$ with the identity maps $\zm_\ell=\mathbf{c}_\ell=(\ell_x,\cos\theta,\sin\theta)$ and $\zm_m=\mathbf{c}_m=(\ln E/0.3,\ (\nu-0.325)/0.072)$, and reconstructs $\hat{\rhoo}\in(0,1)^{60\times 120}$ by fully connected layers, bilinear upsampling with $3\times3$ convolutional refinement, and a final sigmoid.
Both direction components are kept so that the same encoding, the unit direction vector, is used in all examples. It is continuous and one-to-one for any direction, whereas the angle itself jumps at $\pm180^\circ$, and in Example~II, where $\theta$ is normally distributed around $180^\circ$ with a standard deviation of $54^\circ$, neither component alone is one-to-one over the training directions. For the range $\theta\in[-150^\circ,-30^\circ]$ of the present example, 
the second component is redundant here but 
does not restrict the representation. 
The training settings are listed in Table~\ref{tab:train_cfg} of the Supplementary Material.
The validation reconstruction error (\textit{i.e.}, mean squared error per element) is $0.0072$.
The {models trained on the smaller training sets} use the same architecture and settings.

\subsubsection{Results and Discussion}
\label{sec:exI_results}

\begin{figure}[!htb]
\centering
\includegraphics[width=\linewidth]{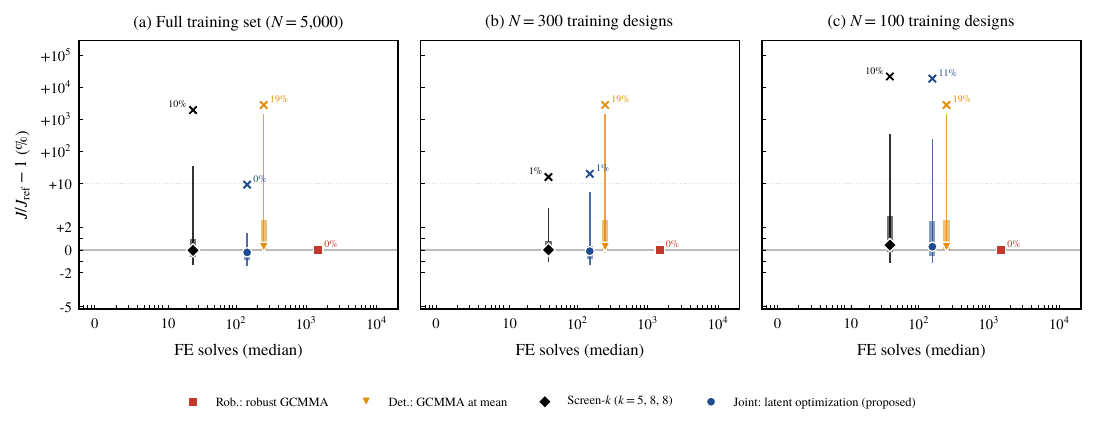}
\caption{Distribution of $J$ relative to robust GCMMA over the 200 problems against the median number of FE solves (log axis), for the {training sets of $N=5{,}000$, $N=300$ and $N=100$ designs} in Example I. Marker: median; thick bar: interquartile range; thin line: 5th--95th percentile; cross: worst case; number: failure rate (share of problems with $r>10\%$). The vertical axis is linear between $-5\%$ and $+5\%$ and logarithmic beyond.}
\label{fig:exI_costq}
\end{figure}

\begin{figure}[!htb]
\centering
\includegraphics[width=\linewidth]{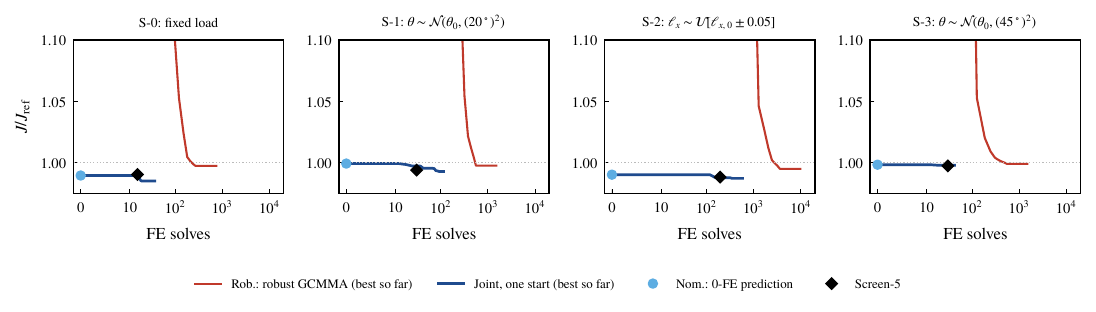}
\caption{Best-so-far $J$ {relative to $J_{\mathrm{ref}}$, the objective of the final robust GCMMA design,} against the number of FE solves for robust GCMMA and for the latent optimization from the nominal start (Joint, one start), for four problems of the fixed nominal loads of Section~\ref{sec:exI_ablation} ({from left to right: S-0 at $(\ell_x,\theta)=(0.25,-135^\circ)$, S-1 at $(0,-90^\circ)$, S-2 at $(0.35,-90^\circ)$ and S-3 at $(0.5,-90^\circ)$}) {in Example I with the full training set}. The 0-FE design and the screened design are shown as points.}
\label{fig:exI_conv}
\end{figure}

{Table~\ref{tab:exI_results} summarizes the 200 problems by uncertainty type and pooled over the four types, for the three training set sizes,} with robust GCMMA (Rob., median 1,476 FE) as the reference{; the 95\% intervals, worst cases and FE counts of each uncertainty type are given in Table~\ref{tab:exI_detail} of the Supplementary Material, as for the other examples}.
Figure~\ref{fig:exI_costq} shows the distribution of the results against the cost, and Figure \ref{fig:exI_conv} the best-so-far objective against the number of FE solves for four problems.
Designs for the four fixed nominal loads of Section~\ref{sec:exI_ablation}, which are chosen for illustration and are not part of the random test set, are shown in Figure \ref{fig:exI_gal0} and further designs in Figs.~\ref{fig:exI_gal1}--\ref{fig:exI_gal_dense3} of the Supplementary Material. 

{
\begin{table}[!htb]
\centering
\caption{Median of $r$ (\%) and failure rate ($r>10\%$, \%) relative to Rob.\ in Example~I, for each uncertainty type (50 problems) and for all four types together (200 problems), with the three training sets. FE: median number of FE solves over the 200 problems. Negative values are improvements. Joint: latent optimization from multiple starts; the results of NN, Nom.\ and the optimization from one start are given in Table~\ref{tab:exI_detail} of the Supplementary Material.}
\label{tab:exI_results}
\setlength{\tabcolsep}{2.4pt}
\footnotesize
\begin{tabular}{llrrrrrrrrrrr}
\toprule
 &  & \multicolumn{2}{c}{S-0} & \multicolumn{2}{c}{S-1} & \multicolumn{2}{c}{S-2} & \multicolumn{2}{c}{S-3} & \multicolumn{2}{c}{All} & \\
\cmidrule(lr){3-4}\cmidrule(lr){5-6}\cmidrule(lr){7-8}\cmidrule(lr){9-10}\cmidrule(lr){11-12}
Training set & Method & Median & $>10\%$ & Median & $>10\%$ & Median & $>10\%$ & Median & $>10\%$ & Median & $>10\%$ & FE \\
\midrule
--- & Rob.\ (reference) & 0 & --- & 0 & --- & 0 & --- & 0 & --- & 0 & --- & 1,476 \\
--- & Det. & $0.00$ & 0 & $+0.06$ & 12 & $+1.58$ & 44 & $+1.17$ & 20 & $+0.26$ & 19.0 & 248 \\
\midrule
\multirow{2}{*}{$N=5{,}000$} & Screen-5 & $-0.16$ & 0 & $-0.08$ & 4 & $+0.08$ & 18 & $+0.36$ & 20 & $-0.04$ & 10.5 & 30 \\
 & \textbf{Joint} & $-0.33$ & 0 & $-0.36$ & 0 & $+0.10$ & 0 & $-0.20$ & 0 & $-0.21$ & 0.0 & 144 \\
\midrule
\multirow{2}{*}{$N=300$} & Screen-8 & $-0.03$ & 0 & $-0.08$ & 2 & $+0.39$ & 0 & $+0.17$ & 2 & $+0.01$ & 1.0 & 48 \\
 & \textbf{Joint} & $-0.08$ & 0 & $-0.30$ & 0 & $+0.27$ & 2 & $-0.18$ & 2 & $-0.10$ & 1.0 & 150 \\
\midrule
\multirow{2}{*}{$N=100$} & Screen-8 & $+0.28$ & 10 & $+0.34$ & 10 & $+0.80$ & 12 & $+0.72$ & 10 & $+0.43$ & 10.5 & 48 \\
 & \textbf{Joint} & $+0.39$ & 12 & $-0.13$ & 10 & $+0.74$ & 14 & $-0.10$ & 8 & $+0.29$ & 11.0 & 156 \\
\bottomrule
\end{tabular}
\end{table}
}

With 5,000 training designs, the proposed approach (Joint) gives a median objective $0.21\%$ below robust GCMMA (95\% interval $[-0.52,-0.03]\%$) at 144 FE solves, compared with 1,476 for the reference, \textit{i.e.}, approximately 10 times fewer solves. The two methods are therefore close in the median, and the sub-percent differences in individual problems are consistent with different local optima rather than evidence of global optimality. The principal difference between ``Joint'' and the other inexpensive procedures lies in the upper tail of the distribution. Joint stays within 10\% of the reference objective in all 200 problems, with a largest difference of $+9.3\%$. Screening five nearby designs gives a similar median ($-0.04\%$) at 30 solves, but exceeds the reference by more than 10\% in 10.5\% of the problems, with a largest difference of $+2{,}006\%$. Joint gives a lower objective than screening in 80\% of the problems and than mean-value GCMMA in 94\%.

The latent optimization is responsible for this reduction of the tail. The 0-FE design alone exceeds the reference by more than 10\% in 18.5\% of the problems, and the optimization improves it in 91\% of the problems. The multiple starts contribute to this reduction; from the nominal start only, the optimization gives a median of $-0.05\%$ at 54 solves and a failure rate of 1.5\% (largest $+16\%$), and the multi-start result is lower in 68\% of the problems and higher in 10.5\%. Under an uncertain load, the selected start is a virtual load start in 50--62\% of the problems and a random start in 24--30\%. The effect is largest under load position uncertainty (S-2), where mean-value GCMMA exceeds the 10\% threshold in 44\% of the problems and screening in 18\%, while the largest difference for Joint is $+2.0\%$. Under the wide direction spread scenario S-3, which extends beyond the directions of the training data, the corresponding shares are 0\% for Joint (largest $+9.3\%$), 20\% for mean-value GCMMA (largest $+2{,}881\%$) and 20\% for screening (largest $+78\%$).

{Table~\ref{tab:exI_results} also separates the results by uncertainty type.} Under S-0 the load is fixed and only its magnitude is random, so the robust objective is a constant multiple of the compliance and the robust and deterministic optima coincide. As a result, Det.\ reproduces Rob.\ to within 0.01\% in the median, and every method with the full training set stays below the 10\% threshold in all 50 problems (largest difference $+6.6\%$, for NN). This scenario therefore checks that the latent optimization does not lose accuracy when robustness is not required, and Joint gives the lowest median ($-0.33\%$). The differences between the methods appear once the load itself is uncertain. Under S-1, Joint has the lowest median ($-0.36\%$) and no failure (largest $+3.9\%$), against a failure rate of 4\% for screening (largest $+32\%$) and 12\% for Det.\ (largest $+1{,}442\%$). Under S-2, where Rob.\ requires a median of 9,633 FE solves, Joint stays within 10\% of the reference in all 50 problems with 858 solves, whereas Det.\ fails in 44\% and screening in 18\%; its median ($+0.10\%$) is close to that of screening ($+0.08\%$), so the gain is mostly in the tail rather than in the typical problem. Under S-3, Joint gives a lower objective than screening in 94\% of the problems and than Det.\ in all 50. With the full training set, Joint thus has the lightest tail in every scenario with an uncertain load, and the optimization improves the 0-FE prediction in 90\% (S-1), 96\% (S-2) and 94\% (S-3) of the problems. 

{With $N=300$ training designs, the results depend on the scenario.} Joint keeps the lowest median under S-1 and S-3, and under S-2 it gives a lower objective than screening in half of the problems (failure rate 2\% against 0\%). With $N=300$, the advantage over screening is therefore concentrated in the direction scenarios; with $N=100$ the two methods have similar failure rates in all four scenarios.

With 300 and 100 designs in the training data, Joint retains medians of $-0.10\%$ and $+0.29\%$ relative to robust GCMMA at 150--156 solves, comparable to screening ($+0.01\%$ and $+0.43\%$), and gives a lower objective than screening in 64\% and 63\% of the problems. Under direction uncertainty with 300 designs for training, its median is $-0.30\%$ (S-1) and $-0.18\%$ (S-3). The smaller training sets, however, increase the upper tail. Joint exceeds the 10\% threshold in 1.0\% of the problems with 300 designs and 11\% with 100, compared with 1.0\% and 10.5\% for screening, and its largest difference with 300 designs is $+20\%$, compared with $+16\%$. This behavior is expected, since screening returns designs optimized for nearby loads, whereas the decoder interpolates between fewer designs. This loss of accuracy is consistent with the increased sensitivity of the sparse data decoders to the modulus input, which should not change the layout under the stiffness scaling approximation (see Section~\ref{sec:compliance_scaling}). A one-standard deviation change of $\ln E$ changes 0.3--0.4\% of the projected elements with the full training set, but 2.6\% with $N=300$ and 5.5--6.0\% with $N=100$. With 100 designs, all ten problems in which Joint exceeds the reference by more than 100\% have $\ell_x\ge0.967$, almost directly above the pinned support, in a region of the load space not covered by the 100 designs; screening fails in the same ten problems. For sparse data, screening therefore gives a similar tail at fewer solves, while the latent optimization is preferable when the training set covers the load space densely. Relative to the nominal prediction, the optimization still reduces the failure rate from 23.5\% to 1.0\% ($N=300$) and from 31.5\% to 11\% ($N=100$); what the smaller training sets remove is the advantage over screening, not the benefit of the optimization.

The mean-value GCMMA design has a median difference of $+0.26\%$ at 248 solves, but exceeds the reference by more than 10\% in 19\% of the problems, mostly under load windows and wide direction spreads, with a largest difference of $+2{,}881\%$. In these problems, the local support near the non-nominal load nodes is insufficient, a feature that is difficult to distinguish at the scale of a design plot. Nearest-design retrieval produces large objective increases for all three {training set sizes}, with maxima of $+3{,}672\%$, $+32{,}314\%$, and $+22{,}451\%$. Screening excludes most of these candidates through additional FE evaluations, but still exceeds the reference by more than 100\% in 8 of the 200 problems with the full {training set}.

\begin{figure}[!htb]
\centering
\includegraphics[width=\linewidth]{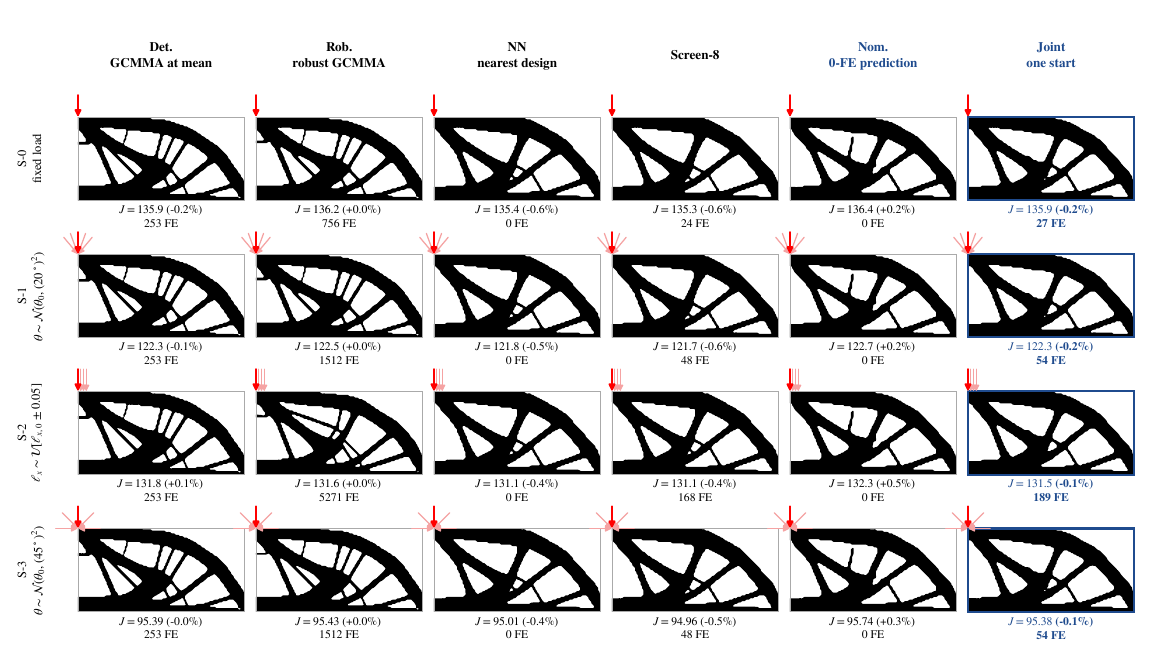}
\caption{Designs {obtained with $N=300$ training designs for the} fixed nominal load $(\ell_x,\theta)=(0,-90^\circ)$ in Example I. Rows: uncertainty types {S-0--S-3}. Columns: Det., Rob., NN, Screen-8, Nom.\ and Joint from the nominal start only (Joint, one start; see Table~\ref{tab:methods}). Below each design: $J$, the change relative to {Rob.}, and the FE count. Solid red arrow: nominal load; light red arrows: load uncertainty. 
}
\label{fig:exI_gal0}
\end{figure}

\subsubsection{Ablation Studies} 
\label{sec:exI_ablation}

The ablations examine structural-physical coupling, direct conditioning, the contribution of the structural coordinates, structural latent dimension, and adversarial regularization. Except where stated otherwise, they use 16 problems built from four fixed nominal loads, $(\ell_x,\theta)=(0,-90^\circ)$, $(0.25,-135^\circ)$, $(0.35,-90^\circ)$ and $(0.5,-90^\circ)$, combined with {S-0 to S-3}.

\paragraph{Dependence of inferred {coordinates}:} 
A comparison VAE is trained to infer all three {groups of latent coordinates}, with dimensions $(32,4,2)$, and uses auxiliary heads to predict loading and material descriptors. A radial basis kernel ridge regression $\zm_s\approx f(\zm_\ell,\zm_m)$, selected by five-fold cross-validation, explains 98.6\% of {the variance of the structural coordinates} on 100 held-out designs for the full training set (Table~\ref{tab:coupling} of the Supplementary Material). Substituting the regression prediction changes 0.6\% of projected elements. The reported median change in the relative robust objective is 0.02 percentage points. With 300 and 100 designs, the held-out $R^2$ decreases to 0.782 and 0.770, respectively. These results indicate substantial dependence between the inferred structural and physical {coordinates}, while the sparse data results also reflect regression error.

Inverting the physical prediction heads from a generic prior introduces a further difficulty: the inferred load {coordinates} lie away from {those of the encoded training designs} (median relative distance 0.24), the median objective increases by a further 3.9\%, and more than 10\% of the decoded designs are disconnected. Anchoring the inversion to nearby encoded designs reduces this problem but retains a dependence on {training coverage}.

\paragraph{Direct versus inferred physical conditioning:} 
For the inferred model, the initial structural coordinates are the inverse-distance weighted average of the {encoded coordinates of the $k$ training designs with the nearest loads}. The physical heads are inverted at the queried load and reference material, using the {mean coordinates of these neighbors} as a prior. {Optimization over the structural coordinates} then gives median differences of $+0.25\%$, $+0.65\%$, and $+0.32\%$ relative to robust GCMMA for the full, $N=300$, and $N=100$ {training sets} (see Table~\ref{tab:ablation}), improving on screening in at most 4 of 16 problems.

Replacing the initial structural coordinates by $f(\zm_\ell,\zm_m)$ removes {the retrieval of structural coordinates} but still requires inversion of the physical heads. For the full {training set}, this initialization is approximately 8\% above the reference objective. Robust optimization recovers similar final accuracy at two to three times the FE cost. Direct physical conditioning gives an initial design from the query itself and yields the lower median objectives listed in Table~\ref{tab:ablation}. The random-field and three-dimensional examples further test this distinction under sparser condition space coverage.

\paragraph{Structural dimension and adversarial regularization:}
With 32 structural dimensions and no adversary, the largest relative difference is $+461\%$ for the nominal prediction and $+3.5\%$ after the optimization from the nominal start. An adversarial weight of $\lambda_{\mathrm{adv}}=1$ reduces the latter to $-0.11\%$. However, the eight-dimensional model provides comparable performance without adversarial training and is used for the principal comparisons in this example. 

\begin{table}[!htb]
\centering
\caption{{Ablation of the latent factorization on the 16 problems of the four fixed nominal loads in Example~I}: $J$ relative to robust GCMMA, median over 16 problems (median FE in parentheses). Inferred model: $k=5$, 8 and 1 neighbors for the full, $N=300$ and $N=100$ {training sets}; {optimization} over $\zm_s$. Explicit model: optimization over $\zm_s$ and the virtual load from the nominal start (Joint, one start).}
\label{tab:ablation}
\setlength{\tabcolsep}{4pt}
\begin{tabular}{llccc}
\toprule
Physical {coordinates} & Latent start and {optimization} & {$N=5{,}000$} & $N=300$ & $N=100$ \\
\midrule
Inferred & $k$ nearest {encoded designs}, heads inverted & $+0.25\%$ (42) & $+0.65\%$ (63) & $+0.32\%$ (63) \\
Inferred & $\zm_s=f(\zm_\ell,\zm_m)$, heads inverted & $+0.29\%$ (114) & $+0.64\%$ (87) & $+0.64\%$ (114) \\
\midrule
\textbf{Explicit (proposed)} & \textbf{Joint}\textbf{, one start} {($\zm_s$ and virtual load)} & $\mathbf{-0.70\%}$ (60) & $\mathbf{-0.68\%}$ (54) & $\mathbf{-0.43\%}$ (52) \\
\bottomrule
\end{tabular}
\end{table}

\subsection{Example II: Two-Dimensional Cantilever Beam with a Random Modulus Field}
\label{sec:exII}

\subsubsection{Problem Description}

The second example uses a square cantilever beam whose left edge is fixed, discretized by $128\times128$ bilinear elements, with volume fraction $v_f=0.25$.
A point load is applied at an interior node at the normalized position $(\ell_x,\ell_y)$, with $\ell_y$ measured from the top edge, in the direction $\theta$.
Young's modulus is a random field with mean one, standard deviation $\sigma_E=0.3$ and the separable exponential correlation $\exp(-|\Delta x|/\ell_c-|\Delta y|/\ell_c)$ with $\ell_c=0.2$ on the unit square, represented by a truncated Karhunen--Lo\`{e}ve (KL) expansion,
\begin{equation}
  \label{eq:kl}
  E(\mathbf{x}_e;\boldsymbol{\chi}) =
    \max\Big(1 + \sigma_E\textstyle\sum_{k=1}^{M}\chi_k\phi_k(\mathbf{x}_e),\; 0.01\Big),
    \qquad \boldsymbol{\chi}\sim\mathcal{N}(\mathbf{0},\mathbf{I}_M),
\end{equation}
where $\phi_k$ are the KL modes \citep{ghanem1991stochastic} scaled by the square roots of the eigenvalues of the correlation operator and evaluated at the element centroids $\mathbf{x}_e$. Because the correlation is separable, the modes are products of the one-dimensional eigenfunctions, which are computed by the Nystr\"{o}m method on the 128 centroid coordinates. The $M=528$ modes with the largest eigenvalues are retained, which capture 95\% of the variance $\sigma_E^2$. 
The load magnitude is lognormal, $\ln|\mathbf{F}|\sim\mathcal{N}(0,0.3^2)$, and handled exactly, and Poisson's ratio is fixed at $\nu=0.3$.
The modulus field is sampled using 16 scrambled Sobol' realizations of $\boldsymbol{\chi}$ to define the objective during optimization, and an independent set of 128 realizations is used for scoring. 

\begin{figure}[!htb]
\centering
\includegraphics[width=\linewidth]{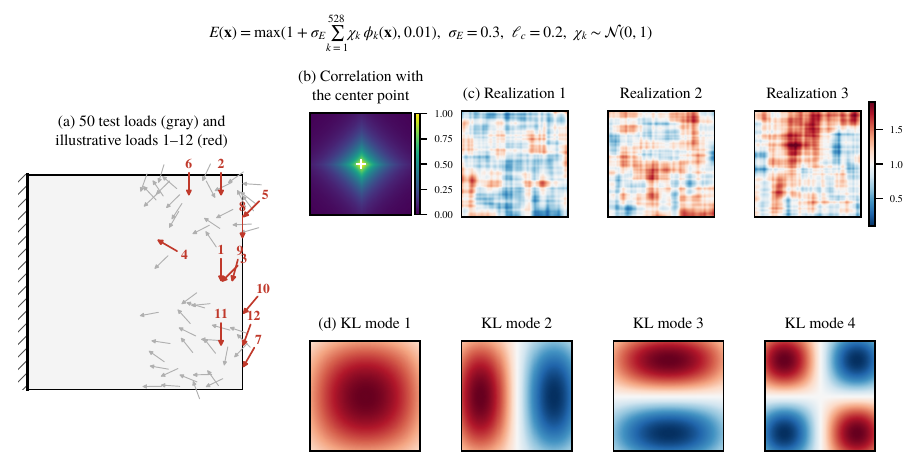}
\caption{{Design domain and random modulus field in Example~II}: (a) design domain, the 50 test loads ({gray}) and the twelve illustrative loads of Figs.~\ref{fig:exII_gal_a} and~\ref{fig:exII_gal_b} of the Supplementary Material (red, numbered); (b) correlation of $E(\mathbf{x})$ with its value at the center of the domain (+); 
(c) three realizations of the field; (d) the first four KL modes. 
}
\label{fig:kl_setup}
\end{figure}

The dataset contains 11,000 deterministic optimal designs, each computed by deterministic GCMMA (the optimizer of {Det.} below) for a sampled load ($\ell_x\sim\mathcal{U}[0.5,1]$, $\ell_y\sim\mathcal{U}[0,1]$, $\theta\sim\mathcal{N}(\pi,(0.3\pi)^2)$) and a sampled field realization. 
5/6th of the designs {form the training set}.
The 50 test loads are drawn from the 
remaining 1/6th validation designs; only the load of each validation design is used.
{Each test load defines {four} robust problems: S-0, in which only the field and the load magnitude are uncertain; S-1 and S-3 of Table~\ref{tab:unc_types}, in which the in-plane load direction is also uncertain, $\theta\sim\mathcal{N}(\theta_0,\sigma_\theta^2)$ with $\sigma_\theta=20^\circ$ and $45^\circ$; and S-2, in which the load position is uncertain. Because the load is interior, the window of S-2 extends in both coordinates, $(\ell_x,\ell_y)\sim\mathcal{U}([\ell_{x,0}\pm0.05]\times[\ell_{y,0}\pm0.05])$, truncated to the domain. This gives {200} problems. Under S-1 and S-3, each field realization requires two right-hand sides, and the direction enters through seven-point Gauss--Hermite quadrature; under S-2, the position enters through the $3\times3$ Gauss--Legendre product rule on the window, with nine right-hand sides} (see Appendix~\ref{app:moments}). 
Twelve further load cases, used for the ablation with inferred physical {coordinates}, are listed in Table~\ref{tab:kl_cases} of the Supplementary Material.

\subsubsection{Physics-Factorized Latent Generative Model}
\label{sec:exII_model}

The encoder receives the design and the modulus field as two image channels and has the same five-block convolutional structure as in Example~I (adaptive strides, base width 32 channels, Group Normalization, SiLU), with $\dim(\zm_s)=16$.
Two variants of the decoder input are compared: \emph{load only}, $(\zm_s,\zm_\ell)$ with $\zm_\ell=\mathbf{c}_\ell=(\ell_x,\ell_y,\cos\theta,\sin\theta)$, in which $\zm_s$ would have to carry the field-induced variations of the design; and \emph{load + field}, $(\zm_s,\zm_\ell,\zm_m)$, in which $\zm_m=g_m(\boldsymbol{\chi})\in\mathbb{R}^8$ compresses the 528 KL coefficients through a fully connected network with one hidden layer of 128 SiLU units, trained jointly with the encoder and decoder.
Both are trained with the loss \eqref{eq:pflsm_loss} and a schedule similar to that of Example~I.
The validation reconstruction error is $0.066$ for load + field and $0.042$ for load only. For load + field, the error on the training designs is approximately $0.005$: each training design is paired with its own realization of the 528 coefficients, which allows the decoder to fit individual training designs rather than the field-to-design relation. 
The latent {optimization} fixes the material coordinates at the mean field, $\bar{\zm}_m=g_m(\mathbf{0})$.
As an ablation, the model with inferred physical {coordinates} ($\dim(\zm_s,\zm_\ell,\zm_m)=(32,4,8)$, auxiliary heads predicting the load and the 528 KL coefficients) is used with the neighbor start of Section~\ref{sec:exI_ablation} ($k=5$; load head inverted at the query load, field head at $\boldsymbol{\chi}=\mathbf{0}$), followed by {latent optimization} over $\zm_s$ on the 16-realization objective, and with the refinement of Section~\ref{sec:refinement} on the same realizations.

The baseline,
robust GCMMA ({Rob.}), uses 16 field realizations resampled at every iteration, {each with the seven direction nodes under S-1 and S-3\ {and the nine position nodes under S-2}}; because its objective is noisy, the final design is selected among the last 10 iterates with a fixed 16-realization estimator. 
GCMMA at the mean field ({Det.}, median 266 FE solves) {is deterministic at the nominal load and the mean field, so its design is the same for {S-0--S-3}; under S-0 it} provides an additional reference because its designs perform well under the independent robust evaluation, as discussed below.
Screening evaluates the five nearest {training} designs with the 16-realization objective (80 FE under {S-0, 160 under S-1 and S-3, and 720 under S-2}).
Element-space refinement (Section~\ref{sec:refinement}) of the single start Joint design (Joint+Ref., one start) and, as a control, of the screened design (Screen-5+Ref.), using 30 iterations of the procedure of Rob., with $\beta=4$ for 10 iterations and $\beta=8$ thereafter, started from the volume-matched design, is reported in the Supplementary Material.

\subsubsection{Results and Discussion}
\label{sec:exII_results}

{
\begin{table}[!htb]
\centering
\caption{Median of $r$ (\%) and failure rate ($r>10\%$, in \%) relative to Rob.\ in Example~II, for each uncertainty type (50 problems) and for all four types together (200 problems). All designs are scored with 128 independent field realizations, combined with the direction nodes under S-1 and S-3 and the position nodes under S-2. Joint (latent optimization from multiple starts) uses the load + field model, and Det.\ is a single design per load, computed at the nominal load and the mean field. FE: median number of right-hand sides over the 200 problems. The results of the other methods, including the load-only model, are given in Table~\ref{tab:exII_detail} of the Supplementary Material.}
\label{tab:exII_results}
\setlength{\tabcolsep}{2.4pt}
\footnotesize
\begin{tabular}{lrrrrrrrrrrr}
\toprule
 & \multicolumn{2}{c}{S-0} & \multicolumn{2}{c}{S-1} & \multicolumn{2}{c}{S-2} & \multicolumn{2}{c}{S-3} & \multicolumn{2}{c}{All} & \\
\cmidrule(lr){2-3}\cmidrule(lr){4-5}\cmidrule(lr){6-7}\cmidrule(lr){8-9}\cmidrule(lr){10-11}
Method & Median & $>10\%$ & Median & $>10\%$ & Median & $>10\%$ & Median & $>10\%$ & Median & $>10\%$ & FE \\
\midrule
Rob.\ (reference) & 0 & --- & 0 & --- & 0 & --- & 0 & --- & 0 & --- & 9,184 \\
Det. & $-1.77$ & 0 & $+44.3$ & 66 & $+2.42$ & 38 & $+155$ & 76 & $+4.31$ & 45.0 & 266 \\
\midrule
Screen-5 & $+0.06$ & 2 & $+27.3$ & 60 & $+2.63$ & 36 & $+78.4$ & 78 & $+3.60$ & 44.0 & 160 \\
\textbf{Joint} & $-0.69$ & 4 & $+8.09$ & 46 & $+1.40$ & 16 & $+3.27$ & 28 & $+1.73$ & 23.5 & 800 \\
\bottomrule
\end{tabular}
\end{table}
}

{Table~\ref{tab:exII_results} summarizes the results from the {four} uncertainty types, and Table~\ref{tab:exII_detail} of the Supplementary Material gives the intervals and worst cases. 
In every uncertainty type, the load + field model gives a lower objective than the load only model with the same optimization from the nominal start, in 68\%, 68\%, 66\% and 66\% of the problems under {S-0--S-3}, and a lower median (by 0.3, 23, 8 and 35\%); its 0-FE designs are likewise better in 68\%, 64\% and 62\% of the problems {under S-0, S-1 and S-3, and in 50\% under S-2}. Explicit conditioning on the field thus improves the designs whether or not the load is also uncertain. The row of Det.\ reflects a property of the problem rather than a competing robust method: for the stationary field of this example, the robust optimum under S-0 lies close to the mean-field optimum, 
which mean-field GCMMA computes with a noise-free objective, whereas Rob.\ optimizes a sampled estimate (see below). The same Det.\ design is $44\%$ and $155\%$ above Rob.\ in the median once the load direction is uncertain, and more than 100\% above it in 34\% of the problems once the load position is uncertain}.

\begin{figure}[!htb]
\centering
\includegraphics[width=\linewidth]{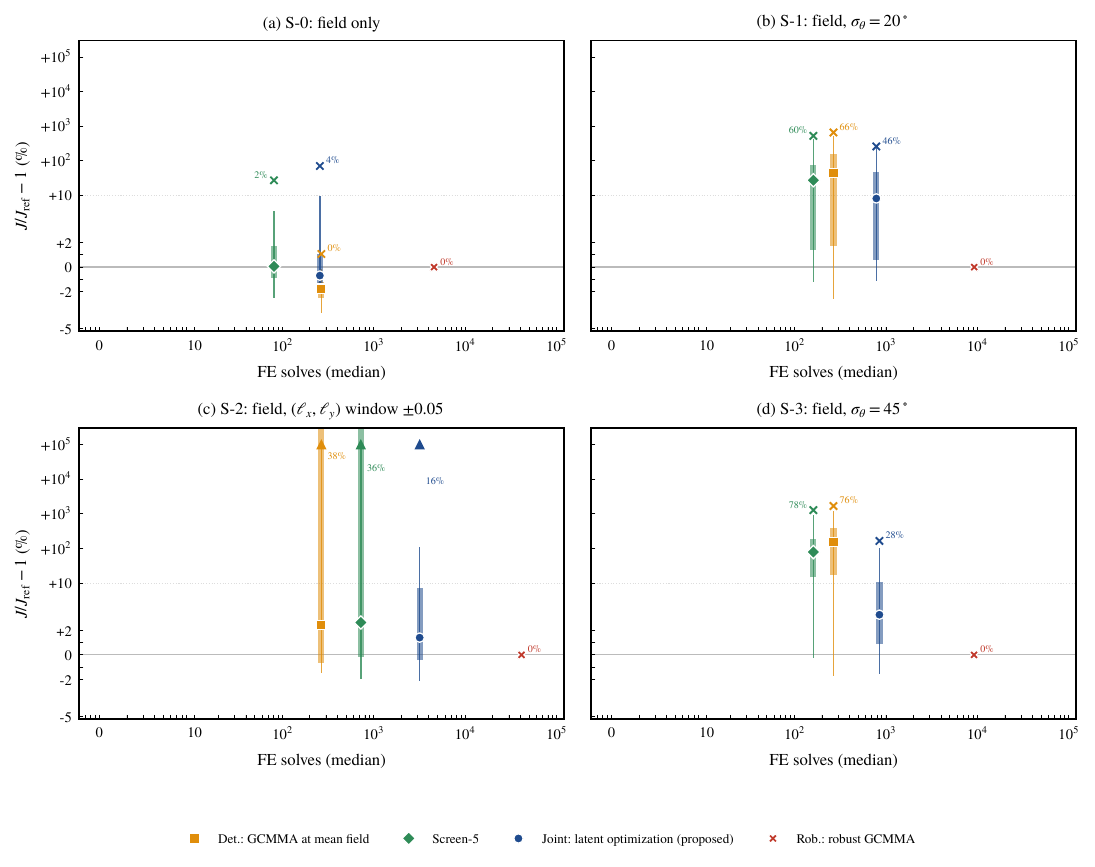}
\caption{{Distribution of $J$ relative to robust GCMMA over the 50 problems of each uncertainty type in Example~II}, (a) {S-0, (b) S-1, (c) S-2 and {(d)} S-3}, against the median number of FE solves; markers and bars as in Fig.~\ref{fig:exI_costq}. {In (c), triangles mark worst cases above $10^5\%$ (a load node without material), and the bars are cut at that level.}}
\label{fig:exII_costq}
\end{figure}

Under the field-only uncertainty S-0, the load and field model with the joint optimization (Joint) gives a median objective $0.69\%$ below robust GCMMA (95\% interval $[-1.19,-0.13]\%$) at 256 FE solves, approximately 18 times fewer than the 4,552 of robust GCMMA under S-0 (Table~\ref{tab:exII_detail} of the Supplementary Material). It exceeds robust GCMMA by more than 10\% in 4\% of the problems, with a largest difference of $+70\%$, and gives a lower objective than screening in 66\% of the problems. From the nominal start only, the median is $-0.36\%$ at 112 solves and the failure rate 6\%, against 22\% for the load-only model, despite the larger reconstruction error of the load + field model, indicating that the material coordinates carry design relevant information when the material is spatially varying. The remaining failures are decoded designs that lack members which the optimization over the load coordinates does not create (see below); returning the better of the single start Joint design and the screened design (Best-of), or refining the single start design in element space, removes them at 192 and 2,368 solves (Supplementary Material). The cost comparison is shown in Fig.~\ref{fig:exII_costq}, and the designs for twelve illustrative loads, which are not part of the random test set, in Figs.~\ref{fig:exII_gal_a} and~\ref{fig:exII_gal_b} (the latter in the Supplementary Material).

\begin{figure}[!htb]
\centering
\includegraphics[width=0.92\linewidth]{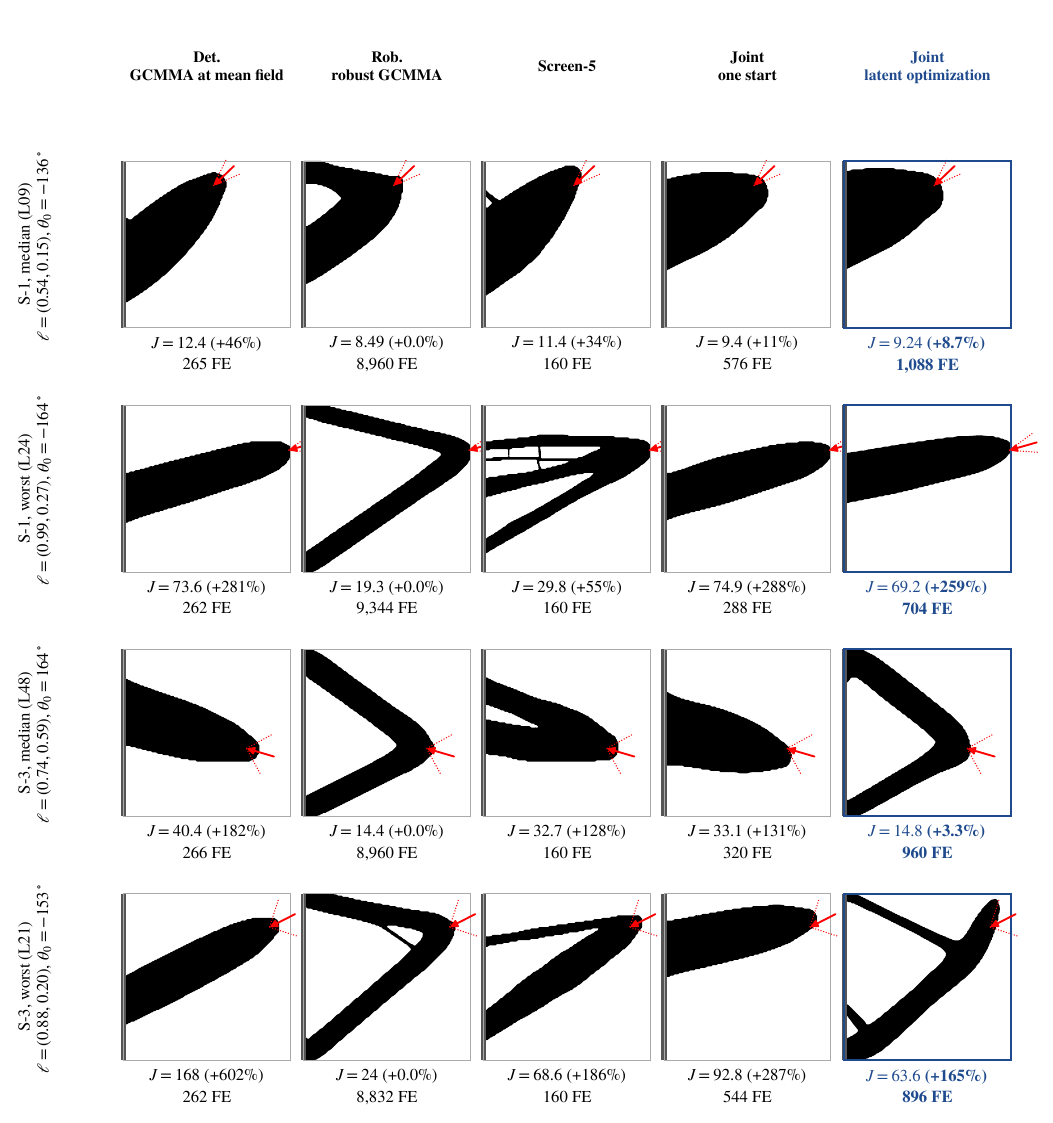}
\caption{{Designs under an uncertain load direction in Example~II}. The test problems with the median and the largest difference of Joint from robust GCMMA under S-1 and S-3 (rows; dotted lines: $\theta_0\pm\sigma_\theta$). Columns: Det., Rob., Screen-5, Joint from the nominal start only (Joint, one start) and Joint. Below each design: $J$, the change relative to robust GCMMA, and the FE count. The robust designs add a second member, which the multi-start optimization recovers in the median problem under S-3 but not in the worst problems.}
\label{fig:exII_gal_dir}
\end{figure}

An uncertain load direction, however, changes the comparison (S-1 and S-3 in Table~\ref{tab:exII_results}). GCMMA at the mean field now exceeds robust GCMMA by $44\%$ and $155\%$ in the median and by more than 10\% in 66\% and 76\% of the problems. For most loads of this example, the deterministic optimum is a single member aligned with the load, whereas the robust optimum under a direction spread is a two-member truss that also carries the transverse load component (Fig.~\ref{fig:exII_gal_dir}). From the nominal start, the latent optimization stays close to the single member and remains $26\%$ and $78\%$ above robust GCMMA in the median, as does screening ($27\%$ and $78\%$). The virtual load starts reach two-member layouts: the multi-start optimization selects a rotated-load start in 70\% (S-1) and 86\% (S-3) of the problems and reduces the median difference to $8.1\%$ and $3.3\%$ at 784 and 848 solves, approximately 12 and 11 times fewer than the 9,200 of robust GCMMA. It gives a lower objective than mean-field GCMMA in 76\% and 92\% of the problems, and lower medians than the element-space refinement of the single start design ($10\%$ and $18\%$ at about 4,800 solves; Supplementary Material). 
The failure rates are 46\% and 28\%, against 66\% and 76\% for mean-field GCMMA, and in the worst problems the decoded designs remain close to a single member. Note that the marginal advantage of mean-field GCMMA under S-0 may partly reflect sampling noise rather than an inherent advantage of neglecting material uncertainty, whereas mean-field GCMMA performs poorly under S-1 and S-3, exposing its fundamental limitations in accommodating load uncertainty.

{\paragraph{Uncertain load position:}
Under S-2, the load moves over nine nodes around its nominal position, and a design that leaves any of these nodes without material has a compliance several orders of magnitude above that of Rob.\ (Fig.~\ref{fig:exII_gal_pos} in Appendix~\ref{app:galleries}). Such failures, with $r>100\%$, occur in 17 of the 50 problems for Det.\ and 14 for screening; the latent optimization from the nominal start reduces them to 10 and the multi-start optimization to 4. Joint has a median of $+1.40\%$ and a failure rate of 16\% at 3,168 right-hand sides, 13 times fewer than the 41,184 of Rob.; Det.\ and screening have medians of $+2.4\%$ and $+2.6\%$ and failure rates of 38\% and 36\%. The selected start is a shifted-load start in 40\% of the problems and a random start in 48\%. Refinement of the single start design removes the failures with $r>100\%$ at about half the right-hand sides of Rob.\ (Supplementary Material). In the worst problem, the multi-start design leaves the window nodes at the free edge without material; as under S-1 and S-3, the robust designs must carry material that the deterministic training designs, each optimized for a single load position, do not always contain.}


On the 12 ablation load cases of Table~\ref{tab:kl_cases} of the Supplementary Material (S-0), the nearest-design initialization of the model with inferred physical {coordinates} gives a median difference of $+2{,}354\%$ relative to mean-field GCMMA, including disconnected designs. {Optimization over the structural coordinates} reduces this to $+23\%$ at 640 solves; subsequent refinement gives $+2.7\%$ at 2,448 solves. On the same cases, the explicitly conditioned method from the nominal start gives $+0.60\%$ at 112 solves and improves on the refined comparison in 11 of 12 cases. The degradation of the inferred model is consistent with sparse coverage of the joint load and 528-coefficient field condition.
Under {S-0}, nearest-design retrieval exceeds robust GCMMA by more than 10\% in 16\% of the problems, with objective values up to approximately $5\times10^{9}\%$ above the reference. Screening avoids these failures at 80 solves (2\% of problems above 10\%, largest difference $+27\%$). The largest error of the proposed method occurs for a load near the top of the free end, at $(\ell_x,\ell_y)=(0.99,0.08)$ with $\theta_0=142^\circ$, for which both GCMMA designs contain thin bracing members near the load, which the decoder does not reproduce and the {optimization} over the four load coordinates does not create, so that the latent design is $70\%$ above robust GCMMA. Screening and element-space refinement reduce this difference to $-1.9\%$ and $-0.2\%$(Supplementary Material). For the twelve illustrative loads, the latent design from the nominal start lies between $-5.1\%$ and $+10.1\%$ of robust GCMMA; the largest difference, for load 5 at the free edge, again involves members near the load that the decoded design lacks.

\begin{figure}[!htb]
\centering
\includegraphics[width=\linewidth]{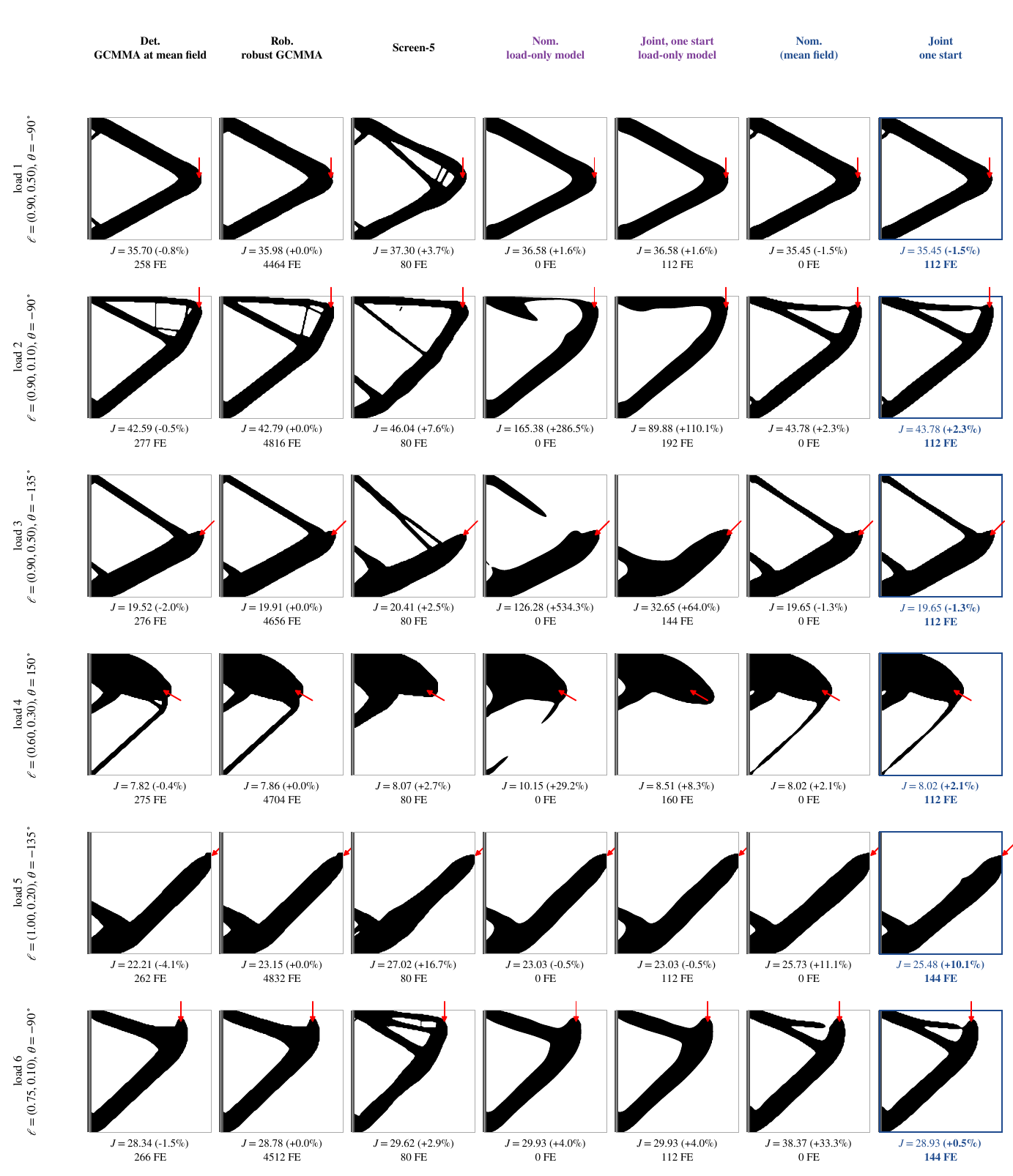}
\caption{{Designs for the illustrative loads 1--6 in Example~II} (rows; positions in Fig.~\ref{fig:kl_setup}a). Columns: {Det., Rob., Screen-5, Nom.\ and Joint with the load-only model, and Nom.\ (at the mean field) and Joint with the load + field model; Joint from the nominal start only (Joint, one start)}. Below each design: $J$ (128 independent field realizations), the change relative to robust GCMMA, and the FE count. The {Joint} designs are shown after removal of floating islands (Appendix~\ref{sec:protocol}).}
\label{fig:exII_gal_a}
\end{figure}

\subsection{Example III: Three-Dimensional Cantilever Plate}
\label{sec:exIII}

\subsubsection{Problem Description}

The third example is a thin cantilever plate discretized by $32\times32\times4$ eight-node hexahedral elements, clamped on the face $x=0$, with volume fraction $v_f=0.2$.
A point load is applied at a node with normalized position $(\ell_x,\ell_y,\ell_z)$, where $\ell_y$ is counted from the top, and unit direction $\mathbf{d}$.
The uncertain material and load magnitude parameters are those of Table~\ref{tab:ExI_unc}, and the load uncertainty types are those of Table~\ref{tab:unc_types}.
For {S-1 and S-3}, the load direction is rotated about the $z$ axis by an angle $\delta\sim\mathcal{N}(0,\sigma_\theta^2)$, which keeps its out-of-plane component $d_z$ such that $\mathbf{d}(\delta)=\cos\delta\,\mathbf{a}+\sin\delta\,\mathbf{b}+\mathbf{e}$ with $\mathbf{a}=(d_x,d_y,0)$, $\mathbf{b}=(-d_y,d_x,0)$ and $\mathbf{e}=(0,0,d_z)$.
The compliance  therefore has a quadratic form in $(\cos\delta,\sin\delta,1)$, so three unit load solves per value of $\nu$ (two if $d_z=0$) give the seven-point Gauss--Hermite quadrature in $\delta$.

The dataset contains 1,000 deterministic optimal designs 
using SIMP with $p=3$, $r_{\min}=1.5$ 
for loads with $\ell_x\sim\mathcal{U}[0.5,1]$, $\ell_y,\ell_z\sim\mathcal{U}[0,1]$ and directions uniformly distributed on the sphere, and for sampled $E$ and $\nu$.
A random 90/10 split gives 900 training designs, which are also the candidates for retrieval, and 100 validation designs.
The load space is six-dimensional, so the data are much sparser than in the 2D examples.
The 30 test loads are drawn from the 100 validation designs; their positions cover $\ell_x\in[0.55,0.99]$, $\ell_y\in[0.04,0.98]$ and $\ell_z\in[0.11,0.99]$, and their directions are spread over the sphere (median $|d_z|=0.46$).
Combined with {S-0--S-3} they give 120 problems.
The four nominal loads of Table~\ref{tab:3d_cases} of the Supplementary Material are used for the ablation with inferred physical {coordinates}.

\subsubsection{Physics-Factorized Latent Generative Model}
The model uses 3D convolutional encoder and decoder networks with a base width of 64 channels.
The structural {coordinates have} $\dim(\zm_s)=8$; the decoder receives the identity maps $\zm_\ell=\mathbf{c}_\ell=(\ell_x,\ell_y,\ell_z,d_x,d_y,d_z)$ and $\zm_m=\mathbf{c}_m=(\ln E/0.296,\ (\nu-0.351)/0.085)$.
It is trained with the loss \eqref{eq:pflsm_loss}  and Adam with learning rate $3\times10^{-4}$, batch size 16, $\beta_{\mathrm{KL}}$ annealed to $0.5$, $\lambda_{\mathrm{bin}}=0.5$, annealing over 80\% of at most 500 epochs, and early-stopping patience 40.
The validation reconstruction error is $0.0257$, more than three times that of Example~I, consistent with the limited training coverage. 
The latent design is followed by the element space refinement of Section~\ref{sec:refinement}.
As an ablation, the model with inferred physical {coordinates} ($\dim(\zm_s,\zm_\ell,\zm_m)=(64,16,8)$, auxiliary heads predicting the load and the material) is used with the neighbor start of Section~\ref{sec:exI_ablation} ($k=8$; load head inverted at the query load, material head at the mean material), followed by {latent optimization} over $\zm_s$ and by the same refinement as the proposed method.

\subsubsection{Results and Discussion}
\label{sec:exIII_results}

{
\begin{table}[!htb]
\centering
\caption{Median of $r$ (\%) and failure rate ($r>10\%$, \%) relative to Rob.\ in Example~III, for each uncertainty type (30 problems) and for all four types together (120 problems). Joint: latent optimization from multiple starts; +Ref.: 30 robust GCMMA iterations started from the design. FE: median number of FE solves over the 120 problems. The results of the other methods are given in Table~\ref{tab:exIII_detail} of the Supplementary Material.}
\label{tab:exIII_results}
\setlength{\tabcolsep}{2.4pt}
\footnotesize
\begin{tabular}{lrrrrrrrrrrr}
\toprule
 & \multicolumn{2}{c}{S-0} & \multicolumn{2}{c}{S-1} & \multicolumn{2}{c}{S-2} & \multicolumn{2}{c}{S-3} & \multicolumn{2}{c}{All} & \\
\cmidrule(lr){2-3}\cmidrule(lr){4-5}\cmidrule(lr){6-7}\cmidrule(lr){8-9}\cmidrule(lr){10-11}
Method & Median & $>10\%$ & Median & $>10\%$ & Median & $>10\%$ & Median & $>10\%$ & Median & $>10\%$ & FE \\
\midrule
Rob.\ (reference) & 0 & --- & 0 & --- & 0 & --- & 0 & --- & 0 & --- & 1,917 \\
Det. & $-0.01$ & 0 & $+0.57$ & 10 & $+0.50$ & 0 & $+5.44$ & 37 & $+0.39$ & 11.7 & 214 \\
\midrule
Screen-8 & $+11.6$ & 53 & $+11.6$ & 53 & $+14.1$ & 57 & $+14.1$ & 57 & $+12.0$ & 55.0 & 72 \\
\textbf{Joint} & $+0.03$ & 13 & $+0.37$ & 17 & $-0.21$ & 20 & $+0.82$ & 23 & $+0.26$ & 18.3 & 216 \\
\textbf{Joint+Ref.} & $-2.09$ & 0 & $-1.13$ & 0 & $-2.15$ & 0 & $-0.20$ & 7 & $-1.40$ & 1.7 & 1,152 \\
\bottomrule
\end{tabular}
\end{table}
}

The results are summarized in Table~\ref{tab:exIII_results} and Fig.~\ref{fig:exIII_costq} {(intervals and worst cases in Table~\ref{tab:exIII_detail} of the Supplementary Material). As in Example~II, the designs for the test loads with the median and the largest mean difference of Joint+Ref.\ from robust GCMMA over the four uncertainty types are shown in Fig.~\ref{fig:exIII_gal_med} and Fig.~\ref{fig:exIII_gal_worst} of the Supplementary Material.} 
Without element-wise refinement, Joint gives a median difference of $+0.26\%$ relative to robust GCMMA at 216 FE solves and a lower objective than screening in 95\% of the problems. Screening gives a median difference of $+12\%$ and exceeds the reference by more than 10\% in 55\% of the problems, because the nearest of the 900 training designs differ from the query in six load coordinates. Although the median of the latent design is close to that of the reference, it exceeds the reference by more than 10\% in 18\% of the problems, with a largest difference of $+86\%$ (from the nominal start only: $+0.74\%$, 22.5\% and $+185\%$at 81 solves). Thus, explicit conditioning improves the initial design family, and the latent solution alone matches the reference in the median, but its tail remains too heavy due to the limited coverage provided by 900 training designs.  

Thirty robust GCMMA iterations initialized from Joint (Joint+Ref.) give a median difference of $-1.40\%$ relative to robust GCMMA (95\% interval $[-3.16,-0.19]\%$) at 1,152 solves, compared with 1,917 for the reference. The refined design gives a lower objective than robust GCMMA in 69\% of the problems and than mean-value GCMMA in 88\%; the improvement over the reference suggests sensitivity of the reference optimizer to its uniform initialization. The refined design exceeds the reference by more than 10\% in 1.7\% of the problems, with a largest difference of $+30\%$; both of these problems are under the wide direction spread S-3, and the largest differences under S-0, S-1 and S-2 are $+5.8\%$, $+9.9\%$ and $+4.4\%$. Compared with the refinement of the single start design ($-0.99\%$ and 2.5\% at 990 solves), the multiple starts give a lower objective in 56\% of the problems and a higher one in 36\%, and in 21 of the 30 problems under S-3.

The same refinement initialized from the screened design gives a median difference of $+0.64\%$, exceeds the reference by more than 10\% in 11\% of the problems (largest $+71\%$), and is less accurate than the refined latent design in 76\% of the problems. On the 16 problems of the four fixed nominal loads (see Table~\ref{tab:3d_cases}), the {model with inferred physical coordinates} gives $+30\%$ after {latent optimization} (129 solves) and $+6.4\%$ after the same refinement (807 solves), compared with $+0.8\%$ for the refined proposed design from the nominal start. These controls support the contribution of the decoded starting design; all refinement solves are included in the comparisons. 

Mean-value GCMMA has a median difference of $+0.39\%$, but exceeds the reference by more than 10\% in 12\% of the problems, mostly under the wide direction spread S-3 (37\% of the S-3 problems, largest $+115\%$). Nearest-design retrieval exceeds the reference by more than 10\% in 84\% of the problems, by up to four orders of magnitude. These results illustrate the difficulty of obtaining a robust three-dimensional layout from nominal condition optimization or a sparsely sampled {training set} alone.

\begin{figure}[!htb]
\centering
\includegraphics[width=0.7\linewidth]{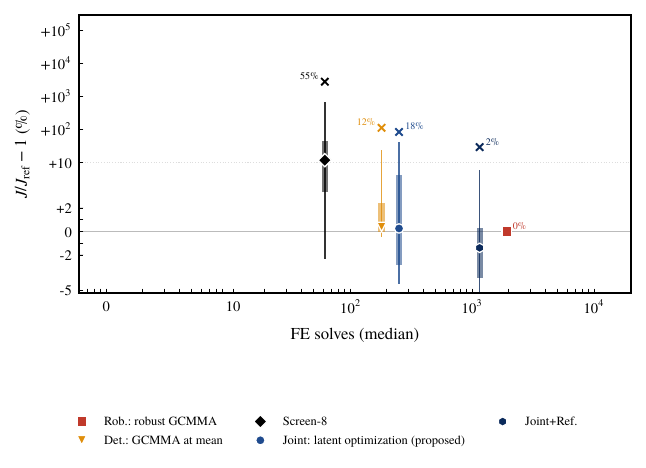}
\caption{{Distribution of $J$ relative to robust GCMMA over the 120 problems of Example~III} against the median number of FE solves; markers and bars as in Fig.~\ref{fig:exI_costq}.}
\label{fig:exIII_costq}
\end{figure}

{
\begin{figure}[!htb]
\centering
\includegraphics[width=0.84\linewidth]{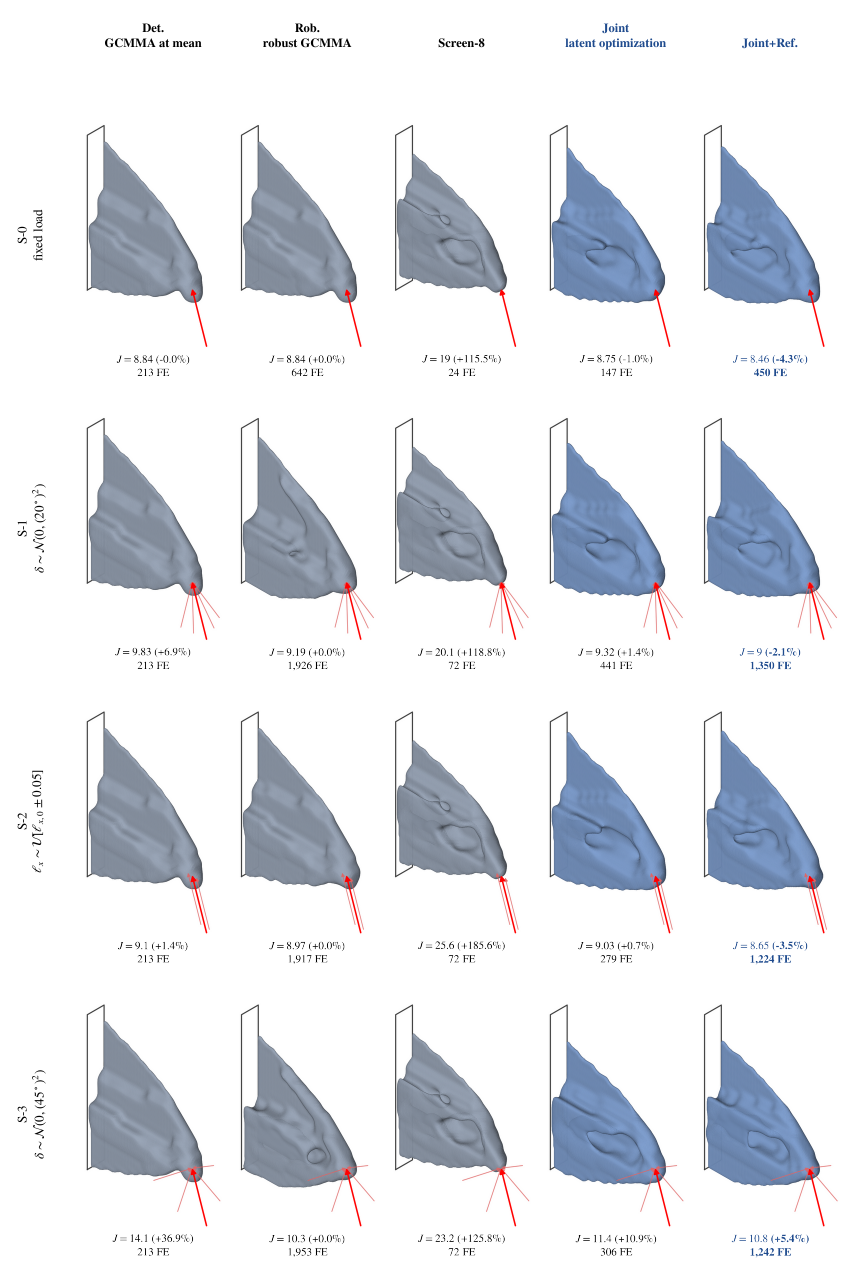}
\caption{Designs for the test load with the median mean difference of Joint+Ref.\ from robust GCMMA in Example~III (load at $(0.71,0.66,0.40)$, direction $(-0.57,0.79,0.22)$). Rows: uncertainty types S-0--S-3. Columns: Det., Rob., Screen-8, Joint and Joint+Ref. Below each design: $J$, the change relative to robust GCMMA, and the FE count. Solid red arrow: nominal load; light red arrows: load uncertainty.}
\label{fig:exIII_gal_med}
\end{figure}
}

\subsection{Discussion Across the Examples}
\label{sec:discussion}

The examples identify two distinct benefits of the learned representation, namely, reduced online {optimization} cost and a useful initialization for element-wise refinement. In Example~I and in Example~II with field-only uncertainty, latent optimization attains median robust objectives below those of robust GCMMA with approximately 10 and 18 times fewer online FE solves. In the three-dimensional problem, the latent optimization alone matches robust GCMMA in the median ($+0.26\%$) but exceeds it by more than 10\% in 18\% of the problems; refinement removes most of this tail with about 40\% fewer solves than robust GCMMA. When the robust optimum differs from the nominal layout, as under the uncertain load direction and position of Example~II, the optimization from the nominal start alone remains 26--78\% above robust GCMMA in the median under direction uncertainty; the virtual load starts reduce this to 3--8\%, and to 1.4\% under the position window, with 11--13 times fewer solves, although a tail of problems remains. 

The corresponding wall clock times are listed in Table~\ref{tab:cost}. Every method was re-run on eight problems of Examples~I and~III (two test loads with {S-0--S-3}) and four problems of Example~II ({S-0}), on one CPU core per problem of a single workstation (Intel Xeon w9-3495X, 56 cores at a base frequency of 1.9~GHz, 256~GB of memory, NVIDIA RTX 6000 Ada GPU with 48~GB of memory, Windows~11), without the scoring of the final designs. Per query, the latent optimization takes 10.9~s against 115~s for robust GCMMA in Example~I and 169~s against 2,141~s in Example~II, \textit{i.e.}, 10.5 and 12.7 times less; latent optimization with refinement takes 373~s against 829~s in Example~III. The times of the multi-start optimization were measured on the same problems in a separate run, in which the optimization from the nominal start alone took 7~s, 57~s and 343~s (with refinement), close to the earlier measurements. A cheaper variant optimizes only the start with the lowest initial objective. It retains most of the improvement in the median over a single start, with medians of $-0.19\%$ in Example~I and $+2.0\%$ in Example~II over all four uncertainty types, against $-0.21\%$ and $+1.7\%$ with two optimized starts and $-0.05\%$ and $+7.7\%$ with a single start, at about 60\% of the FE solves (7~s and 77~s per query). Its tail is, however, heavier. In Example~II, 27\% of the problems exceed robust GCMMA by more than 10\%, against 23.5\% with two optimized starts. The time ratio of Example~II is smaller than its FE ratio because every latent step also evaluates and differentiates the decoder. For a user of a released pretrained model, these per-query times are the entire cost. The offline cost arises only for the part that builds the model. The training takes 0.6 to 3.9~h on one GPU, and the data generation time, estimated as the number of training designs times the single-core time of the deterministic optimization Det., is 64 to 425 core-hours, about 2 to 19 h of elapsed time with 40 parallel processes. If the model is built for a single user, Eq.~\eqref{eq:cad_breakeven} gives approximately 2,520, 780 and 510 queries for Examples~I--III when data generation is included, and 29, 7 and 5 queries when the deterministic designs are already available.

\begin{table}[!htb]
\centering
\caption{Offline and online times. $T_{\mathrm{data}}$: number of number of designs times the single core time of Det. (CPU). $T_{\mathrm{train}}$: maximum number of epochs times the measured time per epoch (one GPU). $T_{\mathrm{ref}}$ and $T_{\mathrm{online}}$: median wall-clock time per query of robust GCMMA and of the proposed method (Joint in Examples~I and~II, Joint+Ref. in Example~III; Example~II under S-0), one CPU core, scoring excluded. $Q$: break-even number of queries for a user who builds the model, Eq.~\eqref{eq:cad_breakeven}, with and without $T_{\mathrm{data}}$; for a user of a released model, the cost per query is $T_{\mathrm{online}}$.}
\label{tab:cost}
\setlength{\tabcolsep}{5pt}
\begin{tabular}{lccccccc}
\toprule
Example & Designs & $T_{\mathrm{data}}$ (core-h) & $T_{\mathrm{train}}$ (h) & $T_{\mathrm{ref}}$ (s) & $T_{\mathrm{online}}$ (s) & $Q$ & $Q$, training only \\
\midrule
I & 6,000 & 72 & 0.85 & 115 & 10.9 & 2,520 & 29 \\
II & 11,000 & 425 & 3.9 & 2,141 & 169 & 780 & 7 \\
III & 1,000 & 64 & 0.60 & 829 & 373 & 510 & 5 \\
\bottomrule
\end{tabular}
\end{table}

Because the test loads are drawn at random, the results also characterize the upper tail of each procedure. Nominal optimization and nearest-design retrieval exceed the reference objective by more than 10\% in approximately one fifth or more of the problems in Examples~I and~III and in two thirds or more under the uncertain load direction of Example~II {(about one half under its position window)}, with increases of several thousand percent or more under uncertain load locations or directions, and screening shows such increases in Example~I with the full {training set} and in Example~III. With the full {training set} of Example~I, the proposed {optimization} avoids increases of that magnitude. 
In Example~II under S-0, its largest difference from robust GCMMA is $+70\%$, which screening or refinement removes (Supplementary Material). Under S-2, load nodes without material give increases above $10^5\%$ for Det., screening and the latent optimization alike; the multiple starts reduce the problems with $r>100\%$ from 17 (Det.) to 4, and refinement removes them. With the smaller training sets of Example~I, its median is retained and its tail is similar to that of screening, and in Example~III the latent design requires refinement to reduce its tail.

The appropriate comparison depends on the uncertainty model and the {size of the training set}. For the homogeneous material examples, the reported objectives use the same analytical stiffness-scaling approximation for all methods; re-scoring every tabulated design with a fixed residual modulus changes no median by more than 0.04 percentage points. 
Direct physical conditioning is most helpful when nearby encoded designs do not adequately represent the query. The {model with inferred physical coordinates} is competitive in the low-dimensional, densely sampled beam problem, but degrades in the joint load--field and three-dimensional settings. Explicit decoder inputs remove the need to initialize a query by retrieving and inverting physical {coordinates}, and because the layout is coupled to these inputs, the same coordinates serve as the {optimization} variables for robust design. However, they do not remove dependence on training coverage, as demonstrated by the $N=100$ and three-dimensional results.

\subsubsection{Scope and limitations}
The framework can accommodate variable volume fractions through an additional physical coordinate, $(\zm_\ell,\zm_m,v_f)$, and volume-matched projection. The decoder tends to smooth thin, load sensitive members, which can be recovered through a short element-space refinement. However, layouts that differ from the deterministic designs near the query, such as the two-member trusses and the layouts that support a load window in Example~II, are reached only in part, through the virtual load starts or refinement. These limitations could be addressed through a multi-resolution decoder or training data incorporating robust optima. Note also that the optimized virtual load need not correspond to an admissible physical load. The present study is restricted to single load, linear elastic compliance problems with a mean--standard deviation objective; extensions to multiple load cases and reliability constraints \citep{de2021reliability} require further investigation and left for future. Moreover, the applicability of a pretrained decoder is restricted to its design domain, boundary conditions, and range of training conditions, with the offline training cost amortized over repeated design queries (see Table~\ref{tab:cost}). 

\section{Conclusions}
\label{sec:conclusion}

This study introduced a physics-factorized conditional representation for repeated robust topology optimization. Explicit loading and material descriptors define a differentiable family of candidate designs, and FE sensitivities update the reduced coordinates under the prescribed uncertainty model. 
The numerical studies, comprising {520} robust problems with nominal loads drawn at random from held-out data, show that deterministic training designs can support subsequent optimization of robust compliance. In Example~I and in Example~II with field-only uncertainty, the method obtains median objective values below those of robust GCMMA with 10--18 times fewer online FE solves. With the largest training set, it stays within 10\% of the reference in all 200 problems of Example~I, whereas nominal optimization, nearest-design retrieval, and screening produce increases of 2,000\% or more in some problems; with smaller training sets, the median is retained and the tail is similar to that of screening. In the data limited three-dimensional example, latent initialization followed by a short element-wise refinement gives a median objective 1.4\% below the reference with approximately 40\% fewer solves. When an uncertain load direction or position makes the robust optimum a layout that differs from the nominal design, as in Example~II, starting the optimization from virtual loads over the uncertainty range reduces the median gap to robust GCMMA from 26--78\% to 3--8\% (direction) and to 1.4\% (position) at 11--13 times fewer solves. 
On the other hand, the relative performance of screening and mean-value optimization depends strongly on the uncertainty model.

The analysis and ablations support the use of explicit physical conditioning for initializing and optimizing designs under uncertainty, while the local design map characterization distinguishes the accessible reduced design directions from the full volume constrained density space. The additional structural coordinates permit variation beyond the condition-to-design map when supported by the training data. 
The accuracy of the representation depends on data coverage and on whether the robust optimum resembles the deterministic training designs, and it may require element-wise refinement. Future work will examine multiple optima per condition, variable volume fractions with denser training data and {an optimization} over the volume fraction input analogous to the virtual load, multiple load cases, and reliability-based objectives. Because a trained decoder can be released as a pretrained model, its data generation and training costs are borne once by its provider, and its users obtain robust designs at the online cost alone, 10 to 13 times less wall clock time per query than robust GCMMA in the two-dimensional examples. When a model is built for a single user, the offline cost is recovered after several hundred to a few thousand robust queries, or after fewer than 30 if the deterministic designs/trained decoder already exist.

\appendix

\section{Supplementary Numerical Details}
\subsection{Evaluation and Reference Optimizer Settings}
\label{sec:protocol}

\paragraph{Objective and material budget:}
Every design is scored by $J=\mathbb{E}[C]+\lambda_\mathrm{rob}\mathrm{Std}[C]$ with $\lambda_\mathrm{rob}=0.5$, evaluated on its volume matched projection \eqref{eq:projection} ($\beta_p=8$, prescribed volume fraction to the root finding tolerance).
The same rule is applied to the output of every method, so that all designs use the same amount of material and are compared on the same quantity.
SIMP with $p=3$ is used for all analyses.

\paragraph{Evaluation of response statistics:}
Analytical moment formulas (Section~\ref{sec:compliance_scaling}) are combined with quadrature, enumeration, and field sampling as appropriate (Appendix~\ref{app:moments}).
For homogeneous materials, the load magnitude and the modulus enter through $S=|\mathbf{F}|^2/E$ using the stiffness-scaling approximation and closed form moments in Eq.~\eqref{eq:moments}, with $\ln E\sim\mathcal{N}(0,0.3^2)$ and $\ln|\mathbf{F}|\sim\mathcal{N}(0,0.3^2)$.
Poisson's ratio $\nu\sim\mathcal{U}[0.20,0.45]$ is integrated by three-point Gauss--Legendre quadrature.
An uncertain in-plane load angle $\theta\sim\mathcal{N}(\theta_0,\sigma_\theta^2)$ is handled through the quadratic form of the compliance in $(\cos\theta,\sin\theta)$, two unit load solves per value of $\nu$, followed by seven-point Gauss--Hermite quadrature in $\theta$ (three solves for the rotation about $z$ of a 3D load with $d_z\neq0$, Section~\ref{sec:exIII}).
A load position window is handled by exact enumeration of the loaded nodes in the window\ in Examples~I and~III, and by a $3\times3$ Gauss--Legendre rule in Example~II (see Appendix~\ref{app:moments}).
The random modulus field of Example~II is the only sampled quantity; 16 scrambled Sobol' realizations \citep{owen1998scrambling} are used in optimization, and an independent set of 128 realizations is used for scoring. Under S-1 and S-3 in Example~II, the direction quadrature above is applied to every field realization, and under S-2 the position rule.

\paragraph{Floating islands:}
All objective values are those of the designs returned by the methods, without post-processing.
The Joint design from the nominal start occasionally contains a small solid region that is not connected to the rest of the structure at the $0.5$ level of the projected design: in 12, 25 and 39 of the 200 problems of Example~I (full, $N=300$ and $N=100$ training sets; median 8 to 26 elements), in 14 of the 200 problems of Example~II (median 60 elements), in 12 of the 200 refined designs of Example~II (at most 8 elements), and in none of the refined designs of Example~III.
Such islands carry almost no load and are removed by a standard post-processing step that deletes every solid region not connected to the main structure.
This step requires no FE solve and changes $J$ by less than $0.01\%$ in the median, by at most $1.6\%$ in Example~I and by at most $0.01\%$ for the Joint designs of Example~II, except one S-2 design whose removed region holds nodes of the position window.
The design plots show the post-processed Joint designs, from one or multiple starts\ (except under S-2 in Example~II), while the tabulated values are those of the designs before post-processing.

\subsection{Quadrature and Enumeration for Robust Moments}
\label{app:moments}
For the homogeneous material approximation in Eq.~\eqref{eq:C_factor}, the moments $M_j$ in Eq.~\eqref{eq:moments} are evaluated as $M_j=\sum_{a,q}w_a^\nu w_q^\omega D_{aq}^j$, where $D_{aq}=D(\bar{\rhoo};\omeg_q,\nu_a)$ and the weights correspond to the quadrature or enumeration nodes.

\paragraph{Poisson's ratio:} For $\nu\sim\mathcal{U}[a,b]$, three-point Gauss--Legendre quadrature is used, with nodes $\nu=\tfrac{a+b}{2}+\tfrac{b-a}{2}\{-\sqrt{3/5},0,\sqrt{3/5}\}$ and weights $\{5,8,5\}/18$.

\paragraph{Load direction:} For an in-plane load $\ff(\theta)=\cos\theta\,\ff_x+\sin\theta\,\ff_y$ at a fixed node, linearity gives
\begin{equation}
D(\theta)=\cos^2\theta\,D_{xx}+2\cos\theta\sin\theta\,D_{xy}+\sin^2\theta\,D_{yy},\qquad
D_{ij}=\ff_i^\top\Km^{-1}\ff_j,
\end{equation}
so two solves (unit loads in $x$ and $y$) per value of $\nu$ give $D$ for every angle.
For $\theta\sim\mathcal{N}(\theta_0,\sigma_\theta^2)$ the expectation is computed with seven-point Gauss--Hermite quadrature, $\theta_q=\theta_0+\sqrt{2}\,\sigma_\theta t_q$, $w^\omega_q=\varpi_q/\sqrt{\pi}$, where $(t_q,\varpi_q)$ are the Gauss--Hermite nodes and weights.
The element sensitivities follow from the same quadratic form in the element energies $\uu_{x,e}^\top\mathbf{k}_e\uu_{x,e}$, $\uu_{x,e}^\top\mathbf{k}_e\uu_{y,e}$ and $\uu_{y,e}^\top\mathbf{k}_e\uu_{y,e}$.
For the rotated 3D load of Example~III, the same construction applies to the three right hand sides associated with $\mathbf{a}$, $\mathbf{b}$ and $\mathbf{e}$, and $D(\delta)$ is a quadratic form in $(\cos\delta,\sin\delta,1)$.

\paragraph{Load position:} For $\ell_x\sim\mathcal{U}[\ell_{x,0}-0.05,\ell_{x,0}+0.05]$, the load is applied in turn at each mesh node in the window (one right-hand side per node and per $\nu$), with equal weights. In Example~II, where the window $[\ell_{x,0}\pm0.05]\times[\ell_{y,0}\pm0.05]$ (truncated to the domain) covers about 170 nodes, the expectation uses the $3\times3$ product of three-point Gauss--Legendre rules on the window, with each node moved to the nearest mesh node and weights $\{5,8,5\}/18$ in each direction.

\paragraph{Random field (Example II):} The compliance is evaluated for each field realization $\boldsymbol{\chi}_j$, $j=1,\dots,N_\chi$, with $\nu$ fixed, and the field moments are sample averages {(under S-1--S-3, weighted by the direction or position quadrature weights)}; the load magnitude still enters exactly through $\mathbb{E}[|\mathbf{F}|^2]=e^{2\sigma_F^2}$ and $\mathbb{E}[|\mathbf{F}|^4]=e^{8\sigma_F^2}$.

\subsection{{Derivations for the Remarks of Section~\ref{sec:remarks}}}
\label{app:derivations}

\paragraph{Stiffness decomposition:}
For a homogeneous material and a realization $E$ of the random solid modulus in Eq.~\eqref{eq:simp}, the global stiffness matrix is assembled from the unit modulus element matrices $\mathbf{k}_e(\nu)$, with $\mathbf{L}_e$ the Boolean matrix of the degrees of freedom of element $e$, as
\begin{equation*}
\Km(\rhoo;E,\nu)=\sum_e\big[E_{\min}+\rho_e^p(E-E_{\min})\big]\mathbf{L}_e^{\top}\mathbf{k}_e(\nu)\mathbf{L}_e
=\sum_e\big[E\rho_e^p+E_{\min}(1-\rho_e^p)\big]\mathbf{L}_e^{\top}\mathbf{k}_e(\nu)\mathbf{L}_e.
\end{equation*}
Setting $E=1$ gives $\Km_1=\sum_e[\rho_e^p+E_{\min}(1-\rho_e^p)]\mathbf{L}_e^{\top}\mathbf{k}_e\mathbf{L}_e$, so that
\begin{equation*}
\Km-E\Km_1=\sum_e E_{\min}(1-\rho_e^p)(1-E)\,\mathbf{L}_e^{\top}\mathbf{k}_e\mathbf{L}_e=(1-E)E_{\min}\Km_{v},
\end{equation*}
which is Eq.~\eqref{eq:K}. The second term vanishes for $E=1$ or for a fully solid design, and is otherwise of order $|1-E|\,E_{\min}$ relative to the stiffness of the void and intermediate density elements. 

\paragraph{Stiffness scaling:}
Let $\mathbf{F}=|\mathbf{F}|\hat{\mathbf{F}}$ with $|\hat{\mathbf{F}}|=1$, and let $\hat{\ff}$ be the global load vector of $\hat{\mathbf{F}}$. By linearity, $C=|\mathbf{F}|^2\,\hat{\ff}^\top\Km^{-1}\hat{\ff}$. Neglecting the second term of Eq.~\eqref{eq:K} gives $\Km\approx E\Km_1$ and hence
\begin{equation*}
C\approx\frac{|\mathbf{F}|^2}{E}\,\hat{\ff}^\top\Km_1^{-1}\hat{\ff}=S\,D(\rhoo;\omeg,\nu),
\end{equation*}
which is Eq.~\eqref{eq:C_factor}. Equivalently, the approximation scales the residual modulus with $E$, i.e., it uses $E\,E_{\min}$ instead of $E_{\min}$. 

\paragraph{Moments:}
For independent $\ln|\mathbf{F}|\sim\mathcal{N}(0,\sigma_F^2)$ and $\ln E\sim\mathcal{N}(0,\sigma_E^2)$, $\ln S=2\ln|\mathbf{F}|-\ln E$ is Gaussian with zero mean and variance $\sigma_S^2=4\sigma_F^2+\sigma_E^2$. The lognormal moments $\mathbb{E}[S^k]=e^{k^2\sigma_S^2/2}$ give $\mathbb{E}[S]=e^{\sigma_S^2/2}$ and $\mathbb{E}[S^2]=e^{2\sigma_S^2}$. If $S$ is independent of $(\omeg,\nu)$,
\begin{equation*}
\mathbb{E}[C]\approx\mathbb{E}[S]\,\mathbb{E}[D]=e^{\sigma_S^2/2}M_1,\qquad
\mathrm{Var}[C]=\mathbb{E}[C^2]-\mathbb{E}[C]^2\approx e^{2\sigma_S^2}M_2-e^{\sigma_S^2}M_1^2,
\end{equation*}
which is Eq.~\eqref{eq:moments}. Both moments, and hence $J$, are positive multiples of moments of $D$, so for fixed $(\omeg,\nu)$ the factor $S$ does not change the minimizing layout.

\paragraph{Heaviside function:}
With the identity $\tanh a+\tanh b=\sinh(a+b)/(\cosh a\cosh b)$, the numerator and denominator of Eq.~\eqref{eq:heaviside} at $\tilde\rho_e=\rho$ become
\begin{align*}
\tanh(\beta\eta)+\tanh(\beta(\rho-\eta))&=\frac{\sinh(\beta\rho)}{\cosh(\beta\eta)\cosh(\beta(\rho-\eta))},\\
\tanh(\beta\eta)+\tanh(\beta(1-\eta))&=\frac{\sinh\beta}{\cosh(\beta\eta)\cosh(\beta(1-\eta))}.
\end{align*}
Their ratio, in which $\cosh(\beta\eta)$ cancels, is the form of $H_\beta(\rho,\eta)$ in Section~\ref{sec:projection_regularity}. In this form, $\eta$ appears only in the two hyperbolic cosines. This results in 
\begin{equation*}
\frac{\partial\ln H_\beta}{\partial\eta}=\frac{\partial}{\partial\eta}\Big[\ln\cosh(\beta(1-\eta))-\ln\cosh(\beta(\rho-\eta))\Big]
=\beta\big[\tanh(\beta(\rho-\eta))-\tanh(\beta(1-\eta))\big],
\end{equation*}
which gives the threshold derivative stated there. Since $\tanh$ is increasing and $\rho-\eta<1-\eta$ for $\rho<1$, the bracket is negative for $\rho<1$ and zero for $\rho=1$, while $H_\beta(0,\eta)=0$; hence $\partial H_\beta/\partial\eta<0$ exactly for $0<\rho<1$. The density derivative follows directly from Eq.~\eqref{eq:heaviside}, $\partial H_\beta/\partial\rho=\beta\,\mathrm{sech}^2(\beta(\rho-\eta))/[\tanh(\beta\eta)+\tanh(\beta(1-\eta))]$.

\section{Additional Design Gallery}
\label{app:galleries}

{
\begin{figure}[!htb]
\centering
\includegraphics[width=0.92\linewidth]{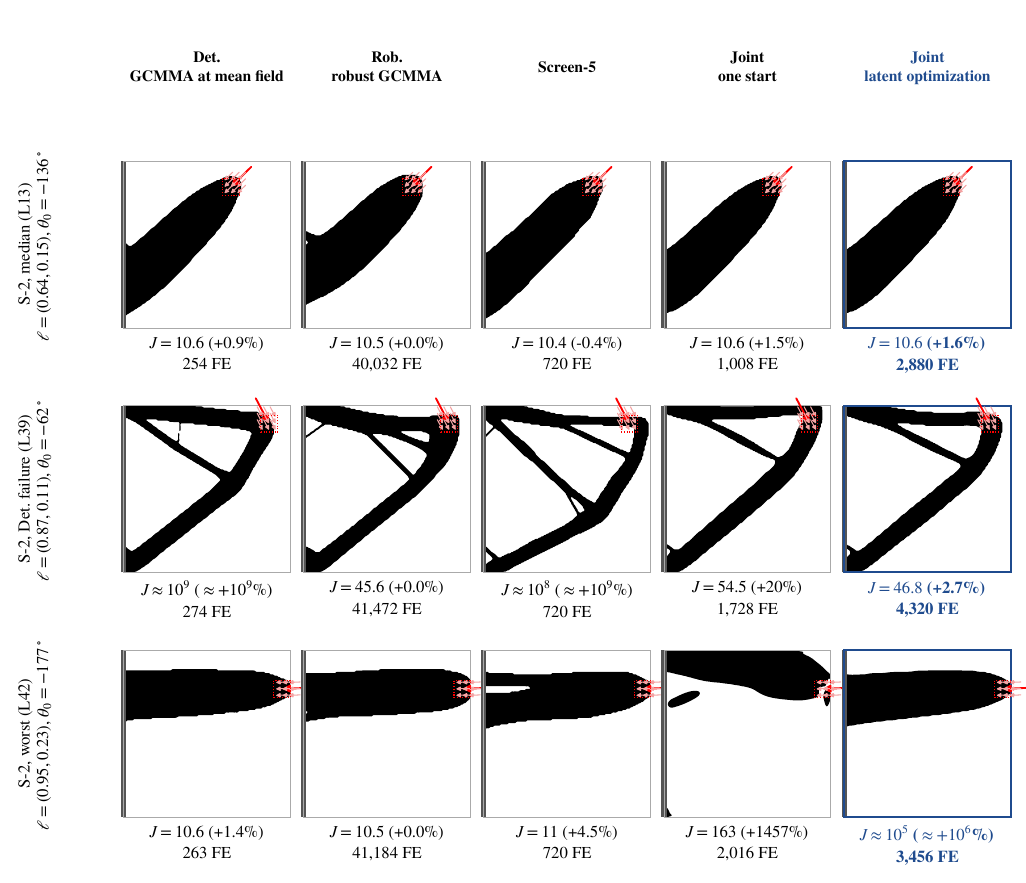}
\caption{Designs under an uncertain load position (S-2) in Example~II: the test problems with the median and the largest difference of Joint from robust GCMMA, and the median of the 17 problems in which Det.\ exceeds robust GCMMA by more than 100\% (rows). Dotted square: position window; light red arrows: the nine quadrature nodes. Columns and labels as in Fig.~\ref{fig:exII_gal_dir}; designs are shown without island removal (Appendix~\ref{sec:protocol}).}
\label{fig:exII_gal_pos}
\end{figure}
}

\clearpage
\bibliographystyle{unsrt}
\bibliography{references}

\clearpage
\setcounter{section}{0}\setcounter{table}{0}\setcounter{figure}{0}\setcounter{equation}{0}
\renewcommand{\thesection}{S\arabic{section}}\renewcommand{\thetable}{S\arabic{table}}
\renewcommand{\thefigure}{S\arabic{figure}}\renewcommand{\theequation}{S\arabic{equation}}
\renewcommand{\theHsection}{S\arabic{section}}\renewcommand{\theHtable}{S\arabic{table}}
\renewcommand{\theHfigure}{S\arabic{figure}}\renewcommand{\theHequation}{S\arabic{equation}}
\begin{center}{\Large\bfseries Supplementary Material}\end{center}
\addcontentsline{toc}{section}{Supplementary Material}

\section{Settings of the Example~I Model}
\label{sec:s_settings}
\begin{table}[!htb]
\centering
\caption{Model and training settings in Example I.}
\label{tab:train_cfg}
\setlength{\tabcolsep}{8pt}
\begin{tabular}{lll}
\toprule
Parameter & Symbol & Value \\
\midrule
\multicolumn{3}{l}{\textit{Architecture}} \\
\quad Structural latent dimension & $\dim(\zm_s)$ & 8 \\
\quad Load coordinates & $\zm_\ell=\mathbf{c}_\ell$ & $(\ell_x,\cos\theta,\sin\theta)$ \\
\quad Material coordinates & $\zm_m=\mathbf{c}_m$ & $(\ln E/0.3,\ (\nu-0.325)/0.072)$ \\
\midrule
\multicolumn{3}{l}{\textit{Training}} \\
\quad Optimizer & --- & Adam \\
\quad Learning rate (cosine annealing) & --- & $3 \times 10^{-4}$ \\
\quad Batch size & --- & 32 \\
\quad Epochs (max) / early-stopping patience & --- & 300 / 40 \\
\quad KL weight, annealed over 80\% of epochs & $\beta_{\mathrm{KL}}$ & $0\rightarrow0.4$ \\
\midrule
\multicolumn{3}{l}{\textit{Loss weights}} \\
\quad Reconstruction & $\lambda_{\mathrm{rec}}$ & 1.0 \\
\quad Binarization (annealed with $\beta$) & $\lambda_{\mathrm{bin}}$ & $0\rightarrow0.5$ \\
\bottomrule
\end{tabular}
\end{table}

\section{Ablation with Inferred Physical Coordinates}
\label{sec:s_ablation}
Table~\ref{tab:coupling} gives the coupling of the structural and physical coordinates in the Example~I model with inferred physical coordinates (Section~\ref{sec:exI_ablation}). Tables~\ref{tab:kl_cases} and~\ref{tab:3d_cases} list the load cases of the corresponding ablations in Examples~II and~III.
\begin{table}[!htb]
\centering
\caption{Coupling of the structural and physical {coordinates} in the model with inferred physical {coordinates, for 100 held-out designs of Example~I}. $J$: robust objective at the design's own load, relative to the data design (median).}
\label{tab:coupling}
\begin{tabular}{lccc}
\toprule
Training designs & 5000 & 300 & 100 \\
\midrule
Held-out $R^2$ of $\zm_s\approx f(\zm_\ell,\zm_m)$ & 0.986 & 0.782 & 0.770 \\
$J$, own {coordinates} (reconstruction) & $+0.89\%$ & $+1.35\%$ & $+1.74\%$ \\
$J$, $\zm_s=f(\zm_\ell,\zm_m)$ & $+1.03\%$ & $+2.71\%$ & $+4.20\%$ \\
Elements changed by $\zm_s\to f(\zm_\ell,\zm_m)$ & 0.6\% & 3.8\% & 4.4\% \\
$J$, $\zm_s=f$ at load and material {coordinates} from inverted heads & $+5.45\%$ & $+20.3\%$ & $+18.2\%$ \\
\bottomrule
\end{tabular}
\end{table}
\begin{table}[!htb]
\centering
\caption{{Load cases of the ablation with inferred physical coordinates in Example~II} (position $(\ell_x,\ell_y)$, $\ell_y$ from the top; unit direction $\mathbf{d}$). Cases 0, 1, 3, 6, 7, 9 and 10 are the illustrative loads 1--7 of Figs.~\ref{fig:exII_gal_a} and~\ref{fig:exII_gal_b}.}
\label{tab:kl_cases}
\setlength{\tabcolsep}{5pt}
\begin{tabular}{cccccccc}
\toprule
Case & $(\ell_x,\ell_y)$ & $\mathbf{d}$ & & Case & $(\ell_x,\ell_y)$ & $\mathbf{d}$ \\
\midrule
0 & (0.90, 0.50) & $(0,-1)$ & & 6 & (0.60, 0.30) & $(-0.866, 0.5)$ \\
1 & (0.90, 0.10) & $(0,-1)$ & & 7 & (1.00, 0.20) & $(-0.707,-0.707)$ \\
2 & (0.90, 0.90) & $(-1,0)$ & & 8 & (0.85, 0.80) & $(-0.707, 0.707)$ \\
3 & (0.90, 0.50) & $(-0.707,-0.707)$ & & 9 & (0.75, 0.10) & $(0,-1)$ \\
4 & (1.00, 0.50) & $(-1,0)$ & & 10 & (1.00, 0.90) & $(-0.5,-0.866)$ \\
5 & (0.75, 0.50) & $(-0.866,-0.5)$ & & 11 & (0.60, 0.60) & $(-0.966,-0.259)$ \\
\bottomrule
\end{tabular}
\end{table}
\begin{table}[!htb]
\centering
\caption{{Nominal loads of the ablation with inferred physical coordinates in Example~III} (position $(\ell_x,\ell_y,\ell_z)$ with $\ell_y$ from the top; unit direction $\mathbf{d}$).}
\label{tab:3d_cases}
\begin{tabular}{ccc}
\toprule
Case & $(\ell_x,\ell_y,\ell_z)$ & $\mathbf{d}$ \\
\midrule
0 & (0.60, 0.00, 0.5) & $(0,-1,0)$ \\
1 & (0.75, 1.00, 0.5) & $(0,-1,0)$ \\
2 & (0.60, 0.25, 0.5) & $(0,-1,0)$ \\
3 & (0.75, 0.25, 0.5) & $(-0.5,-0.866,0)$ \\
\bottomrule
\end{tabular}
\end{table}

\section{Detailed Results}
\label{sec:s_detail}

{
Tables~\ref{tab:exI_detail}--\ref{tab:exIII_detail} give the statistics summarized in Tables~\ref{tab:exI_results}, \ref{tab:exII_results} and~\ref{tab:exIII_results} with their 95\% intervals, worst cases and FE counts, for every compared method. Joint denotes the latent optimization from multiple starts (Section~\ref{sec:multistart}) and Joint, one start, the same optimization from the nominal start only; Best-of and the refinements of Example~II start from the single start design.

\begin{table}[!htb]
\centering
\caption{Detailed results relative to Rob.\ in Example~I. Median of $r$ with 95\% bootstrap interval, failure rate ($r>10\%$) with interval, worst case and median FE count, for each uncertainty type and for all types together; the intervals resample the test loads.}
\label{tab:exI_detail}
\setlength{\tabcolsep}{3pt}
\footnotesize
\begin{tabular}{lcccr}
\toprule
Method & Median $r$ (\%) & {$r>10\%$} (\%) & Worst (\%) & FE \\
\midrule
\multicolumn{5}{l}{\textit{S-0} (50 problems); Rob.: 744 FE} \\
\quad Det. & $0.00$ [$0.00$, $0.00$] & {0 [0, 0]} & $+0.5$ & 248 \\
\quad NN ($N=5{,}000$) & $-0.10$ [$-0.45$, $-0.02$] & {0 [0, 0]} & $+6.6$ & 0 \\
\quad Screen-5 ($N=5{,}000$) & $-0.16$ [$-0.56$, $-0.06$] & {0 [0, 0]} & $+1.3$ & 15 \\
\quad Nom. ($N=5{,}000$) & $-0.12$ [$-0.53$, $-0.04$] & {0 [0, 0]} & $+1.1$ & 0 \\
\quad Joint, one start ($N=5{,}000$) & $-0.21$ [$-0.57$, $-0.05$] & {0 [0, 0]} & $+0.6$ & 21 \\
\quad Joint ($N=5{,}000$) & $-0.33$ [$-0.57$, $-0.09$] & {0 [0, 0]} & $+0.4$ & 48 \\
\quad NN ($N=300$) & $+0.28$ [$+0.02$, $+0.77$] & {10 [2, 20]} & $+31{,}769$ & 0 \\
\quad Screen-8 ($N=300$) & $-0.03$ [$-0.20$, $+0.07$] & {0 [0, 0]} & $+2.9$ & 24 \\
\quad Nom. ($N=300$) & $-0.03$ [$-0.32$, $+0.04$] & {6 [0, 14]} & $+72.7$ & 0 \\
\quad Joint, one start ($N=300$) & $-0.08$ [$-0.42$, $+0.03$] & {2 [0, 6]} & $+12.7$ & 21 \\
\quad Joint ($N=300$) & $-0.08$ [$-0.38$, $0.00$] & {0 [0, 0]} & $+7.4$ & 48 \\
\quad NN ($N=100$) & $+1.63$ [$+0.56$, $+4.48$] & {20 [10, 32]} & $+22{,}451$ & 0 \\
\quad Screen-8 ($N=100$) & $+0.28$ [$-0.05$, $+1.02$] & {10 [2, 20]} & $+22{,}451$ & 24 \\
\quad Nom. ($N=100$) & $+1.05$ [$+0.38$, $+2.97$] & {24 [14, 36]} & $+32{,}391$ & 0 \\
\quad Joint, one start ($N=100$) & $+0.45$ [$-0.11$, $+1.05$] & {14 [6, 24]} & $+18{,}729$ & 27 \\
\quad Joint ($N=100$) & $+0.39$ [$-0.04$, $+0.99$] & {12 [4, 22]} & $+18{,}728$ & 60 \\
\midrule
\multicolumn{5}{l}{\textit{S-1} (50 problems); Rob.: 1,479 FE} \\
\quad Det. & $+0.06$ [$+0.03$, $+0.47$] & {12 [4, 22]} & $+1{,}442$ & 248 \\
\quad NN ($N=5{,}000$) & $-0.05$ [$-0.38$, $+0.29$] & {14 [4, 24]} & $+1{,}169$ & 0 \\
\quad Screen-5 ($N=5{,}000$) & $-0.08$ [$-0.50$, $+0.13$] & {4 [0, 10]} & $+32.1$ & 30 \\
\quad Nom. ($N=5{,}000$) & $-0.02$ [$-0.48$, $+0.32$] & {16 [6, 26]} & $+1{,}333$ & 0 \\
\quad Joint, one start ($N=5{,}000$) & $-0.21$ [$-0.52$, $+0.11$] & {0 [0, 0]} & $+8.4$ & 42 \\
\quad Joint ($N=5{,}000$) & $-0.36$ [$-0.67$, $-0.06$] & {0 [0, 0]} & $+3.9$ & 120 \\
\quad NN ($N=300$) & $+0.56$ [$+0.13$, $+2.05$] & {20 [10, 32]} & $+32{,}013$ & 0 \\
\quad Screen-8 ($N=300$) & $-0.08$ [$-0.21$, $+0.04$] & {2 [0, 6]} & $+11.7$ & 48 \\
\quad Nom. ($N=300$) & $+0.02$ [$-0.32$, $+0.28$] & {22 [12, 34]} & $+1{,}109$ & 0 \\
\quad Joint, one start ($N=300$) & $-0.14$ [$-0.43$, $+0.11$] & {8 [2, 16]} & $+15.9$ & 48 \\
\quad Joint ($N=300$) & $-0.30$ [$-0.58$, $-0.02$] & {0 [0, 0]} & $+8.2$ & 132 \\
\quad NN ($N=100$) & $+1.82$ [$+0.70$, $+4.99$] & {26 [14, 38]} & $+22{,}211$ & 0 \\
\quad Screen-8 ($N=100$) & $+0.34$ [$-0.09$, $+0.92$] & {10 [2, 20]} & $+22{,}211$ & 48 \\
\quad Nom. ($N=100$) & $+1.60$ [$+0.24$, $+3.33$] & {30 [18, 42]} & $+32{,}340$ & 0 \\
\quad Joint, one start ($N=100$) & $+0.01$ [$-0.22$, $+1.47$] & {14 [6, 24]} & $+18{,}952$ & 60 \\
\quad Joint ($N=100$) & $-0.13$ [$-0.47$, $+0.54$] & {10 [2, 18]} & $+18{,}951$ & 147 \\
\midrule
\multicolumn{5}{l}{\textit{S-2} (50 problems); Rob.: 9,633 FE} \\
\quad Det. & $+1.58$ [$+0.89$, $+860$] & {44 [30, 58]} & $+2{,}534$ & 248 \\
\quad NN ($N=5{,}000$) & $+2.06$ [$+0.37$, $+158$] & {42 [28, 56]} & $+3{,}672$ & 0 \\
\quad Screen-5 ($N=5{,}000$) & $+0.08$ [$-0.08$, $+0.57$] & {18 [8, 30]} & $+2{,}006$ & 195 \\
\quad Nom. ($N=5{,}000$) & $+0.65$ [$+0.09$, $+3.00$] & {34 [22, 48]} & $+2{,}008$ & 0 \\
\quad Joint, one start ($N=5{,}000$) & $+0.22$ [$-0.04$, $+0.73$] & {0 [0, 0]} & $+4.4$ & 351 \\
\quad Joint ($N=5{,}000$) & $+0.10$ [$-0.36$, $+0.17$] & {0 [0, 0]} & $+2.0$ & 858 \\
\quad NN ($N=300$) & $+3.61$ [$+1.00$, $+7.07$] & {30 [18, 42]} & $+18{,}930$ & 0 \\
\quad Screen-8 ($N=300$) & $+0.39$ [$-0.12$, $+0.82$] & {0 [0, 0]} & $+4.0$ & 312 \\
\quad Nom. ($N=300$) & $+2.86$ [$+0.29$, $+23.3$] & {40 [26, 54]} & $+2{,}298$ & 0 \\
\quad Joint, one start ($N=300$) & $+0.85$ [$+0.14$, $+1.83$] & {4 [0, 10]} & $+13.3$ & 312 \\
\quad Joint ($N=300$) & $+0.27$ [$-0.08$, $+0.68$] & {2 [0, 6]} & $+20.2$ & 858 \\
\quad NN ($N=100$) & $+3.78$ [$+1.11$, $+7.68$] & {36 [22, 50]} & $+14{,}178$ & 0 \\
\quad Screen-8 ($N=100$) & $+0.80$ [$+0.32$, $+2.60$] & {12 [4, 22]} & $+9{,}060$ & 312 \\
\quad Nom. ($N=100$) & $+1.87$ [$+0.67$, $+11.1$] & {40 [26, 54]} & $+17{,}702$ & 0 \\
\quad Joint, one start ($N=100$) & $+0.92$ [$+0.32$, $+3.41$] & {16 [6, 26]} & $+7{,}999$ & 354 \\
\quad Joint ($N=100$) & $+0.74$ [$+0.25$, $+1.95$] & {14 [6, 24]} & $+7{,}998$ & 975 \\
\bottomrule
\end{tabular}
\end{table}

\begin{table}[!htb]
\centering
\caption{Detailed results relative to Rob.\ in Example~I (continued from Table~\ref{tab:exI_detail}).}
\label{tab:exI_detail2}
\setlength{\tabcolsep}{3pt}
\footnotesize
\begin{tabular}{lcccr}
\toprule
Method & Median $r$ (\%) & {$r>10\%$} (\%) & Worst (\%) & FE \\
\midrule
\multicolumn{5}{l}{\textit{S-3} (50 problems); Rob.: 1,470 FE} \\
\quad Det. & $+1.17$ [$+0.67$, $+2.55$] & {20 [10, 32]} & $+2{,}881$ & 248 \\
\quad NN ($N=5{,}000$) & $+0.67$ [$+0.20$, $+2.21$] & {24 [12, 36]} & $+2{,}339$ & 0 \\
\quad Screen-5 ($N=5{,}000$) & $+0.36$ [$-0.03$, $+1.34$] & {20 [10, 32]} & $+77.9$ & 30 \\
\quad Nom. ($N=5{,}000$) & $+0.47$ [$+0.05$, $+2.15$] & {24 [12, 36]} & $+2{,}663$ & 0 \\
\quad Joint, one start ($N=5{,}000$) & $-0.06$ [$-0.25$, $+0.36$] & {6 [0, 12]} & $+16.2$ & 60 \\
\quad Joint ($N=5{,}000$) & $-0.20$ [$-0.59$, $+0.08$] & {0 [0, 0]} & $+9.3$ & 162 \\
\quad NN ($N=300$) & $+1.64$ [$+0.89$, $+3.91$] & {26 [14, 38]} & $+32{,}314$ & 0 \\
\quad Screen-8 ($N=300$) & $+0.17$ [$-0.14$, $+0.93$] & {2 [0, 6]} & $+16.0$ & 48 \\
\quad Nom. ($N=300$) & $+0.60$ [$+0.20$, $+1.87$] & {26 [14, 38]} & $+2{,}557$ & 0 \\
\quad Joint, one start ($N=300$) & $-0.06$ [$-0.21$, $+0.49$] & {8 [2, 16]} & $+99.6$ & 66 \\
\quad Joint ($N=300$) & $-0.18$ [$-0.61$, $-0.02$] & {2 [0, 6]} & $+14.7$ & 156 \\
\quad NN ($N=100$) & $+3.36$ [$+1.90$, $+5.95$] & {28 [16, 40]} & $+21{,}875$ & 0 \\
\quad Screen-8 ($N=100$) & $+0.72$ [$+0.13$, $+1.90$] & {10 [2, 18]} & $+21{,}875$ & 48 \\
\quad Nom. ($N=100$) & $+1.59$ [$+0.70$, $+5.79$] & {32 [20, 44]} & $+32{,}183$ & 0 \\
\quad Joint, one start ($N=100$) & $+0.20$ [$-0.14$, $+2.35$] & {16 [6, 26]} & $+19{,}319$ & 60 \\
\quad Joint ($N=100$) & $-0.10$ [$-0.53$, $+0.54$] & {8 [2, 16]} & $+19{,}310$ & 162 \\
\midrule
\multicolumn{5}{l}{\textit{All four types} (200 problems); Rob.: 1,476 FE} \\
\quad Det. & $+0.26$ [$+0.06$, $+0.53$] & {19.0 [13.5, 25.0]} & $+2{,}881$ & 248 \\
\quad NN ($N=5{,}000$) & $+0.06$ [$-0.04$, $+0.30$] & {20.0 [14.0, 26.5]} & $+3{,}672$ & 0 \\
\quad Screen-5 ($N=5{,}000$) & $-0.04$ [$-0.19$, $+0.06$] & {10.5 [6.5, 14.5]} & $+2{,}006$ & 30 \\
\quad Nom. ($N=5{,}000$) & $0.00$ [$-0.13$, $+0.28$] & {18.5 [12.5, 25.5]} & $+2{,}663$ & 0 \\
\quad Joint, one start ($N=5{,}000$) & $-0.05$ [$-0.31$, $+0.10$] & {1.5 [0.0, 3.5]} & $+16.2$ & 54 \\
\quad Joint ($N=5{,}000$) & $-0.21$ [$-0.52$, $-0.03$] & {0.0 [0.0, 0.0]} & $+9.3$ & 144 \\
\quad NN ($N=300$) & $+1.09$ [$+0.39$, $+2.66$] & {21.5 [13.5, 30.5]} & $+32{,}314$ & 0 \\
\quad Screen-8 ($N=300$) & $+0.01$ [$-0.13$, $+0.15$] & {1.0 [0.0, 2.5]} & $+16.0$ & 48 \\
\quad Nom. ($N=300$) & $+0.16$ [$-0.04$, $+0.62$] & {23.5 [15.5, 32.0]} & $+2{,}557$ & 0 \\
\quad Joint, one start ($N=300$) & $+0.01$ [$-0.21$, $+0.25$] & {5.5 [2.0, 10.0]} & $+99.6$ & 54 \\
\quad Joint ($N=300$) & $-0.10$ [$-0.35$, $+0.05$] & {1.0 [0.0, 2.5]} & $+20.2$ & 150 \\
\quad NN ($N=100$) & $+2.99$ [$+1.03$, $+5.11$] & {27.5 [17.0, 38.5]} & $+22{,}451$ & 0 \\
\quad Screen-8 ($N=100$) & $+0.43$ [$+0.08$, $+1.21$] & {10.5 [2.5, 20.0]} & $+22{,}451$ & 48 \\
\quad Nom. ($N=100$) & $+1.45$ [$+0.54$, $+3.98$] & {31.5 [20.5, 43.5]} & $+32{,}391$ & 0 \\
\quad Joint, one start ($N=100$) & $+0.46$ [$-0.03$, $+1.84$] & {15.0 [6.5, 24.5]} & $+19{,}319$ & 60 \\
\quad Joint ($N=100$) & $+0.29$ [$-0.19$, $+0.81$] & {11.0 [4.0, 19.5]} & $+19{,}310$ & 156 \\
\bottomrule
\end{tabular}
\end{table}

\begin{table}[!htb]
\centering
\caption{Detailed results relative to Rob.\ in Example~II; FE counts are right-hand sides. Median of $r$ with 95\% bootstrap interval, failure rate ($r>10\%$) with interval, worst case and median FE count, for each uncertainty type and for all types together; the intervals resample the test loads.}
\label{tab:exII_detail}
\setlength{\tabcolsep}{3pt}
\footnotesize
\begin{tabular}{lcccr}
\toprule
Method & Median $r$ (\%) & {$r>10\%$} (\%) & Worst (\%) & FE \\
\midrule
\multicolumn{5}{l}{\textit{S-0} (50 problems); Rob.: 4,552 FE} \\
\quad Det. & $-1.77$ [$-2.09$, $-1.52$] & {0 [0, 0]} & $+1.1$ & 266 \\
\quad NN & $+0.96$ [$-0.09$, $+2.02$] & {16 [6, 26]} & $\approx5\times10^{9}$ & 0 \\
\quad Screen-5 & $+0.06$ [$-0.43$, $+0.86$] & {2 [0, 6]} & $+27.1$ & 80 \\
\quad Nom., load-only model & $-0.26$ [$-1.00$, $+5.61$] & {30 [18, 44]} & $+170$ & 0 \\
\quad Joint, one start, load-only model & $-0.05$ [$-1.10$, $+2.81$] & {22 [12, 34]} & $+170$ & 112 \\
\quad Nom. & $-0.37$ [$-1.31$, $+0.39$] & {8 [2, 16]} & $+71.3$ & 0 \\
\quad Joint, one start & $-0.36$ [$-1.15$, $+0.23$] & {6 [0, 14]} & $+71.3$ & 112 \\
\quad Joint & $-0.69$ [$-1.19$, $-0.13$] & {4 [0, 10]} & $+70.3$ & 256 \\
\quad Best-of, one start & $-1.01$ [$-1.48$, $-0.37$] & {0 [0, 0]} & $+3.4$ & 192 \\
\quad Screen-5+Ref. & $+0.73$ [$+0.35$, $+1.16$] & {2 [0, 6]} & $+11.8$ & 2,352 \\
\quad Joint+Ref., one start & $+0.56$ [$+0.33$, $+0.94$] & {0 [0, 0]} & $+3.0$ & 2,368 \\
\midrule
\multicolumn{5}{l}{\textit{S-1} (50 problems); Rob.: 9,216 FE} \\
\quad Det. & $+44.3$ [$+11.0$, $+82.4$] & {66 [52, 78]} & $+656$ & 266 \\
\quad NN & $+45.8$ [$+20.1$, $+65.1$] & {72 [60, 84]} & $\approx5\times10^{9}$ & 0 \\
\quad Screen-5 & $+27.3$ [$+4.96$, $+45.3$] & {60 [46, 74]} & $+522$ & 160 \\
\quad Nom., load-only model & $+88.9$ [$+55.5$, $+154$] & {84 [74, 94]} & $+755$ & 0 \\
\quad Joint, one start, load-only model & $+48.8$ [$+34.4$, $+82.3$] & {74 [62, 86]} & $+651$ & 288 \\
\quad Nom. & $+59.9$ [$+31.5$, $+87.1$] & {76 [64, 88]} & $+651$ & 0 \\
\quad Joint, one start & $+26.0$ [$+9.08$, $+59.8$] & {62 [48, 74]} & $+599$ & 288 \\
\quad Joint & $+8.09$ [$+1.79$, $+22.5$] & {46 [32, 60]} & $+259$ & 784 \\
\quad Best-of, one start & $+15.1$ [$+4.19$, $+39.0$] & {56 [42, 70]} & $+522$ & 448 \\
\quad Screen-5+Ref. & $+13.6$ [$+3.47$, $+30.8$] & {54 [40, 68]} & $+263$ & 4,640 \\
\quad Joint+Ref., one start & $+10.1$ [$+2.83$, $+34.5$] & {50 [36, 64]} & $+300$ & 4,816 \\
\midrule
\multicolumn{5}{l}{\textit{S-2} (50 problems); Rob.: 41,184 FE} \\
\quad Det. & $+2.42$ [$-0.19$, $+29.3$] & {38 [26, 52]} & $\approx2\times10^{9}$ & 266 \\
\quad NN & $+13.0$ [$+3.33$, $>10^{6}$] & {50 [36, 64]} & $\approx5\times10^{9}$ & 0 \\
\quad Screen-5 & $+2.63$ [$+0.67$, $+8.15$] & {36 [22, 50]} & $\approx2\times10^{9}$ & 720 \\
\quad Nom., load-only model & $+13.3$ [$+1.95$, $+18{,}113$] & {52 [38, 66]} & $\approx1\times10^{9}$ & 0 \\
\quad Joint, one start, load-only model & $+12.9$ [$+1.80$, $+30.3$] & {52 [38, 66]} & $\approx4\times10^{8}$ & 1,080 \\
\quad Nom. & $+11.2$ [$+2.10$, $>10^{6}$] & {52 [38, 66]} & $\approx1\times10^{9}$ & 0 \\
\quad Joint, one start & $+4.60$ [$+0.89$, $+11.2$] & {40 [26, 54]} & $\approx7\times10^{8}$ & 1,152 \\
\quad Joint & $+1.40$ [$-0.05$, $+3.68$] & {16 [6, 26]} & $\approx5\times10^{5}$ & 3,168 \\
\quad Best-of, one start & $+0.74$ [$-0.22$, $+4.50$] & {28 [16, 42]} & $\approx7\times10^{8}$ & 1,872 \\
\quad Screen-5+Ref. & $+1.60$ [$+0.88$, $+1.78$] & {6 [0, 14]} & $+12.5$ & 21,672 \\
\quad Joint+Ref., one start & $+1.27$ [$+0.90$, $+2.09$] & {8 [2, 16]} & $+91.4$ & 22,032 \\
\midrule
\multicolumn{5}{l}{\textit{S-3} (50 problems); Rob.: 9,184 FE} \\
\quad Det. & $+155$ [$+50.5$, $+253$] & {76 [64, 88]} & $+1{,}691$ & 266 \\
\quad NN & $+137$ [$+46.0$, $+187$] & {84 [72, 94]} & $\approx4\times10^{9}$ & 0 \\
\quad Screen-5 & $+78.4$ [$+29.4$, $+133$] & {78 [66, 88]} & $+1{,}286$ & 160 \\
\quad Nom., load-only model & $+191$ [$+131$, $+327$] & {96 [90, 100]} & $+1{,}706$ & 0 \\
\quad Joint, one start, load-only model & $+112$ [$+57.9$, $+155$] & {86 [76, 94]} & $+1{,}453$ & 320 \\
\quad Nom. & $+167$ [$+91.5$, $+215$] & {86 [76, 94]} & $+1{,}660$ & 0 \\
\quad Joint, one start & $+77.7$ [$+24.1$, $+131$] & {74 [60, 86]} & $+1{,}592$ & 304 \\
\quad Joint & $+3.27$ [$+2.22$, $+4.88$] & {28 [16, 40]} & $+165$ & 848 \\
\quad Best-of, one start & $+42.6$ [$+13.3$, $+120$] & {68 [54, 80]} & $+1{,}286$ & 464 \\
\quad Screen-5+Ref. & $+31.4$ [$+17.1$, $+73.2$] & {68 [54, 80]} & $+582$ & 4,480 \\
\quad Joint+Ref., one start & $+17.9$ [$+9.23$, $+76.0$] & {60 [46, 72]} & $+694$ & 4,704 \\
\midrule
\multicolumn{5}{l}{\textit{All four types} (200 problems); Rob.: 9,184 FE} \\
\quad Det. & $+4.31$ [$+1.18$, $+10.1$] & {45.0 [40.0, 50.0]} & $\approx2\times10^{9}$ & 266 \\
\quad NN & $+19.9$ [$+6.84$, $+47.7$] & {55.5 [48.0, 63.0]} & $\approx5\times10^{9}$ & 0 \\
\quad Screen-5 & $+3.60$ [$+2.09$, $+10.5$] & {44.0 [37.0, 51.0]} & $\approx2\times10^{9}$ & 160 \\
\quad Nom., load-only model & $+49.8$ [$+26.4$, $+101$] & {65.5 [58.5, 72.5]} & $\approx1\times10^{9}$ & 0 \\
\quad Joint, one start, load-only model & $+22.0$ [$+10.4$, $+44.0$] & {58.5 [50.0, 66.5]} & $\approx4\times10^{8}$ & 288 \\
\quad Nom. & $+18.1$ [$+8.58$, $+50.7$] & {55.5 [49.5, 61.5]} & $\approx1\times10^{9}$ & 0 \\
\quad Joint, one start & $+7.68$ [$+4.58$, $+11.3$] & {45.5 [38.5, 52.5]} & $\approx7\times10^{8}$ & 288 \\
\quad Joint & $+1.73$ [$+0.80$, $+2.62$] & {23.5 [17.5, 30.0]} & $\approx5\times10^{5}$ & 800 \\
\quad Best-of, one start & $+1.86$ [$+0.43$, $+4.50$] & {38.0 [31.0, 44.5]} & $\approx7\times10^{8}$ & 448 \\
\quad Screen-5+Ref. & $+2.00$ [$+1.62$, $+2.96$] & {32.5 [26.0, 39.0]} & $+582$ & 4,608 \\
\quad Joint+Ref., one start & $+2.20$ [$+1.60$, $+2.87$] & {29.5 [22.5, 36.0]} & $+694$ & 4,768 \\
\bottomrule
\end{tabular}
\end{table}

\begin{table}[!htb]
\centering
\caption{Detailed results relative to Rob.\ in Example~III. Median of $r$ with 95\% bootstrap interval, failure rate ($r>10\%$) with interval, worst case and median FE count, for each uncertainty type and for all types together; the intervals resample the test loads.}
\label{tab:exIII_detail}
\setlength{\tabcolsep}{3pt}
\footnotesize
\begin{tabular}{lcccr}
\toprule
Method & Median $r$ (\%) & {$r>10\%$} (\%) & Worst (\%) & FE \\
\midrule
\multicolumn{5}{l}{\textit{S-0} (30 problems); Rob.: 645 FE} \\
\quad Det. & $-0.01$ [$-0.04$, $+0.03$] & {0 [0, 0]} & $+0.6$ & 214 \\
\quad NN & $+47.0$ [$+22.1$, $+143$] & {83 [70, 97]} & $+20{,}717$ & 0 \\
\quad Screen-8 & $+11.6$ [$+3.92$, $+24.9$] & {53 [37, 70]} & $+2{,}865$ & 24 \\
\quad Nom. & $+1.44$ [$+0.22$, $+6.59$] & {30 [13, 47]} & $+158$ & 0 \\
\quad Joint, one start & $+0.04$ [$-1.55$, $+1.85$] & {17 [3, 30]} & $+59.9$ & 30 \\
\quad Joint & $+0.03$ [$-1.71$, $+1.87$] & {13 [3, 27]} & $+50.9$ & 66 \\
\quad Screen-8+Ref. & $+0.11$ [$-0.99$, $+1.53$] & {7 [0, 17]} & $+67.6$ & 330 \\
\quad Joint+Ref., one start & $-1.92$ [$-3.37$, $-0.55$] & {0 [0, 0]} & $+4.2$ & 339 \\
\quad Joint+Ref. & $-2.09$ [$-3.41$, $-0.61$] & {0 [0, 0]} & $+5.8$ & 374 \\
\midrule
\multicolumn{5}{l}{\textit{S-1} (30 problems); Rob.: 1,935 FE} \\
\quad Det. & $+0.57$ [$0.00$, $+1.61$] & {10 [0, 23]} & $+46.0$ & 214 \\
\quad NN & $+47.8$ [$+23.4$, $+140$] & {83 [70, 97]} & $+19{,}479$ & 0 \\
\quad Screen-8 & $+11.6$ [$+4.59$, $+21.9$] & {53 [37, 70]} & $+2{,}824$ & 72 \\
\quad Nom. & $+1.82$ [$+0.25$, $+8.98$] & {33 [17, 50]} & $+429$ & 0 \\
\quad Joint, one start & $+0.22$ [$-1.43$, $+1.62$] & {20 [7, 33]} & $+73.7$ & 90 \\
\quad Joint & $+0.37$ [$-1.82$, $+1.68$] & {17 [3, 30]} & $+58.2$ & 230 \\
\quad Screen-8+Ref. & $+0.70$ [$-0.85$, $+3.01$] & {10 [0, 23]} & $+60.1$ & 981 \\
\quad Joint+Ref., one start & $-1.60$ [$-3.13$, $+0.17$] & {0 [0, 0]} & $+9.3$ & 1,012 \\
\quad Joint+Ref. & $-1.13$ [$-3.35$, $+0.10$] & {0 [0, 0]} & $+9.9$ & 1,184 \\
\midrule
\multicolumn{5}{l}{\textit{S-2} (30 problems); Rob.: 1,944 FE} \\
\quad Det. & $+0.50$ [$+0.22$, $+0.64$] & {0 [0, 0]} & $+6.6$ & 214 \\
\quad NN & $+915$ [$+46.8$, $+2{,}852$] & {87 [73, 97]} & $+20{,}140$ & 0 \\
\quad Screen-8 & $+14.1$ [$+7.16$, $+30.5$] & {57 [40, 73]} & $+2{,}502$ & 72 \\
\quad Nom. & $+5.05$ [$+1.53$, $+18.4$] & {43 [27, 60]} & $+538$ & 0 \\
\quad Joint, one start & $+1.09$ [$-0.78$, $+2.90$] & {20 [7, 37]} & $+57.7$ & 90 \\
\quad Joint & $-0.21$ [$-2.73$, $+1.02$] & {20 [7, 37]} & $+57.7$ & 234 \\
\quad Screen-8+Ref. & $+0.11$ [$-0.34$, $+2.13$] & {7 [0, 17]} & $+71.2$ & 1,008 \\
\quad Joint+Ref., one start & $-1.72$ [$-3.60$, $-0.33$] & {0 [0, 0]} & $+3.9$ & 1,035 \\
\quad Joint+Ref. & $-2.15$ [$-3.71$, $-0.50$] & {0 [0, 0]} & $+4.4$ & 1,192 \\
\midrule
\multicolumn{5}{l}{\textit{S-3} (30 problems); Rob.: 1,940 FE} \\
\quad Det. & $+5.44$ [$+2.76$, $+13.1$] & {37 [20, 53]} & $+115$ & 214 \\
\quad NN & $+66.2$ [$+30.0$, $+124$] & {83 [70, 97]} & $+17{,}143$ & 0 \\
\quad Screen-8 & $+14.1$ [$+6.75$, $+31.5$] & {57 [40, 73]} & $+2{,}738$ & 72 \\
\quad Nom. & $+4.93$ [$+2.75$, $+22.3$] & {43 [27, 63]} & $+723$ & 0 \\
\quad Joint, one start & $+2.79$ [$-0.07$, $+8.06$] & {33 [17, 50]} & $+185$ & 90 \\
\quad Joint & $+0.82$ [$-1.55$, $+4.36$] & {23 [10, 40]} & $+86.2$ & 234 \\
\quad Screen-8+Ref. & $+2.68$ [$+0.38$, $+6.47$] & {20 [7, 37]} & $+65.9$ & 981 \\
\quad Joint+Ref., one start & $+0.39$ [$-1.94$, $+3.24$] & {10 [0, 23]} & $+34.2$ & 1,017 \\
\quad Joint+Ref. & $-0.20$ [$-2.75$, $+0.68$] & {7 [0, 17]} & $+29.9$ & 1,174 \\
\midrule
\multicolumn{5}{l}{\textit{All four types} (120 problems); Rob.: 1,917 FE} \\
\quad Det. & $+0.39$ [$+0.11$, $+0.59$] & {11.7 [5.8, 18.3]} & $+115$ & 214 \\
\quad NN & $+72.7$ [$+30.1$, $+586$] & {84.2 [70.0, 96.7]} & $+20{,}717$ & 0 \\
\quad Screen-8 & $+12.0$ [$+5.23$, $+23.8$] & {55.0 [38.3, 71.7]} & $+2{,}865$ & 72 \\
\quad Nom. & $+3.15$ [$+1.24$, $+14.9$] & {37.5 [22.5, 52.5]} & $+723$ & 0 \\
\quad Joint, one start & $+0.74$ [$-0.80$, $+2.57$] & {22.5 [10.0, 36.7]} & $+185$ & 81 \\
\quad Joint & $+0.26$ [$-1.67$, $+1.68$] & {18.3 [8.3, 30.8]} & $+86.2$ & 216 \\
\quad Screen-8+Ref. & $+0.64$ [$-0.26$, $+2.62$] & {10.8 [2.5, 20.8]} & $+71.2$ & 981 \\
\quad Joint+Ref., one start & $-0.99$ [$-2.92$, $-0.09$] & {2.5 [0.0, 5.8]} & $+34.2$ & 990 \\
\quad Joint+Ref. & $-1.40$ [$-3.16$, $-0.19$] & {1.7 [0.0, 4.2]} & $+29.9$ & 1,152 \\
\bottomrule
\end{tabular}
\end{table}
}

\FloatBarrier

\clearpage
\section{Additional Design Galleries}
\label{sec:s_galleries}
\begin{figure}[!htb]
\centering
\includegraphics[width=\linewidth]{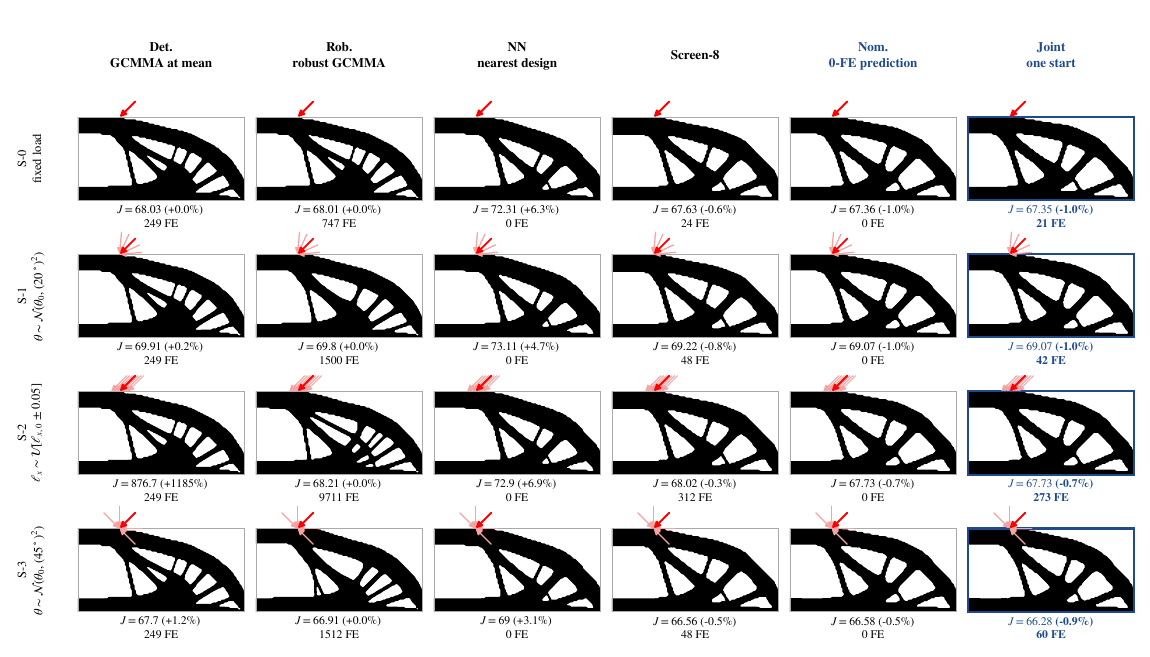}
\caption{{Designs obtained with $N=300$ training designs for the fixed nominal load $(\ell_x,\theta)=(0.25,-135^\circ)$ in Example I}; layout as in Fig.~\ref{fig:exI_gal0}.}
\label{fig:exI_gal1}
\end{figure}

\begin{figure}[!htb]
\centering
\includegraphics[width=\linewidth]{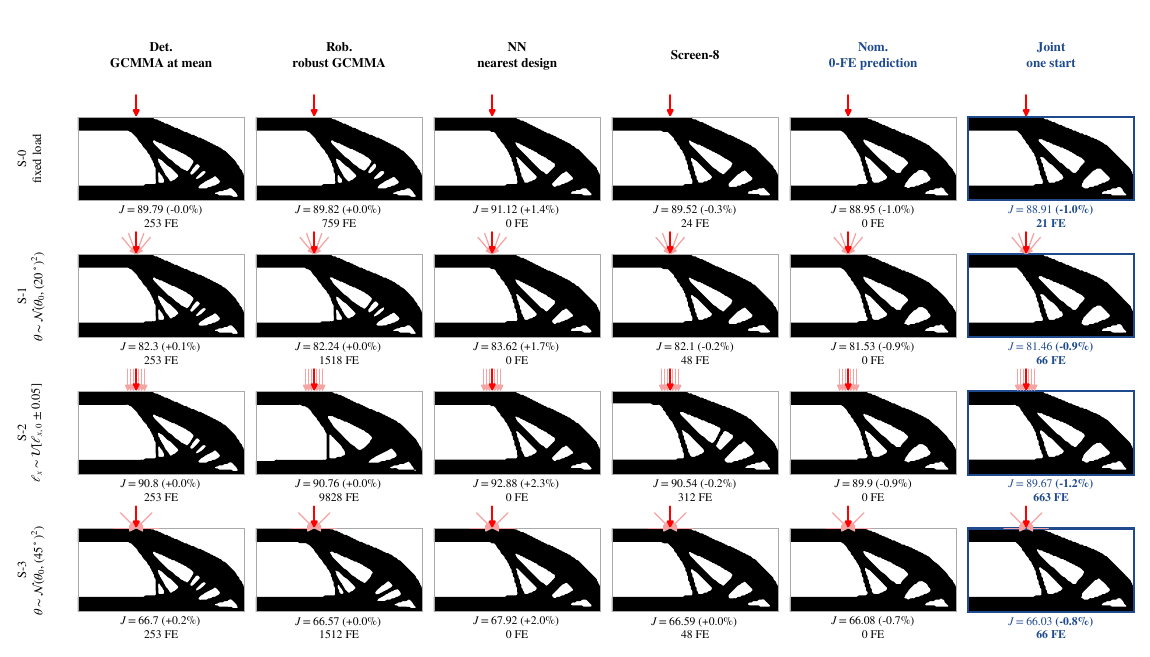}
\caption{{Designs obtained with $N=300$ training designs for the fixed nominal load $(\ell_x,\theta)=(0.35,-90^\circ)$ in Example~I}; layout as in Fig.~\ref{fig:exI_gal0}.}
\label{fig:exI_gal2}
\end{figure}

\begin{figure}[!htb]
\centering
\includegraphics[width=\linewidth]{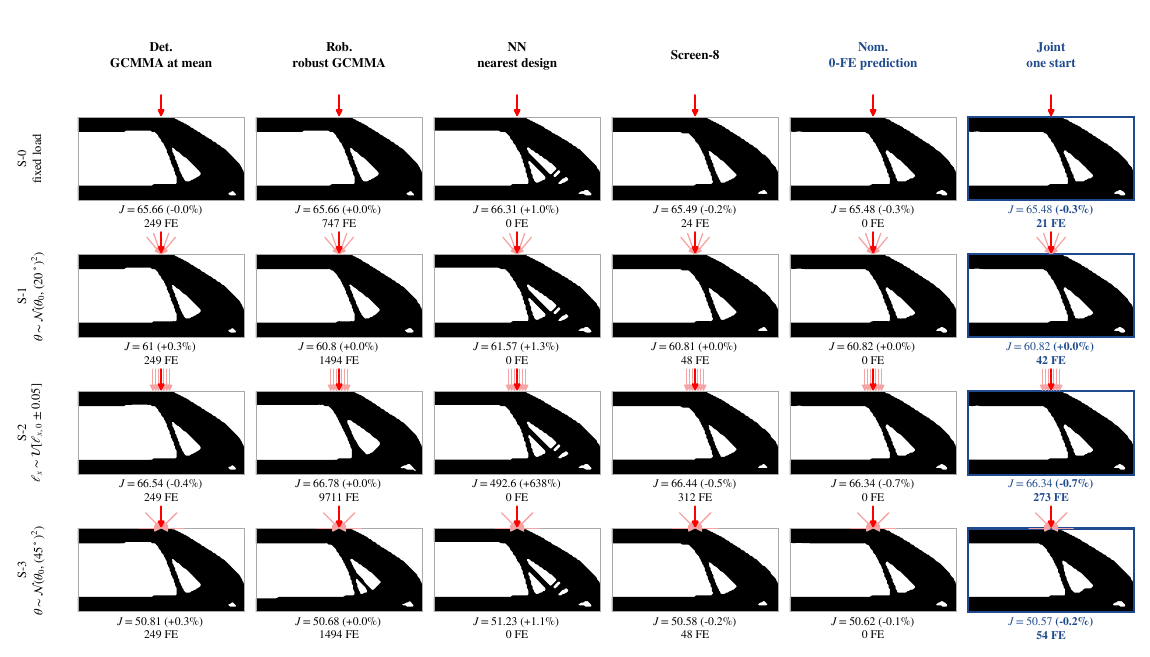}
\caption{{Designs obtained with $N=300$ training designs for the fixed nominal load $(\ell_x,\theta)=(0.5,-90^\circ)$ in Example~I}; layout as in Fig.~\ref{fig:exI_gal0}.}
\label{fig:exI_gal3}
\end{figure}

\begin{figure}[!htb]
\centering
\includegraphics[width=\linewidth]{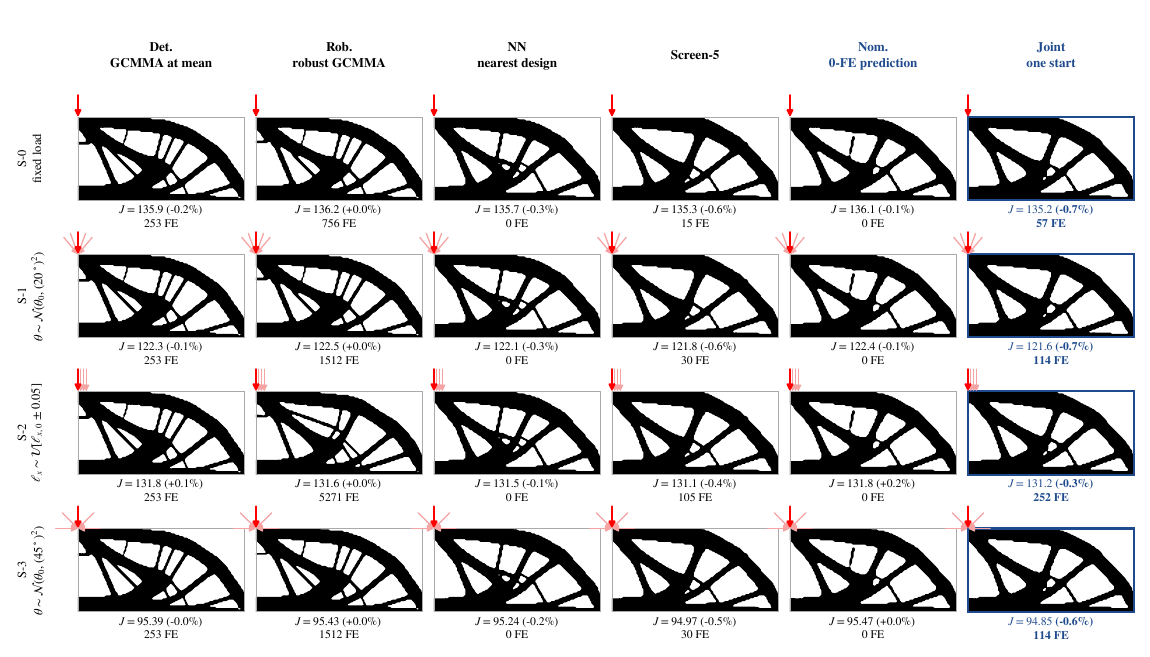}
\caption{{Designs obtained with the full training set ($N=5{,}000$) for the fixed nominal load $(\ell_x,\theta)=(0,-90^\circ)$ in Example~I}; layout as in Fig.~\ref{fig:exI_gal0}, with screening of the 5 nearest designs.}
\label{fig:exI_gal_dense0}
\end{figure}

\begin{figure}[!htb]
\centering
\includegraphics[width=\linewidth]{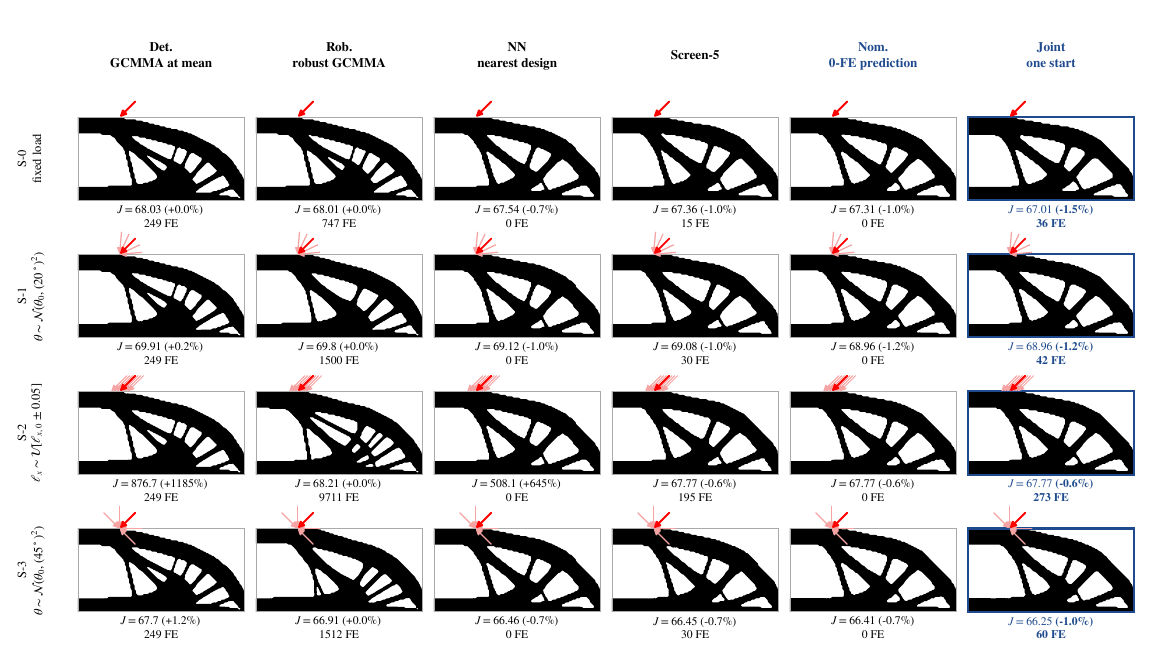}
\caption{{Designs obtained with the full training set for the fixed nominal load $(\ell_x,\theta)=(0.25,-135^\circ)$ in Example~I}; layout as in Fig.~\ref{fig:exI_gal_dense0}.}
\label{fig:exI_gal_dense1}
\end{figure}

\begin{figure}[!htb]
\centering
\includegraphics[width=\linewidth]{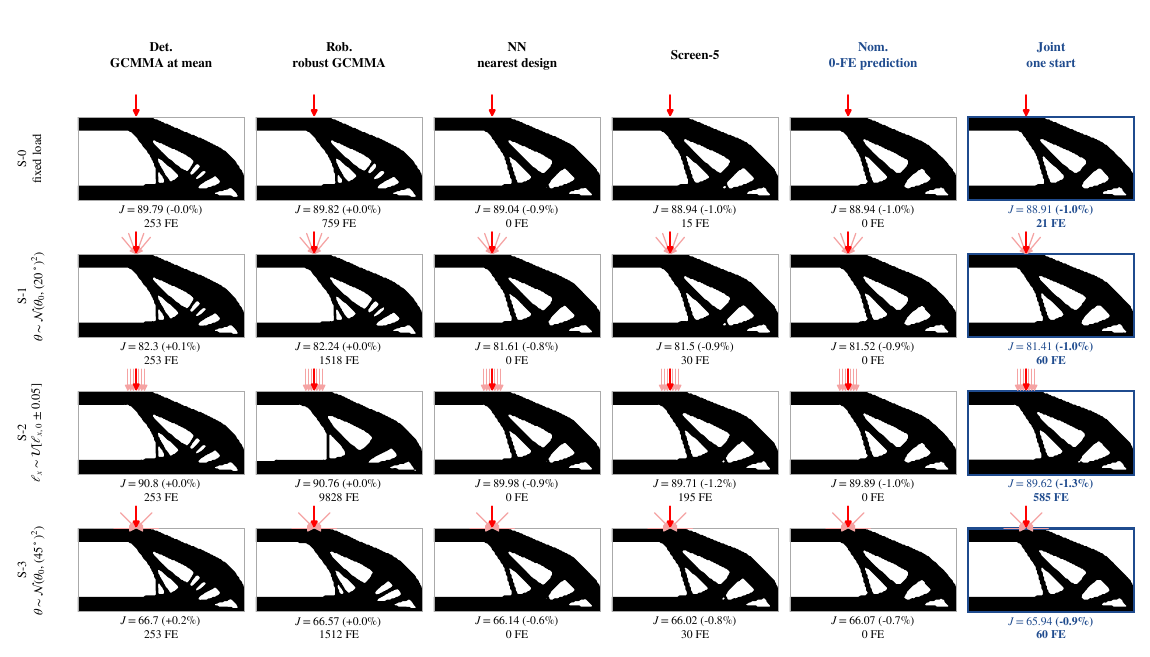}
\caption{{Designs obtained with the full training set for the fixed nominal load $(\ell_x,\theta)=(0.35,-90^\circ)$ in Example~I}; layout as in Fig.~\ref{fig:exI_gal_dense0}.}
\label{fig:exI_gal_dense2}
\end{figure}

\begin{figure}[!htb]
\centering
\includegraphics[width=\linewidth]{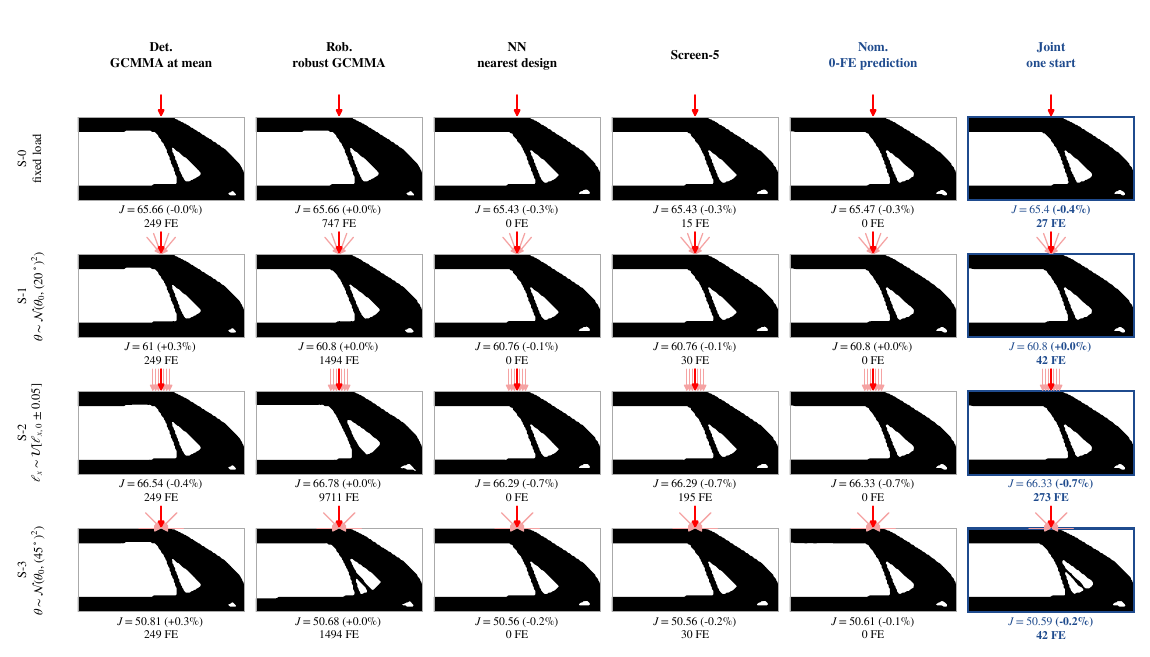}
\caption{{Designs obtained with the full training set for the fixed nominal load $(\ell_x,\theta)=(0.5,-90^\circ)$ in Example~I}; layout as in Fig.~\ref{fig:exI_gal_dense0}.}
\label{fig:exI_gal_dense3}
\end{figure}

\begin{figure}[!htb]
\centering
\includegraphics[width=\linewidth]{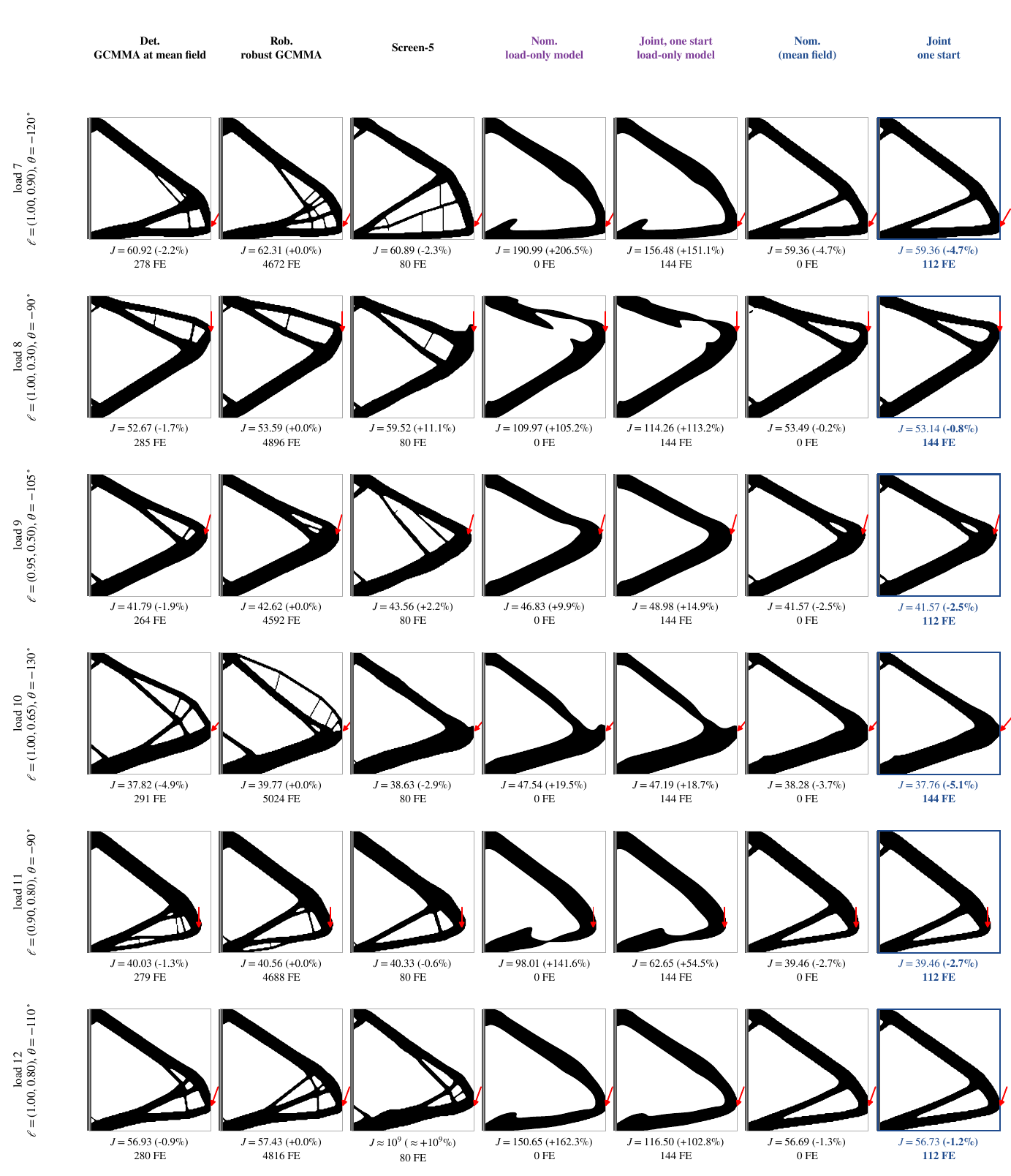}
\caption{{Designs for the illustrative loads 7--12 in Example~II}; layout as in Fig.~\ref{fig:exII_gal_a}.}
\label{fig:exII_gal_b}
\end{figure}

\begin{figure}[!htb]
\centering
\includegraphics[width=\linewidth]{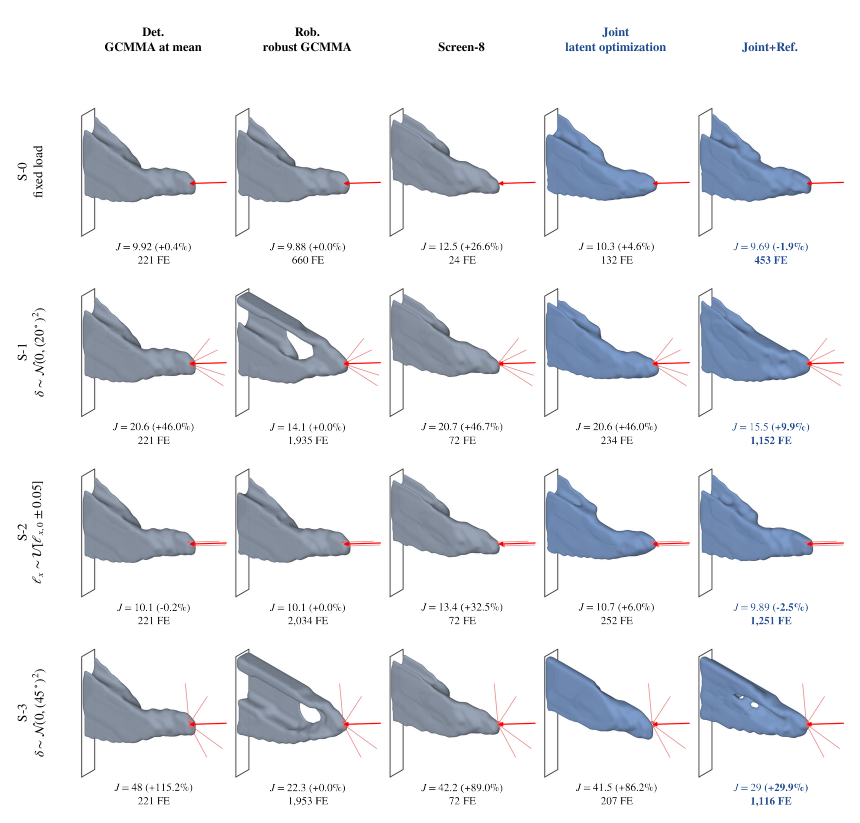}
\caption{{Designs for the test load with the largest mean difference of Joint+Ref.\ from robust GCMMA in Example~III} (load at $(0.91,0.17,0.91)$, direction $(-0.90,-0.36,-0.23)$); layout as in Fig.~\ref{fig:exIII_gal_med}. The refined design is within $2.5\%$ of robust GCMMA under {S-0 and S-2}, and $9.9\%$ and $30\%$ above it under the direction spreads {S-1 and S-3}, for which robust GCMMA adds a member along the upper edge that the decoded designs do not contain.}
\label{fig:exIII_gal_worst}
\end{figure}

Designs for the fixed nominal loads of Example~I (Figs.~\ref{fig:exI_gal1}--\ref{fig:exI_gal_dense3}), the illustrative loads 7--12 of Example~II (Fig.~\ref{fig:exII_gal_b}), and the Example~III test load with the largest mean difference of Joint+Ref.\ from robust GCMMA (Fig.~\ref{fig:exIII_gal_worst}). Figure and table numbers without the prefix S refer to the main text.

\end{document}